\documentclass[oneside,reqno,11pt]{amsart}
\usepackage[T1]{fontenc}
\usepackage{lmodern}
\usepackage[english]{babel}
\usepackage{amsmath,amssymb,amsthm,mathtools,mathrsfs}
\usepackage[expansion=false]{microtype}
\usepackage{paralist}
\usepackage{booktabs}
\usepackage{pict2e}
\usepackage{xcolor}
\usepackage[colorlinks,citecolor=teal!85!black,urlcolor=blue!70!black,linkcolor=blue!63!black,pagebackref=true]{hyperref}
\hypersetup{pdftitle={From links to rings},pdfauthor={Karim Adiprasito and Joel Hakavuori}}
\usepackage[centering,margin=2.5cm]{geometry}

\theoremstyle{plain}
\newtheorem{mthm}{Theorem}

\newtheorem{mthmprime}{Theorem}

\newtheorem{thm}{Theorem}[section]
\newtheorem{cor}[thm]{Corollary}
\newtheorem{lem}[thm]{Lemma}
\newtheorem{prp}[thm]{Proposition}

\newtheorem{obs}[thm]{Observation}
\theoremstyle{definition}
\newtheorem{dfn}[thm]{Definition}
\newtheorem{ex}[thm]{Example}
\newtheorem{rem}[thm]{Remark}
\newtheorem{cnvt}[thm]{Convention}

\newcommand{\fld}{\Bbbk}
\newcommand{\Ft}{\mathbb{F}_2}
\newcommand{\R}{\mathbb{R}}
\newcommand{\Z}{\mathbb{Z}}
\newcommand{\N}{\mathbb{N}}
\newcommand{\Q}{\mathbb{Q}}
\newcommand{\AR}{\mathcal{A}}
\newcommand{\BR}{\mathcal{B}}
\newcommand{\DR}{\mathcal{D}}
\newcommand{\ER}{\mathcal{E}}
\newcommand{\FR}{\mathcal{R}}
\newcommand{\IR}{\mathcal{I}}
\newcommand{\JR}{\mathcal{J}}
\newcommand{\SR}{\mathcal{S}}
\newcommand{\TR}{\mathcal{T}}
\newcommand{\x}{\mathbf{x}}
\newcommand{\Defn}[1]{\textbf{#1}}
\newcommand{\Ord}[1]{{#1}^{\times 2}_{\Delta}}
\newcommand{\Sym}[1]{{#1}^{(2)}_{\Delta}}
\newcommand{\vk}{\mathfrak{o}}
\newcommand{\DP}{\mathrm{DP}}
\newcommand{\ssm}{\smallsetminus}
\DeclareMathOperator{\Vol}{Vol}
\DeclareMathOperator{\lk}{lk}
\DeclareMathOperator{\st}{st}

\DeclareMathOperator{\spn}{span}
\DeclareMathOperator{\Ev}{E}
\DeclareMathOperator{\Sq}{Sq}
\DeclareMathOperator{\im}{im}
\DeclareMathOperator{\supp}{supp}

\newcommand{\F}{\mathbb F}
\newcommand{\kk}{\Bbbk}
\newcommand{\rank}{\operatorname{rank}}
\newcommand{\coker}{\operatorname{coker}}
\newcommand{\Tor}{\operatorname{Tor}}
\newcommand{\soc}{\operatorname{Soc}}
\newcommand{\Hh}{\widetilde H}
\newcommand{\setm}{\smallsetminus}
\newcommand{\KR}{\mathcal K}
\newcommand{\PR}{\mathcal P}
\newcommand{\topic}[1]{\par\medskip\noindent\textbf{#1}\enspace}
\newcommand{\arx}[1]{\href{https://arxiv.org/abs/#1}{arXiv:#1}}
\newcommand{\hal}[1]{\href{https://hal.science/#1}{#1}}

\title{Of links and rings}
\author[Karim Adiprasito]{Karim Adiprasito}
\author[Joel Hakavuori]{Joel Hakavuori}
\address{Sorbonne Universit\'e and Universit\'e Paris Cit\'e, CNRS, IMJ-PRG, F-75005 Paris, France}
\email{adiprasito@imj-prg.fr}
\email{hakavuori@imj-prg.fr}

\thanks{Second version, December 25, 2026.}

\begin{document}

\begin{abstract}
How does one get from two linked circles to the Lefschetz property? What is the Parseval-Rayleigh identity for volume polynomials, and why does it seem to behave like the van Kampen obstruction? 

We start with an oriented homology sphere over any field, and show that classes of complementary positive degrees in the face ring modulo linear parameters give cycles with exterior coefficients. Fill one and intersect the filling with the other. Their linking number is the degree of the product, up to sign. 

Now take the same class twice. In characteristic two, the van Kampen obstruction computes the middle square by a weighted count of crossings. In our example, $s^2\cdot t^2=(st)^2$ relates the linking of two circles to the parity of crossings between disjoint edges of $K_{3,3}$. Over $\mathbb{F}_2$ we obtain a formula for the middle Wu class of an even-dimensional small cover. Put the vertices on the moment curve and out comes the quadratic Parseval--Rayleigh identity.

The same square arises as a cup product with local coefficients. Changing coefficients, we prove Singer vanishing for virtually residually torsion-free nilpotent fundamental groups. This recovers also Gal's conjecture as recently proven by Choi.

In an appendix we survey some applications, and give some new ones. In particular, we give a sharp bound on $f_k/f_{k-1}$ for $k$-complexes embedded in $\mathbb{R}^{2k}$ and a crossing inequality for maps of $k$-complexes into $2k$-manifolds, and prove the Gr\"unbaum conjecture for almost and $\mathbb{F}_2$ embeddings.
\end{abstract}

\maketitle
\vspace{-9mm}
\begin{figure}[h!t]
  \centering
  \includegraphics[width=.65\textwidth]{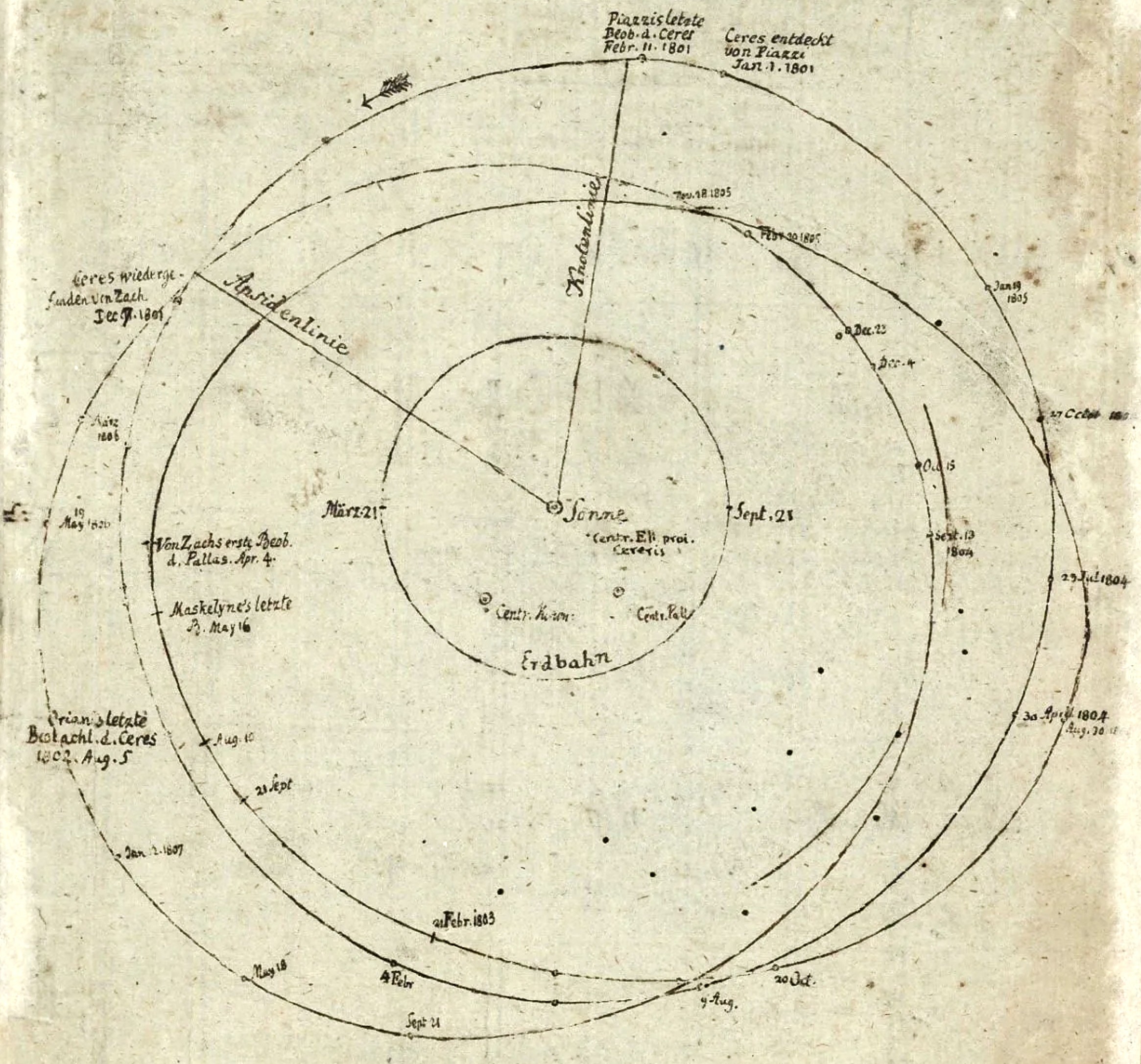}
  \label{fig:gauss}
\end{figure}

\enlargethispage{10mm}

\section{Introduction}

\begin{figure}[!ht]
\centering
\setlength{\unitlength}{.90pt}
\small
\definecolor{Cink}{HTML}{18587A}
\definecolor{Dink}{HTML}{AE461B}
\definecolor{edgeink}{HTML}{354558}
\newcommand{\sixvertices}{%
 \color{Cink}
 \put(0,0){\circle*{5.4}}\put(0,90){\circle*{5.4}}\put(120,60){\circle*{5.4}}
 \color{Dink}
 \put(150,0){\circle*{5.4}}\put(150,90){\circle*{5.4}}\put(30,60){\circle*{5.4}}
 \color{black}
 \put(-8,-3){\makebox(0,0){$1$}}\put(-8,93){\makebox(0,0){$2$}}
 \put(158,-3){\makebox(0,0){$4$}}\put(158,93){\makebox(0,0){$5$}}}
\begin{picture}(180,110)(-15,-10)
 \linethickness{1.35pt}
 \color{Cink}
 \polyline(70,72.5)(0,90)(0,0)(120,60)(80,70)
 \color{Dink}
 \polyline(71,39.5)(30,60)(150,90)(150,0)(79,35.5)
 \sixvertices
 \put(131,60){\makebox(0,0){$3$}}\put(19,60){\makebox(0,0){$6$}}
\end{picture}
\hspace{2.8em}
\begin{picture}(180,110)(-15,-10)
 \color{edgeink}\linethickness{.88pt}
 \polygon(0,0)(150,0)(120,60)(150,90)(0,90)(30,60)
 \Line(0,0)(150,90)\Line(0,90)(150,0)\Line(30,60)(120,60)
 \linethickness{1.1pt}
 \put(75,45){\circle{8}}\put(50,60){\circle{8}}\put(100,60){\circle{8}}
 \sixvertices
 \put(131,60){\makebox(0,0){$3$}}\put(19,60){\makebox(0,0){$6$}}
\end{picture}
\caption{The two circles in $C*D$ and a plane drawing of the remaining nine edges.}\label{fig:join}
\end{figure}
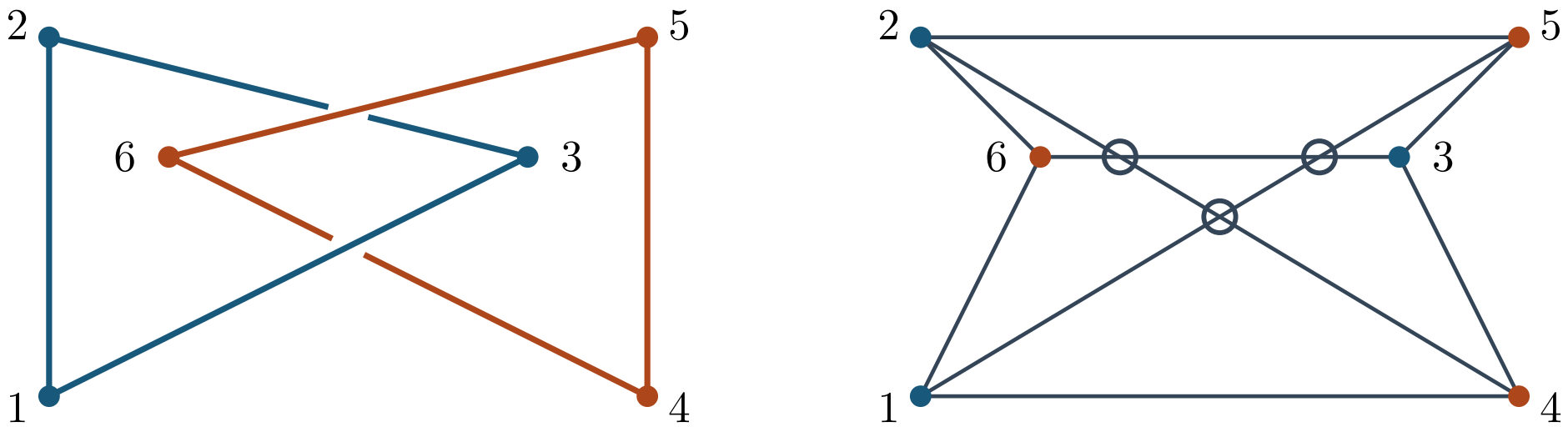

Consider the boundaries $C$ and $D$ of two triangles on disjoint vertex sets. Their join $C*D$ is a three-sphere, and if we remove the edges of the two triangles from its graph, then the nine remaining edges form the complete bipartite graph $K_{3,3}$ (see Figure~\ref{fig:join}).

In the three-sphere, the two circles link once. Indeed, the cone from $C$ to a point of $D$ meets $D$ only at its tip, where the link is the join of $C$ with the two directions along $D$. The drawing on the right has three crossings, and every general position drawing of $K_{3,3}$ has an odd number of crossings between disjoint edges. What relates these two counts?

To answer this, we give each vertex a variable $x_i$. The face ring sets a monomial to zero if its support is a nonface, and here the defining ideal is $(x_1x_2x_3,x_4x_5x_6)$. We give the vertices of $C$ the columns $e_1,e_2,-e_1-e_2$ and those of $D$ the columns $e_3,e_4,-e_3-e_4$. The four rows then give linear relations that identify the variables on $C$ with $s$ and those on $D$ with $t$. Over any field $\fld$, and with a choice of orientation, we obtain
\[
  \AR=\fld[s,t]/(s^3,t^3),\qquad \Vol(s^2t^2)=1.
\]

For $u\in\AR^2$, we put the weight $\Vol(u x_i x_j)$ on the edge $ij$. Each of the three basis monomials picks out one of the three groups of edges, with weight one there and zero elsewhere.
\[
 \begin{array}{c|ccc}
 u & t^2 & s^2 & st\\ \hline
 \text{edges of weight one} & C & D & K_{3,3}
 \end{array}
\]
The degree of the product of the first two classes is the linking number up to sign. But what does the square of the third class count?

Over $\Ft$, we recognize $\AR$ as the cohomology ring of $M=\R P^2\times\R P^2$, with $s,t$ pulled back from the two factors \cite[Sections~3.2 and~3.3]{Hat02}. The class $st$ is dual to the torus $\R P^1\times\R P^1$. If we move each projective line a little, then it meets the original line in one point, so that the two tori meet in one point as well. Moreover, we have $u^2=u\,st$ for every $u\in H^2(M;\Ft)$, and $st$ is therefore the second Wu class \cite{Wu50}.

Let us now draw the graph of $C*D$ in the plane. In Theorem~\ref{thm:van-kampen}, each crossing of disjoint edges contributes the product of their weights times the determinant of their four columns. For $u=st$ only $K_{3,3}$ remains, and as each disjoint pair uses two vertices from each triangle, its determinant is one. We conclude that
\[
 \#\{\text{crossings of disjoint edges of }K_{3,3}\}
        \equiv \langle (st)^2,[M]\rangle=1\pmod 2 .
\]
In other words, linking and crossing parity agree modulo two for the simple reason that \mbox{$t^2\cdot s^2=(st)^2$}.

\subsection{The pairing}
Consider an oriented homology $(d-1)$-sphere $\varSigma$ on $V$ over $\fld$, and choose columns $a_i\in E=\fld^d$ that form a basis on each facet. The rows of the resulting matrix give a linear system of parameters $\Theta$ for the face ring, and we write
\[
 \AR=\fld[\varSigma]/(\Theta),\qquad
 \Vol(x_F)=\varepsilon_F/\det(a_F)
\]
for the Artinian reduction and its degree map on facet monomials. Here, $x_F=\prod_{i\in F}x_i$ and $\varepsilon_F$ is the orientation of the ordered facet $F$.

Let $r+k=d$ with $r,k>0$. As in the example, we use $u\in\AR^r$ to weight the faces on $k$ vertices, multiply each weight by the exterior product of the corresponding columns, and form the chain
\[
 \omega_u(\sigma)=\Vol(u x_\sigma),\qquad
 Z_k(u)=\sum_{|\sigma|=k}\omega_u(\sigma)
         \left(\bigwedge_{i\in\sigma}a_i\right)\sigma .
\]
The weights $\omega_u$ satisfy an equilibrium equation at each face on $k-1$ vertices (see Lemma~\ref{lem:stress}), and such a system of weights is called a \emph{stress}. Wedging the equilibrium equation with the columns of a face makes the boundary there vanish, while wedging the coefficients of two simplices that share a vertex gives zero. We therefore obtain cycles that we can link even when their supports meet.

\begin{mthm}\label{thm:mixedlink}
Consider $u\in\AR^r$ and $v\in\AR^k$, and fill $Z_k(u)$ by a chain $B$ in $\varSigma$. With the local intersection convention of Section~\ref{sec:mixedlink}, and contracting the coefficients of $B$ and $Z_r(v)$ in that order by the determinant, we have
\[
       I(Z_r(v),B)=(-1)^{kr+\binom r2}\Vol(uv).
\]
This number is independent of the filling and of the local intersection pairing.
\end{mthm}

What if there are more than two stresses? We still fill just one of them. If $u_1,\ldots,u_q$ have positive degrees that add up to $d$, then intersecting a filling of the first stress cycle with all the others gives $\Vol(u_1\cdots u_q)$ up to sign (see Proposition~\ref{prp:several}). In this case, the exterior product kills every tuple of faces that all share a vertex.

For a complete simplicial fan, there is another way to separate the two stresses. We replace each face by the cone on its columns, translate one family of cones, and at each intersection multiply the two weights by the absolute determinant of the columns. The sum is again $\Vol(uv)$ (see Proposition~\ref{prp:displacement}). We can also recover the middle form, up to hyperbolic planes, from a diagonal form with one entry per facet (see Theorem~\ref{thm:facet-form}). Over the reals, this provides a signed count for its signature, which equals $h(-1)$ with the fan orientation.

\subsection{Wu, embeddings and the middle square}
How did a question about drawing a graph become a question about a Wu class? In the example, two parts of Wu's work meet. The first concerns embeddings, where one studies pairs of distinct points and the double cover that orders them \cite{Wu65,Sha57}. The second concerns self-intersection: In a Poincar\'e duality algebra of even formal dimension over $\Ft$, the middle square is represented by a class $v_k$ characterized by
\[
       \Vol(u^2)=\Vol(u v_k),\qquad \deg u=k,\quad d=2k.
\]
In the cohomology of a closed $2k$-manifold, this is Wu's identity for $\Sq^k$ \cite[formula~(1)]{Wu50}. We shall compute the pairing with $v_k$ by counting crossings of pairs of faces.

Let $\fld$ have characteristic two, let $d=2k$ with $k\ge1$, and let $X=\varSigma^{(k-1)}$. In the product of $Z_k(u)$ with itself, the determinant leaves only disjoint pairs, and counting each pair once we obtain a cycle $Z(u)$ on the unordered deleted product.

\begin{mthm}[The van Kampen--Parseval--Rayleigh formula]\label{thm:van-kampen}
Consider a PL map $f:X\to\R^{2k-2}$ in general position. Then, for every $u\in\AR^k$, we have
\[
 \Vol(u^2)=\big\langle\vk(X),Z(u)\big\rangle
  =\sum_{\{\sigma,\tau\}\ \mathrm{crossing\ under}\ f}
      \omega_u(\sigma)\omega_u(\tau)\det(a_{\sigma\sqcup\tau}).
\]
Here, $\vk(X)$ is the mod two van Kampen obstruction, and the sum counts disjoint pairs with an odd number of crossings.
\end{mthm}

For $k\ge2$, the operation on cochains that sums over the two orders is transfer, and it takes the linking class of the punctured sphere to the crossing class on $X$ (see Proposition~\ref{prp:transfer}). In characteristic $p$, we apply transfer to the linking of $p$ copies of the same stress. For $d=pk$, this computes $\Vol(u^p)$ on $p$-tuples of faces with no vertex common to them all, taken modulo cyclic permutation (see Theorem~\ref{thm:p-fold}).

There is also a direct proof of Theorem~\ref{thm:van-kampen}: A drawing adapted to the star of a face leaves just one crossing. A drawing on the moment curve, on the other hand, counts all interlacing pairs. Comparing the two drawings, we obtain the quadratic Parseval--Rayleigh identity in Section~\ref{sec:moment}. Over $\Ft$, we can read off $v_k$ from the even monomials of $\theta_1\cdots\theta_{2k}$. Over the field of generic parameters, the same calculation gives anisotropy, and hence face bounds and the weak Lefschetz property.

We can also let several vertices come together. Following the stresses in the limit, we obtain monotonicity of the $h$-vector under simplicial maps with acyclic fibres between Cohen--Macaulay complexes of the same dimension. For homology spheres, nonzero degree suffices, and in characteristic two we then obtain monotonicity of the $g$-vector as well (see Theorem~\ref{thm:monotonicity}).

In Appendix~\ref{app:applications} we return to drawings. How many $k$-faces can we draw in $\R^{2k}$ if every two disjoint $k$-faces cross an even number of times? Theorems~\ref{ratio} and~\ref{rank} give a sharp bound on $f_k/f_{k-1}$. If we drop the parity assumption, Theorem~\ref{crossing} gives a crossing inequality even for maps into $2k$-manifolds.

\subsection{Changing coefficients}
The determinant entered when we attached exterior products to faces. Instead, we can put the exterior algebra into a local system on the polyhedral product $(\R P^\infty,*)^\varSigma$. The ordinary product in $\AR$ is then a cup product with those coefficients (see Proposition~\ref{prp:face-square}). Assume now that the sphere is flag, that is, every clique spans a face. Changing the local system on the same space then changes the middle dimension from $h_k$ to $2^{|V|-2k}\gamma_k$, now over a division ring, and it is a different argument that detects this square.

We use this change of coefficients in Section~\ref{sec:tate} we prove Singer vanishing for all virtually residually torsion-free nilpotent groups (see Corollary~\ref{cor:singer}). For right-angled Coxeter groups, this recovers a recent result of Choi \cite{Cho26} and Gal's conjecture for flag $\Ft$-homology spheres. Here, we express each $\gamma_r$, up to a positive factor, as the dimension of a space of stresses obtained by imposing equilibrium successively on the links. The separation of translates used here is proven in Appendix~\ref{app:separation}, and in Remark~\ref{rem:choi} we compare the arguments and say what is more general.

Finally, what can go wrong over the rationals? In Appendix~\ref{app:surgery}, we apply the moment curve calculation to nine vertices. A half-integral correction to the intersection form makes it possible to put the complete three-skeleton into a rational homology six-sphere. The price we pay for this is two-torsion in the vertex links. The example of $\R P^3$ shows separately what two-torsion in the space itself can do to the middle form.

\medskip
\noindent\textbf{A personal, philosophical and historical remark by the first named author.}
This has been a dream project of mine. In my original paper
on the $g$-conjecture \cite{Adi18}, I had begun to understand
how to exploit the interplay between simplicial homology and
face rings to construct Lefschetz elements, through the notion
of biased pairings. But it relied on a rather tedious construction of ``nice'' neighborhoods that I called railways, and that I long sought to simplify to a readable form.

Papadakis and Petrotou \cite{PP20} then found a considerably
simpler approach, relying on an identity in characteristic two
that, to me at the time, seemed to come out of nowhere.
More recently, the three of us, together with Katz and Oba
\cite{AKOPP26}, gave a purely algebraic explanation of the
Parseval--Rayleigh identity using Frobenius twists, and
recovered their anisotropy theorem from it.

But I still felt there was a topological side to all this
that we were missing. What, after all, were we intersecting? What is the connection to the van Kampen obstruction that felt like it lurked somewhere?

Here we give what is, to us, a rather satisfying answer.
Both the pairing in the face ring and the quadratic
Parseval--Rayleigh identity emerge naturally from simplicial
intersection theory, and in particular we gain insight as to how and why homeomorphisms affect them. I find it rather wonderful that one
can start with two linked circles, without ever having
heard of a face ring, and arrive at Parseval--Rayleigh, generic Lefschetz theory and its impliciations.
Much of the inspiration for this came from the paper of
Pat\'ak and Tancer \cite{PT19}. This realizes van Kampen obstruction theory as an obstruction theory towards Lefschetz elements, as hoped by Nevo--Wagner \cite{NW09}. That we can even connect to the Singer vanishing and Gal's conjecture is especially nice. Of course, it is one of those things that in retrospect, starting from the intuition of biased pairing theory as pushing cycles into general position, is obvious or at least natural; but those may just be the best solutions anyway.

I hope you enjoy reading this paper. Coming up with the math has made us rather happy, above all because I feel it has improved our
understanding of these things. At least mine.

\textbf{Historical note on the cover picture.} Linking was considered early on for the orbits of
asteroids. Figure~\ref{fig:gauss} shows those of Ceres, Pallas and Juno, as drawn
by Gauss projected to
the plane of the Earth's orbit (\emph{Erdbahn}), with dates from 1801 to 1807.
On the left we see, from the outside in, Juno, Ceres and Pallas; on the right,
the order is reversed. From \cite{GauMs}, (cropped, contrast enhanced).

Of the first two, he wrote to Olbers on April 20, 1802: \emph{Diese
beiden Bahnen schl\"ossen einander ein} (These two orbits would enclose each
other). Three weeks later, he corrected himself and found that \emph{die beiden
Bahnen nicht einander wie Ringe einschliessen (wie ich durch eine bloss
oberfl\"achliche Ansicht gesagt hatte)} (the two orbits do not enclose each other
like rings, as I had said from a merely superficial view)~\cite[pp.~23
and~37]{OG00}. Juno, on the other hand, is linked with both.

In 1804, Gauss determined the region of the sky in which a planet can appear, its
\emph{Zodiacus}~\cite[pp.~106, 111 and~113]{Gau04}. For the orbit of the planet and that of the Earth,
he distinguished three cases: \emph{Entweder schliesst jene diese ein, oder diese
jene, oder beide einander (gleich Kettenringen)} (Either the former encloses the
latter, or the latter the former, or both enclose each other, like the rings of a
chain).
In the third case, the planet can appear everywhere, \emph{wie sich schon aus
Gr\"unden der Geometrie der Lage darthun l\"asst} (as can be shown already for
reasons of the geometry of position). In modern terms, the directions from one
orbit to the other define a map from the torus to the sphere, and the degree of
this map is the linking number. The corresponding integral is the formula that
Gauss noted down on January 22, 1833, for what he called a \emph{Hauptaufgabe}
(main task), namely \emph{die Umschlingungen zweier geschlossener oder
unendlicher Linien zu z\"ahlen} (to count the windings of two closed or infinite
lines around each other)~\cite{Gau33}. According to Epple, it probably goes back
to the work of 1804~\cite{Epp99}; Ricca and Nipoti propose a derivation from his
work on magnetism~\cite{RN11}.

According to investigations of Gould, a student of Gauss~\cite{Gou48}, there are
$25$ pairs among the nine asteroids known in 1848 \emph{welche Kettenringe
bilden} (which form rings of a chain), see~\cite[p.~65]{Listing}. Finally,
d'Arrest remarked in 1851 that the orbits, thought of \emph{k\"orperlich wie
Reifen} (materially, like hoops), \emph{dergestalt in einander hangen, da\ss{} man
vermittelst einer beliebigen die ganze Gruppe herausheben k\"onnte} (hang in each
other such that the whole group could be lifted out by means of any one of
them)~\cite[p.~30]{dA51}.

\section{From face rings to cycles}\label{sec:prelim}

\begin{cnvt}
All simplicial complexes are finite, except where covers or classifying spaces are involved. A simplicial complex $\varSigma$ of dimension $d-1$ is a \Defn{$\fld$-homology sphere} if for every face $\sigma$, including $\sigma=\emptyset$, the link $\lk_\varSigma\sigma$ has the $\fld$-homology of a sphere of dimension $d-1-|\sigma|$. We identify faces with their vertex sets, and $|\sigma|$ denotes the number of vertices. We work over an arbitrary field $\fld$ until Section~\ref{sec:vk}. Note that in characteristic two, the homology sphere conditions over $\fld$ and over $\Ft$ coincide.
\end{cnvt}

We use the conventions of \cite{Sta96,Lee96,AY21}. In particular, we write
\[
  h_\varDelta(t)=\sum_{\sigma\in\varDelta}t^{|\sigma|}(1-t)^{d-|\sigma|}
              =\sum_{j=0}^d h_j(\varDelta)t^j
\]
for a $(d-1)$-complex, and $f_j$ for the number of its faces of dimension $j$. For a Cohen--Macaulay complex, the $h_j$ are the dimensions of the graded pieces after reduction by a linear system of parameters \cite[Chapter~II]{Sta96}.

\subsection{Face rings and parameters} Consider a simplicial complex $\varDelta$ of dimension $d-1$ on the vertex set $V=[n]$, let $\fld[\x]=\fld[x_1,\dots,x_n]$, and let $\fld[\varDelta]=\fld[\x]/\IR_\varDelta$ denote its face ring, where the ideal $\IR_\varDelta$ is generated by the squarefree monomials on nonfaces. For a face $\sigma$, we write $x_\sigma=\prod_{v\in\sigma}x_v$, and for $\alpha\in\N^n$ we write $\x^\alpha=\prod x_v^{\alpha_v}$ and $\supp\alpha=\{v:\alpha_v>0\}$. A sequence $\Theta=(\theta_1,\dots,\theta_d)$ of linear forms $\theta_j=\sum_v a_{jv}x_v$ is a \Defn{linear system of parameters} (l.s.o.p.) for $\fld[\varDelta]$ if and only if for every face $\sigma$ the columns $a_v=(a_{1v},\dots,a_{dv})\in\fld^d$, $v\in\sigma$, are linearly independent \cite[Section III.2]{Sta96}. We define
\[\AR(\varDelta)=\AR^\ast(\varDelta;\Theta)=\fld[\varDelta]/(\Theta),\qquad [W]=\det(a_w)_{w\in W}\quad\text{for ordered}\ W\subseteq V,\ |W|=d.\]
For a linear form $\theta=\sum_v\theta(v)x_v$ in the span of $\Theta$, we also regard $\theta$ as the linear functional on $\fld^d$ with $\theta(a_v)=\theta(v)$.

We say that $\Theta$ is \Defn{generic over} a subfield $\fld_1\subseteq\fld$ if $\fld=\fld_1(a_{jv})$ and the $a_{jv}$ are algebraically independent over $\fld_1$. A property of $(\Theta,\ell)$ over an infinite field holds \Defn{generically} if it holds on a nonempty Zariski open set of parameters.

\begin{lem}\label{lem:sqfree}
For every l.s.o.p.\ $\Theta$, the space $\AR^j(\varDelta)$ is spanned by the monomials $x_\sigma$ with $\sigma\in\varDelta$ and $|\sigma|=j$.
\end{lem}

\begin{proof}
Consider a monomial $\x^\alpha$ of degree $j$ whose support $\tau$ is a face, and assume that $\alpha_v\ge2$ for some $v$. As the columns of $\tau$ are linearly independent, there is a form $\theta\in\spn\Theta$ such that $\theta(v)=1$ and $\theta(w)=0$ for $w\in\tau\ssm v$. In $\AR(\varDelta)$ we have $0=\x^{\alpha-e_v}\theta$, that is,
\[\x^\alpha\ =\ -\sum_{w\notin\tau}\theta(w)\,\x^{\alpha-e_v}x_w .\]
Each monomial on the right has support $\tau\cup w\supsetneq\tau$ or vanishes in $\fld[\varDelta]$. The claim follows by induction on $j-|\supp\alpha|$.
\end{proof}

\subsection{The degree map}
We fix an orientation of $\varSigma$, and write $\varepsilon_F$ for the coefficient of an ordered facet in the fundamental cycle, normalized to have coefficients $\pm1$. In characteristic two, all coefficients are one.

\begin{lem}\label{lem:vol}
Consider a $\fld$-homology $(d-1)$-sphere $\varSigma$ with l.s.o.p.\ $\Theta$. Then $\AR(\varSigma)$ is a Poincar\'e duality algebra with socle degree $d$. Moreover, there is a unique isomorphism $\Vol:\AR^d(\varSigma)\to\fld$ such that
\[
             \Vol(x_F)=\frac{\varepsilon_F}{[F]}
                 \qquad \text{for every facet }F.
\]
\end{lem}
\begin{proof}
The first assertion is the Gorenstein property \cite[Section~II.5]{Sta96}. For the second, we order two adjacent facets $F=R\cup v$ and $F'=R\cup w$ with the common ridge $R$ first in both. We then multiply the parameter relation given by the functional $\det(a_R,-)$ by $x_R$, and obtain
\[
                  [F]x_F+[F']x_{F'}=0.
\]
As the two orientation coefficients are opposite, it follows that $[F]x_F/\varepsilon_F$ is independent of the order and, by ridge connectivity, of the facet. As the squarefree monomials span the one-dimensional top degree, it is nonzero.
\end{proof}

For a field extension $\fld'\supseteq\fld$, we use the same letter for the degree map of $\AR(\varSigma)\otimes_\fld\fld'$, and we compose $\Vol$ with the projection $\fld[\x]_d\to\AR^d(\varSigma)$ without changing the notation.

\subsection{Stresses}

\begin{dfn}\label{dfn:stress}
Let $\varGamma$ be a simplicial complex on $V$, and let $(a_v)_{v\in V}$ be vectors in $\fld^m$. A \Defn{$k$-stress} on $\varGamma$ is a function $\omega$ on the $(k-1)$-faces of $\varGamma$ such that for every $(k-2)$-face $\rho$ we have
\[\sum_{v\in\lk_\varGamma\rho}\omega(\rho\cup v)\,a_v\ \in\ \spn\{a_w:\ w\in\rho\}.\]
A \Defn{linear stress} of degree $k$ for $\theta_j=\sum_va_{jv}x_v$, $j=1,\dots,m$, is a linear map $\Omega:\fld[\x]_k\to\fld$ that vanishes on $(\theta_1,\dots,\theta_m)_k$.
\end{dfn}

\begin{lem}\label{lem:stress}
Consider a $\fld$-homology $(d-1)$-sphere $\varSigma$ with l.s.o.p.\ $\Theta$, and let $0\le k\le d$ and $u\in\AR^{d-k}(\varSigma)$. Then the following hold.
\begin{compactenum}[\rm (1)]
\item $\Omega_u(g)=\Vol(u\,g)$ is a linear stress of degree $k$ that vanishes on $(\IR_\varSigma)_k$;
\item its squarefree part $\omega_u(\sigma)=\Vol(u\,x_\sigma)$ is a $k$-stress on $\varSigma$;
\item the map $u\mapsto\omega_u$ is injective.
\end{compactenum}
\end{lem}

\begin{proof}
The first claim is clear. For the second, let $\rho$ be a $(k-2)$-face, and consider a form $\theta\in\spn\Theta$ with $\theta(w)=0$ for $w\in\rho$. Then we have
\[0=\Vol(u\,x_\rho\,\theta)=\sum_{v\notin\rho}\theta(v)\Vol(u\,x_{\rho\cup v})=\theta\Big(\sum_{v\in\lk\rho}\omega_u(\rho\cup v)\,a_v\Big),\]
because $x_\rho x_v=0$ unless $\rho\cup v\in\varSigma$. This holds for all functionals $\theta$ that vanish on the columns of $\rho$, so that the sum lies in the span of these columns. For the third claim, observe that if $\omega_u=0$, then $\Vol(u\cdot\AR^k)=0$ by Lemma~\ref{lem:sqfree}, and therefore $u=0$ by Poincar\'e duality.
\end{proof}

In characteristic two, the converse holds as well: Every $k$-stress on $\varSigma$ arises in this way, as will follow from the squarefree cochains in Remark~\ref{rem:Lee}. We need this only for Theorem~\ref{thm:face-bounds}(3).

\subsection{The cycle of a stress}\label{ssc:stress-cycle}
The equilibrium equation at $\rho$ is an equality only modulo the span of the columns on $\rho$, but the exterior product with those columns turns it into a boundary equation. For $E=\fld^d$ and an ordered face $\sigma=[i_1,\ldots,i_k]$, we define
\[
 a_\sigma^\wedge=a_{i_1}\wedge\cdots\wedge a_{i_k},\qquad
 Z_k(u)=\sum_{|\sigma|=k}\omega_u(\sigma)\,a_\sigma^\wedge\,\sigma
             \in C_{k-1}(\varSigma;\textstyle\bigwedge^k E),
\]
where $k\ge1$ and $u\in\AR^{d-k}$. This formula works in any characteristic, as reordering $\sigma$ changes the signs of both factors together. If we write the omitted vertex first, then the boundary coefficient at $\rho$ is
\[
   \left(\sum_{i\in\lk\rho}\omega_u(\rho\cup i)\,a_i\right)
                    \wedge a_\rho^\wedge=0.
\]
In other words, $Z_k(u)$ is a reduced cycle, where for $k=1$ the equation says that the augmentation vanishes. Note that the same construction applies to any stress, whether or not it comes from a class $u$.

In Section~\ref{sec:mixedlink}, we fill this cycle and intersect the filling with another cycle. In Section~\ref{sec:self}, we take its product with itself instead, and contract the coefficients by the determinant.

\subsection{Links}
Restricting to a star corresponds to projecting the columns to a quotient. We orient the link of an ordered face $\sigma$ by placing $\sigma$ first in the facets that contain it.

\begin{lem}\label{lem:link}
Consider a $\fld$-homology $(d-1)$-sphere $\varSigma$ with l.s.o.p.\ $\Theta$, and a nonempty face $\sigma$. Then there are an l.s.o.p.\ $\Theta_\sigma$ of $\fld[\lk\sigma]$ and a surjection of graded rings $r_\sigma:\AR(\varSigma)\to\AR(\lk\sigma;\Theta_\sigma)$ with the following properties.
\begin{compactenum}[\rm (1)]
\item $x_\sigma a=0$ if and only if $r_\sigma a=0$;
\item there is a constant $c_\sigma\in\fld^\times$ such that $\Vol_\varSigma(x_\sigma\, a\, b)=c_\sigma\Vol_{\lk\sigma}(r_\sigma a\cdot r_\sigma b)$ whenever $\deg a+\deg b=d-|\sigma|$;
\item if $\Theta$ is generic over $\fld_1$, then $\Theta_\sigma$ is generic over a subfield $\fld_\sigma\supseteq\fld_1$.
\end{compactenum}
\end{lem}

\begin{proof}
We change the basis of $\spn\Theta$ in such a way that the columns of the vertices $v_1,\dots,v_s$ of $\sigma$ become the last $s$ unit vectors. Then the first $d-s$ new forms vanish on $\sigma$ and restrict to an l.s.o.p.\ $\Theta_\sigma$ of $\lk\sigma$, while the last $s$ forms eliminate $x_{v_1},\dots,x_{v_s}$ on the closed star. This identifies $\AR(\st\sigma;\Theta)$ with $\AR(\lk\sigma;\Theta_\sigma)$, and we let $r_\sigma$ be the restriction to the star.

Observe first that multiplication by $x_\sigma$ kills the kernel of $\fld[\varSigma]\to\fld[\st\sigma]$, so that $x_\sigma a$ depends only on $r_\sigma a$. It therefore suffices to show (2) on facet monomials, where it follows if we expand $[\sigma\sqcup G]$ along the columns of $\sigma$ for the facets $G$ of $\lk\sigma$. Using Poincar\'e duality of $\AR(\lk\sigma)$, we then obtain (1) from (2).

It remains to show (3). The change of basis depends only on the columns of $\sigma$. Over $\fld_1(a_{j v}:v\in\sigma)$, it is an invertible linear substitution of the remaining columns, and it follows that the entries of $\Theta_\sigma$ are algebraically independent over the field generated by $\fld_1$ and all other (transformed) entries.
\end{proof}

\section{Linking two stresses over an arbitrary field}\label{sec:mixedlink}

In the opening example, the supports of the two cycles were disjoint. We first specify how to intersect chains locally, and then explain why the same calculation works without that assumption.

We use the notation of Theorem~\ref{thm:mixedlink}, and let $n=d-1$, $U=Z_k(u)$ and $V=Z_r(v)$. The dimensions of $U$ and $V$ add up to $n-1$. We will fill $U$ by a $k$-chain $B$, and intersect $B$ with $V$.

\subsection{Local intersections}\label{ssc:local}
We spell out the chain convention in order to include homology spheres without any PL assumption. A local intersection pairing $I$ assigns an element of $\fld$ to any two scalar chains whose dimensions add up to $n$, is zero on disjoint simplices, and satisfies
\[
 I(\partial A,B)=I(A,\partial B),\qquad I(w,[\varSigma])=1
 \quad\text{for every vertex }w.
\]
The boundary identity concerns chains of positive dimensions that add up to $n+1$. We absorb the signs that depend on the dimension into $I$, so that $A\mapsto I(A,-)$ is a local chain map into cochains in reversed degrees, as in the dual-block construction.

To see that such a pairing exists, consider for a nonempty face $\sigma$ the space $D_\sigma$ of cochains supported on simplices that meet $\sigma$. For a nonempty $\tau\subseteq\sigma$, the intersection $\bigcap_{i\in\tau}D_{\{i\}}$ consists of the cochains supported on cofaces of $\tau$. If we order $\tau$ first, then this is the augmented cochain complex of $\lk\tau$ shifted by $|\tau|$, up to a sign in the differential. Its only cohomology is in degree $n$, and evaluation on $[\varSigma]$ identifies it with $\fld$, as a facet cochain evaluates nontrivially. Moreover, all inclusions among these intersections respect this identification. By the exact sequence for the sum of two subcomplexes, and induction on the number of summands, the same holds for $D_\sigma=\sum_{i\in\sigma}D_{\{i\}}$. Note that intersection distributes over sums here, because the spaces are coordinate subspaces.

We now choose $I(w,-)$ in $D_{\{w\}}^n$ of evaluation one, and inductively solve $\delta I(\sigma,-)=I(\partial\sigma,-)$ in $D_\sigma$. The right side is a cocycle, and for an edge its evaluation on the fundamental cycle is zero, so that we can find a solution in every step, which proves existence.

Any two such choices are locally chain homotopic. To see this, let $J$ denote their difference, and solve $\delta H(\sigma)=J(\sigma,-)-H(\partial\sigma)$ in $D_\sigma$ by the same induction, starting with the difference of the two vertex cochains. On two disjoint reduced cycles, the homotopy term vanishes by locality. Hence their scalar linking number, which we obtain by filling one of them and intersecting with the other, is independent of these choices.

To extend $I(V,B)$ to exterior coefficients, we multiply the scalar intersection of each pair of simplices by the determinant of their coefficients, with the coefficient from $B$ first.

\begin{proof}[Proof of Theorem~\ref{thm:mixedlink}]
A filling exists by the homology assumption, and its choice is immaterial: If $k<n$, then the difference of two fillings bounds, and if $k=n$, then it is a multiple of the fundamental cycle with vector coefficients, while $V$ has zero augmentation. By linearity, we may assume that $u=x_i u'$. Then the cycle $U$ is supported in the closed star of $i$, and we can use the filling $B=i*U$, where we cone with $i$ first and send faces that already contain $i$ to zero.

Consider a summand $i*\sigma$ of $B$ and a face $\tau$ of $V$. For this pair to contribute, $\tau$ must meet $i*\sigma$ by locality, but it must also avoid $\sigma$ because of the determinant, and it therefore contains $i$. If $r=1$, then we may take $u=x_i$, and obtain
\[
 I(V,B)=(-1)^k\Vol(vx_i)\sum_{\sigma}\varepsilon_{i*\sigma} I(i,i*\sigma)
        =(-1)^k\Vol(vx_i),
\]
which starts the induction.

Assume now that $r>1$. We give $L=\lk i$ the orientation obtained by writing $i$ first, and equip $\overline E=E/\fld a_i$ with the volume form $\overline{\det}(\bar w_1,\ldots,\bar w_{d-1})=\det(a_i,w_1,\ldots,w_{d-1})$. For the induced parameters on $L$, Lemma~\ref{lem:link} with these conventions provides us with the identity $\Vol_\varSigma(x_i g)=\Vol_L(r_i g)$, as one can see on facet monomials. Let $U'=Z_k(r_i u')$ and $V'=Z_{r-1}(r_i v)$ denote the corresponding cycles in the link. By the preceding calculation of supports, we have
\[
             I(V,B)=(-1)^k I(i*V',i*U'),
\]
where the right side is contracted using $\overline{\det}$, with the coefficients of $U'$ first. The sign arises when we move $a_i$ past $k$ columns.

On $L$, we use the pairing
\[
 I_L(A,D)=(-1)^{\dim A}\big(I(A,i*D)-I(i*A,D)\big).
\]
It vanishes on disjoint faces, and the identity $\partial(i*A)=A-i*\partial A$ in positive degrees gives its boundary rule. Consider now a vertex $w$ of $L$. As $\partial(i*[L])=[L]$, we obtain
\[
 I_L(w,[L])=I(w,i*[L])-I(w-i,i*[L])=I(i,[\varSigma])=1
\]
by locality, because $i*[L]$ agrees with $[\varSigma]$ on all facets that meet $i$. We conclude that $I_L$ is a local intersection pairing.

Consider now chains in $L$ with $\partial C=V'$ and $\partial D=U'$. Using the same boundary identity, with reduced cycles in dimension zero, we see that
\begin{align*}
 I(i*V',i*U')&=I(C,i*U')-I(i*C,U')\\
             &=(-1)^{r-1} I_L(C,U')=(-1)^{r-1} I_L(V',D).
\end{align*}
By induction, the last pairing, without its sign, equals
$(-1)^{k(r-1)+\binom{r-1}2}\Vol_L(r_i u'\,r_i v)$.
Combining these equations, we obtain the asserted sign, which finishes the proof.
\end{proof}

\begin{rem}[Closed manifolds]\label{rem:mixed-manifold}
The same formula holds on a closed connected oriented $\fld$-homology manifold, with the degree map of its fundamental class. Indeed, the construction of $I$ uses only the links of nonempty faces. Every class of positive degree is a sum of $x_i u_i$, and each corresponding cycle bounds by the same coning in the star, so that both cycles bound. Two choices of $B$ differ by a cycle, and $V$ pairs trivially with it by the boundary rule. The induction then takes place in a vertex link, which is a homology sphere. Moreover, the formula descends to the quotient by the radical of the degree pairing, as the elements of the radical have zero stress. Compare \cite{AY21} and Remark~\ref{sec:manifolds}. Similarly, one can also treat manifolds with boundary, but has to consider relative pairings.
\end{rem}

\begin{ex}[Think of joins]\label{ex:linked}
On $\partial\Delta^k*\partial\Delta^r$, we use the unit vectors and the negative of their sum separately in each block. Then $\AR=\fld[s,t]/(s^{k+1},t^{r+1})$, and we may orient in such a way that $\Vol(s^kt^r)=1$. On the first factor, the weights of $t^r$ are one on every facet, and wedging the columns gives the alternating signs of its boundary cycle, up to a common sign and a fixed volume element. The stress of $s^k$ does the same on the second factor. In other words, ordinary linking of the factors gives the entire calculation.
\end{ex}

\subsection{Disjoint supports}
Let us return to an oriented homology sphere. For scalar reduced cycles on disjoint supports, we use the same order of the arguments as in Theorem~\ref{thm:mixedlink} to define linking.
\begin{cor}\label{cor:link-rank}
Consider disjoint subcomplexes $Y,Z$ of $\varSigma$, and write $U_Y\subseteq\AR^r$ and $V_Z\subseteq\AR^k$ for the classes whose stress cycles are supported on $Y$ and $Z$, respectively. If the scalar linking pairing of $\widetilde H_{k-1}(Y;\fld)$ with $\widetilde H_{r-1}(Z;\fld)$ has rank $\lambda$, then we have
\[
  \operatorname{rank}\big((u,v)\mapsto\Vol(uv)\big|_{U_Y\times V_Z}\big)\le\binom dk\lambda,
  \qquad
  \dim U_Y+\dim V_Z\le h_k+\binom dk\lambda .
\]
In particular, stress spaces supported in disjoint balls are orthogonal.
\end{cor}
\begin{proof}
We fill the first cycle and intersect with the second. As the supports are disjoint, it follows from locality and the boundary rule that the result factors through reduced homology in both entries. For vector coefficients, this pairing is tensored with the perfect exterior pairing, which has rank $\binom dk$. It remains to apply Theorem~\ref{thm:mixedlink} and then Poincar\'e duality.
\end{proof}

\begin{rem}[Linking in the moment-angle complex]\label{rem:moment-link}
Inside $(D^2)^V$, consider those points whose coordinates lie on $S^1$ outside some face of $\varSigma$. This is the moment-angle complex $(D^2,S^1)^\varSigma$. For $C*D$, it is the product of two copies of $\partial((D^2)^3)$, and hence $S^5\times S^5$. The degree-five generators from the two factors multiply to the top class, and this is again the linking of $C$ and $D$, in dual bases.

To see the general relation, we partition the vertices of a PL $(d-1)$-sphere $\varSigma$ into two nonempty sets $A,B$, and let $Y,Z$ denote the full subcomplexes on them. We work modulo two, and let $k+r=d$ with $k,r>0$. The Hochster summands $\widetilde H^{k-1}(Y)$ and $\widetilde H^{r-1}(Z)$ occur in degrees $|A|+k$ and $|B|+r$ of $(D^2,S^1)^\varSigma$, and we claim that their cup pairing is dual to scalar linking in $\varSigma$.

To this end, we cut the sphere where the barycentric coordinates on $A$ sum to $1/2$. The halves retract onto $Y$ and $Z$ if we normalize the corresponding coordinates, and we write $p,q$ for these maps on the cut $H$. For cocycles $\alpha,\beta$ that represent classes in the two summands, the top product evaluates to
\[
             \langle p^*\alpha\smile q^*\beta,[H]\rangle .
\]
Indeed, each facet $\sigma\sqcup\tau$ with $k$ vertices in $A$ and $r$ in $B$ contributes $\alpha(\sigma)\beta(\tau)$ both in Baskakov's product formula \cite[Section~5.5]{DS07} and on the cell $\sigma\times\tau$ of $H$.

We now take the relative Poincar\'e dual of $\alpha$ in the $Y$-half, and push its boundary along $q$ to a cycle $z_\alpha$ in $Z$. The boundary formula for cap products identifies the displayed number with $\beta(z_\alpha)$ \cite[Section~3.3]{Hat02}. On the other hand, the linking of any reduced $(k-1)$-cycle $y$ in $Y$ with $z_\alpha$ is $\alpha(y)$. To see this, we extend the relative dual by the track of its boundary under the retraction, so that it fills $z_\alpha$ and meets $y$ with precisely this number.
\end{rem}

\section{Oriented intersections and the middle form}\label{sec:signed}

There are two useful ways to compute the pairing from the columns alone. We first evaluate polynomials at one point per facet. For real columns that form a complete fan, we can also intersect the two families of cones by translation.

In this section, let $\fld$ be an infinite field, let $\varSigma$ be an oriented $\fld$-homology $(d-1)$-sphere with $d=2k$, and let $\Theta$ be any l.s.o.p. We order each facet $F$, and write $\varepsilon_F$ for its coefficient in the fundamental cycle in this order, normalized to have coefficients $\pm1$, $A_F$ for the matrix of its columns, and $[F]=\det A_F$. Then we have $\Vol(x_F)=\varepsilon_F/[F]$ by Lemma~\ref{lem:vol}. We also write $B_\Theta$ for the form $(u,v)\mapsto\Vol(uv)$ on $\AR^k$.

Consider a vector $b\in\fld^d$ outside the spans of the ridges. For each facet, let $p_F$ be the point supported on $F$ such that $\Theta p_F=b$, and define
\[
   q_F(b)=\frac{\varepsilon_F}{[F]\prod_{v\in F}p_F(v)},\qquad
   r=\sum_{j<k} h_j(\varSigma).
\]
The following argument uses the index map of a multi-fan, see \cite[Section~4]{AM16}. In the quasitoric case, the signature formula below agrees with Panov's fixed point formula \cite[Corollary~3.2]{Pan99}.

\begin{thm}\label{thm:facet-form}
If $\operatorname{char}\fld\ne2$, then there is an isometry of symmetric bilinear forms
\[
    \mathop{\perp}\limits_{F\text{ facet}}\langle q_F(b)\rangle
       \ \cong\ B_\Theta\ \perp\ \mathbb H^{\perp r},
\]
where $\mathbb H$ denotes a hyperbolic plane.
\end{thm}

\begin{proof}
Observe first that for homogeneous $g\in\fld[\varSigma]$ the sum
\[
       L_b(g)=\sum_F q_F(b)\,g(p_F)
\]
is polynomial in $b$. To see this, consider the two facets through a ridge $R$, and order both with $R$ first in the same order. For $F=R\cup v$, we have $[F]p_F(v)=\det(a_R,b)$. On the hyperplane $\spn a_R$, the two points $p_F$ agree, while the two orientation coefficients are opposite, and it follows that the residues cancel. Note that within any one summand, the factors of the denominator are distinct up to scalars. Moreover, even if several ridges have the same span, their contributions cancel in pairs along that hyperplane. This proves polynomiality.

By homogeneity, $L_b$ vanishes below degree $d$. In degree $d$, it kills the parameter relations, as $L_b(\theta_i g)=b_i L_b(g)$, and takes the value $\varepsilon_F/[F]$ on $x_F$, so that it agrees there with $\Vol$.

We now lift a homogeneous basis of $\AR$ to the face ring, and evaluate its members at all the $p_F$. The Gram matrix of the resulting vectors with respect to the diagonal form above has zero blocks for degrees that sum to less than $d$, and the perfect Poincar\'e pairings for degrees that sum to $d$. It is therefore nonsingular, and as there are $\sum_j h_j=f_{d-1}$ vectors, they form a basis. The span $U$ of those of degree less than $k$ is totally isotropic, and by dimension $U^\perp$ consists of the span through degree $k$. It follows that the induced form on $U^\perp/U$ is precisely $B_\Theta$. In characteristic different from two, we can pair off a basis of $U$ with dual vectors, and subtract half their Gram matrix in the $U$-directions, which splits off $r$ hyperbolic planes.
\end{proof}

\begin{cor}\label{cor:signed-cones}
Over $\R$, let $C_\sigma^\circ=\{\sum_{i\in\sigma}t_i a_i:t_i>0\}$, with $C_\emptyset^\circ=\{0\}$. For complementary faces whose union is a facet, we orient their spans by their ordered columns, and write $I$ for the intersection number with these orientations, in the indicated order. Let $\varepsilon_{\sigma,\tau}$ denote the orientation coefficient of the facet ordered by concatenation. Then we have
\begin{align*}
 \operatorname{sign} B_\Theta
   &=\sum_{F}\varepsilon_F\operatorname{sgn}[F]\,
                (-1)^{|\{v\in F:p_F(v)<0\}|}\\
   &=\sum_{F}\ \sum_{\sigma\sqcup\tau=F}
          (-1)^{|\tau|}\varepsilon_{\sigma,\tau}
           I(C_\sigma^\circ,b+C_\tau^\circ),
\end{align*}
where the splittings in the second line are ordered.
\end{cor}

\begin{proof}
The first equality is Theorem~\ref{thm:facet-form}. For a fixed $F$, the only intersection is given by the positive and negative parts of $p_F$, respectively. Its sign is $\operatorname{sgn}\det(a_\sigma,a_\tau)$, and the second equality follows.
\end{proof}

By the Dehn--Sommerville equations, $h_\varSigma(t)$ is symmetric, and we define the $\gamma$-numbers by
\[
 h_\varSigma(t)=\sum_{i=0}^{\lfloor d/2\rfloor}
     \gamma_i(\varSigma)t^i(1+t)^{d-2i}
\]
as in \cite{Gal05}. For even $d=2k$, just one term survives at $t=-1$.

\begin{cor}\label{cor:fan-cd}
Assume that the cones of $\varSigma$ form a complete simplicial fan with distinct cones for distinct faces, oriented by $\varepsilon_F=\operatorname{sgn}[F]$. Then we have
\[
      \operatorname{sign} B_\Theta=h_\varSigma(-1)=(-1)^k\gamma_k(\varSigma).
\]
\end{cor}

\begin{proof}
We assign a face $\rho$ to the unique facet whose open cone contains $x+\delta b$ for $x\in C_\rho^\circ$ and sufficiently small $\delta>0$. This is possible because the fan is complete and the perturbation avoids all walls, and the assigned facet contains $\rho$. For a fixed facet $F$, the faces assigned to it are exactly
\[
    \{v\in F:p_F(v)<0\}\ \subseteq\ \rho\ \subseteq\ F ,
\]
as one can see in the coordinates of $F$. This interval contributes $t^{|\{v\in F:p_F(v)<0\}|}$ to $\sum_{\rho}t^{|\rho|}(1-t)^{d-|\rho|}$. It remains to set $t=-1$ and apply Corollary~\ref{cor:signed-cones}.
\end{proof}

\subsection{Displacing one stress}
On a complete fan, we can also recover the individual entries of the pairing by translation. This is the fan displacement rule of Fulton and Sturmfels \cite[Theorem~3.2]{FS97} in the normalization of stresses. We provide a proof for arbitrary real ray vectors, without rationality or a lattice. Note that here, the two faces may belong to different maximal cones.

\begin{prp}\label{prp:displacement}
Let $\varSigma$ be the underlying complex of a complete simplicial fan as above, now in $\R^d$ for any $d$, and let $r+k=d$ with $r,k>0$. For $u\in\AR^r$, let $\omega_u(\sigma)=\Vol(u x_\sigma)$, and similarly for $v\in\AR^k$. Then, for generic $b\in\R^d$, we have
\[
 \Vol(uv)=\sum_{\substack{|\sigma|=k,\ |\tau|=r\\
                  (b+C_\sigma^\circ)\cap C_\tau^\circ\ne\emptyset}}
    \omega_u(\sigma)\,\omega_v(\tau)\,|\det(a_\sigma,a_\tau)|.
\]
\end{prp}
\begin{proof}
A term with nonzero determinant occurs on the open cone generated by $-a_\sigma$ and $a_\tau$. We first show that the sum is constant as $b$ crosses a wall at a generic point. To this end, we group together the cones in which the wall is obtained by omitting one generator from $\sigma$, leaving $\sigma'$ and $\tau$. Let $\lambda(w)=\det(a_{\sigma'},w,a_\tau)$. When $b$ crosses from $\lambda<0$ to $\lambda>0$ in the relative interior of this wall, the change in this group is
\[
    -\omega_v(\tau)\sum_{i\in\lk\sigma'}\omega_u(\sigma'\cup i)\lambda(a_i)=0
\]
by equilibrium. For generators omitted from $\tau$, we obtain the same cancellation using $v$. Dependent terms have zero determinant, and we handle coincident walls by summing these cancellations. Finally, a polygonal path can avoid all faces of codimension at least two.

As the squarefree monomials span, we may assume that $u=x_\rho$ with $|\rho|=r$, and we let $b$ approach a point $q\in C_\rho^\circ$. We need only consider those $\sigma$ for which $\rho\cup\sigma$ is a face. If $q+x=y$ with $x\in C_\sigma$ and $y\in C_\tau$ in the closed cones, then the minimal cone containing $y$ contains $\rho$, as $q+x$ has positive coordinates on $\rho$ in $C_{\rho\cup\sigma}$. Hence $\tau=\rho$. The differences of closed polyhedral cones are closed, and it follows that the same restriction holds for all $b$ sufficiently near $q$.

Modulo the span of $\rho$, the cones that complete $\rho$ form a complete fan, as one can see by looking near $q$ in a transverse slice. There is therefore a unique complementary $\sigma$ for which $-b$ projects into the open image of $C_\sigma$. The resulting $x\in C_\sigma^\circ$ tends to zero, and $b+x$ lies in $C_\rho^\circ$. As $\Vol(x_\rho x_\sigma)=1/|\det(a_\sigma,a_\rho)|$, the only term left is $\omega_v(\rho)$.
\end{proof}

In the opening example, the two stresses live on complementary coordinate planes in $\R^4$, and each plane is tiled by the three cones of its triangle. A generic translate meets the other plane in one point, in the interior of a single cone on each side. As both weights and the absolute determinant are one, we have recovered the linking number of $C$ and $D$. In the basis $s^2,st,t^2$, the middle form is a hyperbolic plane on $s^2,t^2$ and $\langle1\rangle$ on $st$, of signature $1=h_{C*D}(-1)$.

\section{The van Kampen obstruction modulo two}\label{sec:vk}

We now ask for the self-intersection of a stress. In a drawing of a $(k-1)$-complex in $\R^{2k-2}$, interchanging the two faces changes the local intersection sign by $(-1)^{(k-1)^2}$ and the determinant by $(-1)^{k^2}$, so that their product changes sign. In characteristic two, however, we can count the pair without choosing an order. We therefore work in that characteristic through Section~\ref{sec:tate}, unless otherwise specified.

\subsection{Two drawings of the same graph}\label{ssc:five}
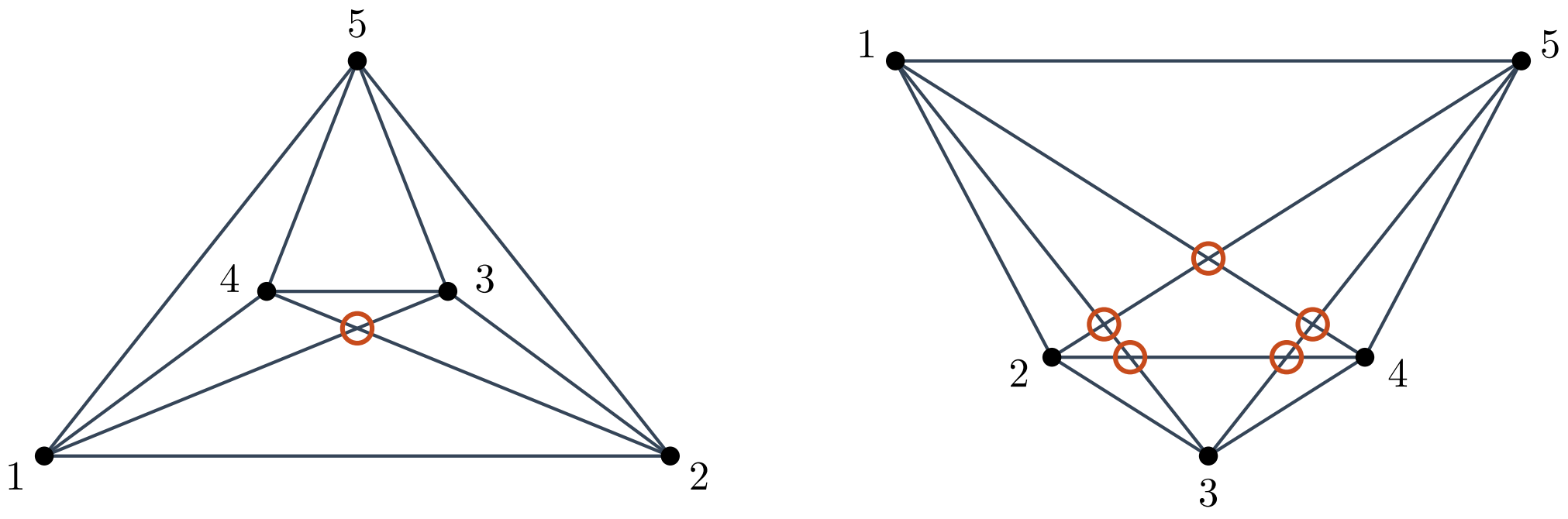
\begin{figure}[!ht]
\centering
\setlength{\unitlength}{1pt}
\small
\definecolor{fiveink}{HTML}{354558}
\definecolor{fiverings}{HTML}{C74B1C}
\newcommand{\fivepoint}[5]{%
  \put(#1,#2){\circle*{4.6}}%
  \put(#3,#4){\makebox(0,0){$#5$}}}
\newcommand{\fivering}[2]{%
  \put(#1,#2){\color{fiverings}\linethickness{1.15pt}\circle{7.2}}}
\begin{picture}(180,124)(-14,-13)
  \color{fiveink}\linethickness{.8pt}
  \polygon(0,0)(152,0)(76,96)
  \polyline(0,0)(54,40)(98,40)(152,0)
  \polyline(54,40)(76,96)(98,40)
  \Line(0,0)(98,40)\Line(152,0)(54,40)
  \fivering{76}{31.0204}
  \color{black}
  \fivepoint{0}{0}{-7}{-5}{1}
  \fivepoint{152}{0}{159}{-5}{2}
  \fivepoint{98}{40}{107}{43}{3}
  \fivepoint{54}{40}{45}{43}{4}
  \fivepoint{76}{96}{76}{105}{5}
\end{picture}
\hspace{2em}
\begin{picture}(180,124)(-14,-13)
  \color{fiveink}\linethickness{.8pt}
  \polygon(0,96)(38,24)(76,0)(114,24)(152,96)
  \polygon(0,96)(76,0)(152,96)(38,24)(114,24)
  \fivering{57}{24}\fivering{50.6667}{32}
  \fivering{76}{48}
  \fivering{101.3333}{32}\fivering{95}{24}
  \color{black}
  \fivepoint{0}{96}{-7}{100}{1}
  \fivepoint{38}{24}{30}{20}{2}
  \fivepoint{76}{0}{76}{-9}{3}
  \fivepoint{114}{24}{122}{20}{4}
  \fivepoint{152}{96}{159}{100}{5}
\end{picture}
\caption{Two drawings of $K_5$. Placing the vertices on a parabola gives five crossings.}\label{fig:five}
\end{figure}

What does a drawing of $K_5$ compute? With suitable weights on its edges, each drawing in Figure~\ref{fig:five} computes a self-intersection in a face ring.

Consider the boundary of the $4$-simplex, whose graph is $K_5$. Over a field $\fld$ of characteristic two, we choose $g_1,\ldots,g_4\ne0$, and let $g_5=1$ and $P=g_1g_2g_3g_4$. With the four parameters $\theta_i=x_i+g_i x_5$, we obtain
\[
 \AR=\fld[x_1,\ldots,x_5]/(x_1x_2x_3x_4x_5,\theta_1,\ldots,\theta_4)
       =\fld[t]/(t^5),\qquad x_i=g_i t .
\]
We normalize the degree by $\Vol(x_1x_2x_3x_4)=1$, so that $\Vol(t^4)=1/P$. The middle class $u=t^2$ then assigns to the edge $ij$ the weight
\[
                  \omega_u(ij)=\Vol(u x_i x_j)=g_i g_j/P .
\]
At each crossing, we multiply the two weights by the minor on the four vertices. Omitting the vertex $s$ gives the minor $g_s$, and each crossing therefore contributes $P/P^2=1/P$. On the left, only $13$ and $24$ cross, while on the right every four vertices contribute once. Both sums give $\Vol(u^2)$. But what is the relation between these two calculations and the coefficients of $\theta_1\theta_2\theta_3\theta_4$?

\subsection{Deleted products} Let $X$ be a simplicial complex. Its \Defn{ordered deleted product} $\Ord{X}$ is the cell complex with cells $\sigma\times\tau$ for nonempty disjoint faces $\sigma,\tau$, and with the boundary
\[\partial(\sigma\times\tau)\ =\ \sum_{\rho}\rho\times\tau\ +\ \sum_{\rho'}\sigma\times\rho'\pmod 2,\]
where $\rho$ and $\rho'$ run over the nonempty facets of $\sigma$ and $\tau$. The swap $\sigma\times\tau\mapsto\tau\times\sigma$ is free, and the quotient $\Sym{X}$, the \Defn{symmetric deleted product}, has the cells $\{\sigma,\tau\}$. We write $\pi:\Ord{X}\to\Sym{X}$ for the quotient map. If $X$ has dimension $k-1$, then both complexes have dimension at most
\[m\ =\ 2k-2,\]
so that every $m$-cochain is a cocycle. Chains have coefficients in $\fld$ and cochains in $\Ft$, paired in the obvious way.

\subsection{Crossing cocycles} Let $X$ have dimension $k-1$. A PL map $f:X\to\R^m$ is in \Defn{general position} if $f(\sigma)\cap f(\tau)=\emptyset$ for disjoint faces with $\dim\sigma+\dim\tau<m$, and if $f(\sigma)\cap f(\tau)$ is finite and transverse whenever $\dim\sigma+\dim\tau=m$. Its \Defn{crossing cocycle} is
\[\nu_f\{\sigma,\tau\}\ =\ \#\{(x,y)\in\sigma\times\tau:f(x)=f(y)\}\bmod 2 .\]
We say that $\{\sigma,\tau\}$ \Defn{crosses} under $f$ if $\nu_f\{\sigma,\tau\}=1$.

\begin{lem}[van Kampen, Shapiro, Wu]\label{lem:vk}
The class $\vk(X)=[\nu_f]$ is $w_1(\pi)^m$, the $m$-th power of the first Stiefel--Whitney class of the double cover. It is independent of $f$, natural with respect to restriction to subcomplexes, and zero if $X$ embeds in $\R^m$. Moreover, for $m>0$ its pullback to $\Ord{X}$ is zero.
\end{lem}
\begin{proof}
For $m=0$, the cochain is the constant one, and so is $w_1(\pi)^0$. Assume now that $m>0$. The difference $f(x)-f(y)$ changes sign when we exchange the points, and therefore defines a section of the sum of $m$ copies of the line bundle of $\pi$. Its zeros, counted modulo two on the top cells, give the top Stiefel--Whitney class $w_1(\pi)^m$ \cite{vK32,Sha57,Wu65,Mel09}. If $f$ is an embedding, then the section vanishes nowhere. On the ordered space, on the other hand, the cover pulls back to a trivial cover.
\end{proof}

For instance, the sum of all disjoint edge pairs is a cycle on the unordered deleted product of $K_5$, because each disjoint vertex--edge pair occurs twice in the boundary sum, once for each available endpoint of the second edge. Evaluating the class on this cycle, we obtain one by either drawing in Figure~\ref{fig:five}. On the ordered space, however, the pulled-back cocycle is a coboundary, and it is this distinction that will give additivity in Lemma~\ref{lem:additive}.

\subsection{The diagonal of a homology sphere}\label{ssc:diagonal}
To draw a star, we will replace $\R^m$ by a punctured homology sphere. A reader interested first in PL spheres can skip the proof of the next proposition: In our application to a PL sphere, the auxiliary sphere is $\partial\rho*\lk\rho$, and deleting a point from it gives $\R^m$. For a homology sphere, we require a Euclidean chart only at each crossing, and we count pairs of preimages modulo two. For comparison in the PL case see \cite{PT19}.

\begin{prp}\label{prp:homdiag}
Let $m=2a>0$, and consider a triangulated $\Ft$-homology $m$-sphere $B$ and a map $f:X\to B$ of an $a$-complex that misses a point of $B$. Assume that coincidences of disjoint faces occur only in the interiors of pairs of $a$-simplices, at finitely many transverse crossings in Euclidean charts of $B$. Then the crossing cochain represents $\vk(X)$. In particular, we have $\vk(X)=0$ for every $a$-dimensional subcomplex of $B$.
\end{prp}

\begin{proof}
Let $N=B\ssm\{\infty\}$ for a missed point, let $U=N^2\ssm\Delta_N$, and take coefficients in $\Ft$. We first compute the class dual to the diagonal. To this end, let $P=B^2$, $E=(B\times\{\infty\})\cup(\{\infty\}\times B)$ and $A=E\cup\Delta_B$. Using dual blocks, we obtain
\[
 H^i(N^2,U)=H^i(P\ssm E,P\ssm A)
 \ \cong\ H_{2m-i}(A,E)
 \ \cong\ H_{2m-i}(B,\{\infty\}).
\]
Here is the duality argument, compare \cite[Section~64]{Mun84}. We triangulate the triple compatibly, taking $\infty$ as a vertex. In the barycentric subdivision, the chains of simplices outside $E$, respectively $A$, model the two complements, as we can delete the barycentric coordinates on the removed subcomplex and renormalize. In the relative dual block filtration, the block of $\sigma\in A\ssm E$ is a cone on its subdivided link relative to its base. As $P$ is a homology $2m$-manifold, this pair contributes one generator in degree $2m-\dim\sigma$. Its incidences are the ordinary simplicial incidences with dimensions reversed, as one can see by taking the boundary of the sum of maximal flags in a block. This proves the displayed isomorphism, and in particular the only group is in degree $m$. The local homology sequence at $\infty$ also shows that $N$ is acyclic.

Now let the group $C_2$ of order two act by interchange, and write $t\in H^1(BC_2)$ for the generator. The cohomology spectral sequence of the Borel construction of the pair \cite[Chapter~5]{McC01} has only row $m$, so that the relative equivariant group is a free $\Ft[t]$-module on a class $D$ of degree $m$ that lifts the ordinary generator. The absolute group is $H^*_{C_2}(N^2)=\Ft[t]$, and we claim that the image of $D$ is $t^m$. Otherwise, $\Ft[t]$ would inject into $H^*_{C_2}(U)=H^*(U/C_2)$, which is impossible because the latter quotient has finite dimension: After equivariant subdivision, the complement of $A$ retracts onto a finite free subcomplex in the barycentric subdivision. We conclude that
\[
                        H^*(U/C_2)=\Ft[t]/(t^m).
\]
Restriction to a Euclidean ball in $N$ still maps $D$ to $t^m$. For that ball, the ordinary relative cohomology of the square modulo the complement of the diagonal is again a single copy of $\Ft$ in degree $m$, by the normal disk pair. The same one-row argument then shows that $D$ restricts to the ordinary local diagonal generator if we forget equivariance.

It remains to pull $D$ back by $f\times f$ on $\Ord{X}$ relative to its $(m-1)$-skeleton. As the action is free, we obtain a cellular cochain on $\Sym{X}$, whose value on a cell is computed on either ordered lift. By excision, each transverse coincidence contributes one. The absolute class is the pullback of $t^m$ by the classifying map of $\pi$, and hence $\vk(X)$ by \cite[Section~3]{Mel09}. For the inclusion of a subcomplex, there are no coincidences of disjoint faces.
\end{proof}

\section{The self-intersection of a stress}\label{sec:self}

\subsection{The unordered cycle} Throughout this section, $\varSigma$ is an $\Ft$-homology $(2k-1)$-sphere on the vertex set $V$, $\Theta$ is an l.s.o.p.\ over $\fld$, and we write $\AR=\AR(\varSigma)$ and
\[X=\varSigma^{(k-1)},\qquad m=2k-2 .\]
For disjoint $(k-1)$-faces $\sigma,\tau$, the set $\sigma\sqcup\tau$ has $2k$ elements, and $[\sigma\sqcup\tau]$ is the corresponding maximal minor of $\Theta$.

\begin{dfn}
For $u,u'\in\AR^k$, we define the chains
\begin{align*}
Z(u,u')\ &=\ \sum_{\sigma\times\tau}\omega_u(\sigma)\,\omega_{u'}(\tau)\,[\sigma\sqcup\tau]\ \sigma\times\tau\ \in C_m(\Ord{X};\fld),\\
Z(u)\ &=\ \sum_{\{\sigma,\tau\}}\omega_u(\sigma)\,\omega_u(\tau)\,[\sigma\sqcup\tau]\ \{\sigma,\tau\}\ \in C_m(\Sym{X};\fld),
\end{align*}
where we sum over ordered, respectively unordered, pairs of disjoint $(k-1)$-faces.
\end{dfn}

\begin{prp}[From stresses to the deleted product]\label{prp:cycle}
Both chains are cycles. The same holds for any two $k$-stresses on a simplicial complex with columns in $\fld^{2k}$.
\end{prp}

\begin{proof}
We take the product of the cycles $Z_k(u)$ and $Z_k(u')$ of Section~\ref{ssc:stress-cycle}, and pair their coefficients by
\[
  \textstyle\bigwedge^k E\otimes\bigwedge^k E\longrightarrow\fld,
              \qquad a_\sigma^\wedge\otimes a_\tau^\wedge\longmapsto
                       \det(a_\sigma,a_\tau).
\]
If the two faces share a vertex, then the determinant has a repeated column. The product is therefore supported in the ordered deleted product, where it is exactly $Z(u,u')$.

For $u'=u$, the coefficients on the two lifts of each cell are equal. The chain transfer $\pi^!$, which sends a cell to the sum of its two lifts, then satisfies
\[
                     \pi^!Z(u)=Z(u,u).
\]
As it commutes with the boundary and is injective on chains, we conclude that $\partial Z(u)=0$. Note that this proof used only equilibrium.
\end{proof}

Unfortunately, pushing $Z(u,u)$ down would give zero, as each pair would occur twice. It is the transfer identity that tells us how to count the pair once.

By Lemma~\ref{lem:vk}, the number
\[I(u)\ :=\ \big\langle\vk(X),Z(u)\big\rangle\ =\ \sum_{\{\sigma,\tau\}}\nu_f\{\sigma,\tau\}\ \omega_u(\sigma)\,\omega_u(\tau)\,[\sigma\sqcup\tau]\]
does not depend on the map $f$ in general position, because a coboundary $\delta\eta$ pairs with the cycle $Z(u)$ to $\langle\eta,\partial Z(u)\rangle=0$. We call $I(u)$ the \Defn{van Kampen self-intersection} of the stress of $u$.

\begin{lem}\label{lem:additive}
For $u,u'\in\AR^k$ and $c\in\fld$, we have $I(u+u')=I(u)+I(u')$ and $I(cu)=c^2I(u)$.
\end{lem}

\begin{proof}
Homogeneity is clear. To see additivity, observe that the defect $I(u+u')-I(u)-I(u')$ is
\[\sum_{\{\sigma,\tau\}}\nu_f\{\sigma,\tau\}\big(\omega_u(\sigma)\omega_{u'}(\tau)+\omega_{u'}(\sigma)\omega_u(\tau)\big)[\sigma\sqcup\tau]\ =\ \big\langle\pi^\ast\nu_f,\,Z(u,u')\big\rangle .\]
For $k\ge2$, the cochain $\pi^\ast\nu_f$ is a coboundary by Lemma~\ref{lem:vk}, while $Z(u,u')$ is a cycle by Proposition~\ref{prp:cycle}, so that the defect vanishes. For $k=1$, the target is a point, $\nu\equiv1$, and the defect is $\sum_{v\neq w}\omega_u(v)\omega_{u'}(w)\det(a_v,a_w)=\det\big(\sum_v\omega_u(v)a_v,\sum_w\omega_{u'}(w)a_w\big)=0$, as equilibrium at the empty face says that $\sum_v\omega_u(v)a_v=0$.
\end{proof}

\subsection{The single crossing}
\begin{proof}[Proof of Theorem~\ref{thm:van-kampen}]
\emph{Reduction to monomials.}
Both sides are additive, and scale by $c^2$ under multiplication of $u$ by $c$. By Lemma~\ref{lem:sqfree}, it therefore suffices to consider $u=x_\rho$ with $|\rho|=k$.

\emph{The case $k=1$.}
Here, $\varSigma$ is a cycle, and we consider $u=x_v$ and the neighbours $g,h$ of $v$. The stress $\omega=\omega_{x_v}$ is supported on $\{v,g,h\}$ with $\omega(g)=1/[vg]$ and $\omega(h)=1/[vh]$. As the target is a point, every pair crosses. The first two terms below cancel, and we obtain
\[
 I(x_v)=\omega(v)\omega(g)[vg]+\omega(v)\omega(h)[vh]+\omega(g)\omega(h)[gh]
          =\frac{[gh]}{[vg][vh]} .
\]
On the other hand, the form $\theta=\det(a_g,\cdot)/[gv]$ has $\theta(g)=0$ and $\theta(v)=1$, and therefore $0=x_v\theta=x_v^2+\theta(h)x_vx_h$ in $\AR$. It follows that $\Vol(x_v^2)=\theta(h)/[vh]=[gh]/([gv][vh])$.

\emph{Localization for $k\ge2$.} The stress $\omega=\omega_{x_\rho}$ vanishes on faces outside the star $\st\rho=\rho\ast\varLambda$, $\varLambda=\lk\rho$, because $x_\rho x_\sigma=0$ unless $\rho\cup\sigma\in\varSigma$. Hence $Z(x_\rho)$ is a cycle of $\Sym{Y}$ for $Y=(\st\rho)^{(k-1)}$, and by naturality we may compute $I(x_\rho)=\langle\vk(Y),Z(x_\rho)\rangle$ with any map of $Y$ in general position.

\emph{The adapted map.} The join $B=\partial\rho\ast\varLambda$ is an $\Ft$-homology $(2k-2)$-sphere, and $Y=B^{(k-1)}\cup\rho$. Consider a point $w$ in the relative interior of one facet $\gamma$ of $\varLambda$. We map $B^{(k-1)}$ identically to $B$, and map $\rho$ to the cone $\partial\rho\ast w$ by coning its boundary from its barycentre. By dimension, the image misses a point. The only coincidence of disjoint faces is the pair $\{\rho,\gamma\}$ at $w$. Locally, $B$ is the product of the interior of $\gamma$ with the open cone on $\partial\rho$, and the two sheets are the coordinate factors, so that this crossing has index one.

\emph{Evaluation.} By Proposition~\ref{prp:homdiag}, we may use this single crossing to evaluate $\vk(Y)$. As $\rho\sqcup\gamma$ is a facet, Lemma~\ref{lem:vol} gives
\[
 I(x_\rho)=\omega(\rho)\,\omega(\gamma)\,[\rho\sqcup\gamma]
           =\omega(\rho)=\Vol(x_\rho^2).\qedhere
\]
\end{proof}

Let us look again at the left of Figure~\ref{fig:five}. For $\rho=13$, the link $\lk\rho$ is the triangle boundary $245$. Erasing $13$ leaves the graph of its suspension, with $1$ and $3$ on opposite sides of the triangle, and putting $13$ back gives exactly the crossing with $\gamma=24$ used in the proof. In the notation of Section~\ref{ssc:five}, we have $x_\rho=g_1g_3 t^2$.

\begin{ex}[van Kampen--Flores, {\cite{vK32,Flo33}}]\label{ex:vKF}
Let $\varSigma=\partial\Delta^{2k}$ on $V=[2k+1]$. As its only nonface is $V$, the linear stresses of degree $k$ are the functionals on polynomials of degree $k$ on the line $\ker\Theta\subseteq\fld^V$. By Cramer's rule, this line is spanned by $g$ with $g_v=[V\ssm v]$, as there are no signs in characteristic two. If $u\neq0$, it follows that $\omega_u(\sigma)=c\,g^\sigma$ for some $c\neq0$, and for disjoint $(k-1)$-faces $\sigma,\tau$ with $V\ssm(\sigma\sqcup\tau)=\{w\}$ the product
\[\omega_u(\sigma)\,\omega_u(\tau)\,[\sigma\sqcup\tau]\ =\ c^2\prod_{v\neq w}g_v\cdot g_w\ =\ c^2\prod_{v}g_v\ \neq\ 0\]
does not depend on the pair. As $\AR^k(\varSigma)\cong\fld$ is a Poincar\'e duality space, we have $\Vol(u^2)\neq0$. Hence Theorem~\ref{thm:van-kampen} says that every general position map of the $(k-1)$-skeleton of $\Delta^{2k}$ into $\R^{2k-2}$ has an odd total number of crossings between disjoint faces. For $k=2$, this recovers the odd crossing count for the graph in Figure~\ref{fig:five}.
\end{ex}

\subsection{From linking to the van Kampen class}\label{ssc:transfer}
There is a direct map between the two calculations of $\Vol(u^2)$ in characteristic two. Recall that in Proposition~\ref{prp:cycle} we lifted the unordered chain to ordered pairs. We now go the other way on cochains. For a cochain $g$ on the ordered deleted product, the transfer $\operatorname{tr}g$ sums its values on the two lifts of each cell, so that
\[
 \langle \operatorname{tr} g,Z(u)\rangle
       =\langle g,\pi^!Z(u)\rangle
       =\langle g,Z(u,u)\rangle.
\]
The critical point is to identify the class that we obtain when $g$ computes linking.

\begin{prp}\label{prp:transfer}
Let $n=2k-1$ with $k\ge2$, and let $X=\varSigma^{(k-1)}$. Puncture the $\Ft$-homology sphere $\varSigma$ in the interior of a facet to obtain $N$, and let $U=N^2\ssm\Delta_N$. Then the transfer of the generator of $H^{n-1}(U;\Ft)$ to $U/C_2$ restricts to $\vk(X)$ on $\Sym{X}$. Moreover, its evaluation on $Z(u)$ is the linking number of $Z_k(u)$ with itself.
\end{prp}
\begin{proof}
We use mod two cochains, and extend scalars for the stresses. Consider a singular cocycle $c$ that represents the diagonal generator in
$H^n(\varSigma^2,\varSigma^2\ssm\Delta_\varSigma;\Ft)$. The dual blocks of Proposition~\ref{prp:homdiag}, now without the puncture, identify it with the fundamental class of the diagonal. In any regular ball, its restriction is the local diagonal generator, as the fundamental chain restricts to the local fundamental class. Using the chain cross product, we see that $I(A,B)=c(B\times A)$ is a local intersection pairing. Indeed, $[\varSigma]\times\{w\}$ has evaluation one for a regular point $w$ by a single transverse intersection, and the slices for any two points are homologous.

On $N^2$, we can write $c=\delta g$ by acyclicity. The connecting homomorphism sends $[g|_U]$ to the relative diagonal generator, so that $[g|_U]$ generates $H^{n-1}(U;\Ft)$. The calculation of $H^*(U/C_2)$ in Proposition~\ref{prp:homdiag} works in odd dimension as well, where it gives $\Ft[t]/(t^n)$. The exact sequence of cochains of the double cover, with pullback followed by summation on the two lifts, then provides us with
\[
 H^{n-1}(U;\Ft)\xrightarrow{\operatorname{tr}}
 H^{n-1}(U/C_2;\Ft)\longrightarrow H^n(U/C_2;\Ft)=0 .
\]
Hence $\operatorname{tr}[g|_U]=t^{n-1}$, and the restriction of this class is $\vk(X)$.

Finally, let $Z=Z_k(u)$, and choose $\partial B=Z$ in the complement of the open facet, which is a deformation retract of $N$. If we contract coefficients by the determinant throughout, then by Theorem~\ref{thm:mixedlink} we have
\[
 \Vol(u^2)=c(B\times Z)=g(Z\times Z)
          =\langle\operatorname{tr}[g|_U],Z(u)\rangle .
\]
To see the last equality, observe that the determinant removes all pairs that share a vertex. The resulting ordered chain is exactly the sum of the two lifts of each term of $Z(u)$, that is, the chain transfer. This proves Theorem~\ref{thm:van-kampen} again for $k\ge2$.
\end{proof}

\subsection{Several factors}\label{ssc:several}
We now extend Theorem~\ref{thm:mixedlink} to several factors, which we will need for Theorem~\ref{thm:p-fold}. To this end, we leave characteristic two and return to an arbitrary field $\fld$ and an oriented $\fld$-homology sphere $\varSigma$ of dimension $n=d-1$. For $q\ge2$, let $\varSigma^q_\Delta$ consist of the product cells $\sigma_1\times\cdots\times\sigma_q$ with no vertex common to all the $\sigma_j$.

The complement of the diagonal in $\varSigma^q$ retracts equivariantly onto $\varSigma^q_\Delta$. To see this, consider points $x_1,\ldots,x_q$ in barycentric coordinates, and let $b_v=\min_j x_{jv}$. Off the diagonal, we have $\sum_v b_v<1$, and the deformation
\[
       x_j\longmapsto\frac{x_j-tb}{1-t\sum_v b_v},\qquad 0\le t\le1,
\]
stays in each face and fixes $\varSigma^q_\Delta$. At $t=1$, each vertex has coordinate zero in at least one factor.

By duality, as in Proposition~\ref{prp:homdiag}, evaluation on $[\varSigma]^{q-1}\times w$ identifies $H^{(q-1)n}(\varSigma^q,\varSigma^q_\Delta;\fld)$ with $\fld$. Indeed, for $w$ in the interior of a facet there is a single transverse intersection with the diagonal, and all such slices are homologous to the slice at any vertex, as in Proposition~\ref{prp:transfer}. Let $c_q$ denote a relative cocycle of evaluation one.

\begin{prp}[Linking several stresses]\label{prp:several}
Let $u_j\in\AR^{k_j}$ with $k_j\ge1$ and $\sum_{j=1}^q k_j=d$, let $Z_j=Z_{d-k_j}(u_j)$, and fill $Z_1$ by a chain $B$ in $\varSigma$. We identify $\bigwedge^{d-k_j}E$ with $\bigwedge^{k_j}E^*$ by $\xi\mapsto\det(\xi\wedge\,\cdot\,)$. Contracting the coefficients in order by the exterior product into $\bigwedge^dE^*=\fld$, we have
\begin{equation}\label{eq:several}
 c_q(B\times Z_2\times\cdots\times Z_q)=\pm\Vol(u_1\cdots u_q).
\end{equation}
The sign depends only on the ordered degrees $k_1,\ldots,k_q$, and is computed in Appendix~\ref{app:signs}. The left side is independent of the filling and of the choice of normalized cocycle.
\end{prp}

\begin{proof}
If the faces have a common vertex $i$, then all the forms come from $E/\fld a_i$, and their exterior product vanishes. The contracted product $Z_1\times\cdots\times Z_q$ is therefore supported on $\varSigma^q_\Delta$. Changing $c_q$ by a relative coboundary $\delta h$ changes the left side of \eqref{eq:several} by $h(Z_1\times\cdots\times Z_q)=0$. Moreover, two fillings differ by a cycle, whose product with $Z_2\times\cdots\times Z_q$ bounds because $Z_2$ bounds.

For $q=2$, this is Theorem~\ref{thm:mixedlink}. For $q\ge3$, we use induction on $d$. By linearity, we may assume that $u_1=x_iu'$ and $B=i*Z_1$, as in the proof of that theorem. In a nonzero term $(i*\sigma)\times\tau_2\times\cdots\times\tau_q$, the faces have a common vertex, but $\sigma,\tau_2,\ldots,\tau_q$ have none, and it follows that $i$ lies in every $\tau_j$. We orient $L=\lk i$ by putting $i$ first, and give $\overline E=E/\fld a_i$ the volume form $\det(a_i,\,\cdot\,)$, as in the proof of Theorem~\ref{thm:mixedlink}. Consider the link cycles $W_1=Z_{d-k_1}(r_iu')$ and $W_j=Z_{d-1-k_j}(r_iu_j)$, $j\ge2$. If we contract with $a_i$ first, then the left side of \eqref{eq:several} becomes $\pm c_q(i*W_1\times\cdots\times i*W_q)$, now contracted over $\overline E$.

For a product $A=A_1\times\cdots\times A_q$ of chains in $L$, we define
\[
 P(A)=(-1)^\kappa(i*A_1\times\cdots\times i*A_q),
 \qquad \kappa=\sum_j(q-j)\dim A_j .
\]
Let $R(A)$ denote the sum of the terms of $\partial P(A)$ in which one cone $i*A_j$ is replaced by its base $A_j$, with their boundary signs. On the tensor product of augmented chains, with $i*\emptyset=i$, the identity $\partial(i*A_j)=A_j-i*\partial A_j$ gives
\[
 \partial P=R+(-1)^qP\partial,\qquad
 \partial R=(-1)^{q-1}R\partial .
\]
It follows that $c^L=c_qR$ is a cocycle on the ordinary product cells of $L^q$, as no cell of dimension $(q-1)(n-1)+1$ has a factor of dimension zero. It vanishes on $L^q_\Delta$, because each term has a factor in $L$ and therefore cannot have $i$ as a common vertex.

To normalize $c^L$, consider a vertex $w$ of $L$ and evaluate $c_q$ on $\partial\big((i*[L])^{q-1}\times(i*w)\big)$. The base terms give $\pm c^L([L]^{q-1}\times w)$, and the only remaining term comes from $\partial(i*w)=w-i$. Hence we have
\[
 c^L([L]^{q-1}\times w)
   =\pm c_q((i*[L])^{q-1}\times i)
   =\pm c_q([\varSigma]^{q-1}\times i)=\pm1,
\]
because only facets that contain $i$ contribute. In other words, $\pm c^L$ may serve as the normalized cocycle for $L$. If $\partial C=W_1$ in $L$, then we evaluate $c_q$ on $\partial(i*C\times i*W_2\times\cdots\times i*W_q)$. As the $W_j$ are reduced cycles, we obtain
\begin{equation}\label{eq:cones}
 c_q(i*W_1\times\cdots\times i*W_q)=\pm c^L(C\times W_2\times\cdots\times W_q).
\end{equation}
If $k_1>1$, then such a $C$ exists, and the claim follows from \eqref{eq:several} for $L$.

It remains to consider the case $k_1=1$, where we may take $u'=1$. Then $W_1$ is $[L]$ with a coefficient of volume one, which contributes the scalar $1$ to the contraction. Here, we may replace $i*[L]$ by $[\varSigma]$: If a facet without $i$ contributes, then it has a vertex that lies in all the other faces as well, and the contraction over $\overline E$ vanishes. But $c_q([\varSigma]\times\,\cdot\,)$ is a cocycle as above for $q-1$ factors. Applying \eqref{eq:cones} to these $q-1$ factors, and filling $W_2$ in $L$, we again obtain the claim from \eqref{eq:several} for $L$.
\end{proof}

\section{The moment curve and the Parseval--Rayleigh identity}\label{sec:moment}

The adapted map made one crossing visible for one monomial. We return to characteristic two, and now use one drawing for all stresses at once. As before, let $m=2k-2$.

\subsection{The moment curve} For $m=0$, we use the map to a point. Otherwise, let $\gamma(t)=(t,t^2,\dots,t^m)$, and place the vertices $v_1<\dots<v_n$ at $\gamma(t_1),\dots,\gamma(t_n)$ with $t_1<\dots<t_n$. We say that two disjoint sets $\sigma,\tau$ of $k$ vertices \Defn{interlace} if their elements alternate in the order of $V$. For a set $W$ of $2k$ vertices, let $W_{\mathrm{odd}}$ and $W_{\mathrm{even}}$ denote its elements in odd and even positions.

\begin{lem}\label{lem:moment}
The moment curve placement is in general position, and two disjoint $(k-1)$-simplices cross if and only if they interlace. On the complete skeleton, the crossing pairs are exactly the pairs $\{W_{\mathrm{odd}},W_{\mathrm{even}}\}$ with $|W|=2k$.
\end{lem}

\begin{proof}
For $m=0$, the assertion is immediate. By the Vandermonde determinant, any $m+1$ points of the curve are affinely independent. The affine dependence of $m+2$ points $\gamma(t_i)$, $i\in W$, has the coefficients $\lambda_i=\prod_{j\in W\ssm i}(t_i-t_j)^{-1}$, because $\sum_i\lambda_i\,t_i^r=0$ for $0\le r\le m$ (divided differences), and their signs alternate along $W$. Separating the positive and negative terms and normalizing each side, we obtain the unique intersecting pair of convex hulls on disjoint subsets of $W$, with vertex sets $\{W_{\mathrm{odd}},W_{\mathrm{even}}\}$.
\end{proof}

We now draw $X=\varSigma^{(k-1)}$ as above for an $\Ft$-homology $(2k-1)$-sphere. For an l.s.o.p.\ $\Theta$, let $S_\beta=[\x^{2\beta}](\theta_1\cdots\theta_{2k})$. The coefficient of the squarefree term $x_W$ in the same polynomial is $[W]$, and it turns out that these two sets of coefficients compute the same number.

\begin{thm}[Quadratic Parseval--Rayleigh]\label{thm:quadratic-parseval}
For every $u\in\AR^k$ and every vertex order, we have
\[
 \Vol(u^2)=\sum_{|W|=2k}[W]\,\omega_u(W_{\rm odd})\,\omega_u(W_{\rm even})
          =\sum_{|\beta|=k} S_\beta\,\Vol(u\,\x^\beta)^2 ,
\]
where the stress is zero on nonfaces.
\end{thm}

The first equality follows from Theorem~\ref{thm:van-kampen}. But how can a sum over pairs of \emph{disjoint} faces become a sum of \emph{squares}? We first answer this for evaluation at a point of $\ker\Theta$. The critical observation is that if we multiply the columns by the coordinates of the point, then their sum is zero.

\subsection{Divided powers}
In the next calculation, $m$ denotes the number of rows of a matrix, and we will apply it with $m=2k$. The divided power algebra $\DP=\DP(\fld^m)$ on $y_1,\dots,y_m$ is the $\fld$-vector space with basis $y^{[\alpha]}$, $\alpha\in\N^m$, and the product $y^{[\alpha]}y^{[\beta]}=\prod_j\binom{\alpha_j+\beta_j}{\alpha_j}y^{[\alpha+\beta]}$. We write $y_j=y^{[e_j]}$, and for $\ell=\sum_jc_jy_j$ we define $\ell^{[r]}=\sum_{|\alpha|=r}c^\alpha y^{[\alpha]}$. Then we have
\[\ell^{[r]}\ell^{[s]}=\tbinom{r+s}{r}\ell^{[r+s]},\qquad (\ell+\ell')^{[r]}=\sum_{i+j=r}\ell^{[i]}\ell'^{[j]},\]
and therefore $\exp(\ell)=\sum_{r\ge0}\ell^{[r]}$, taken in the completion, satisfies $\exp(\ell+\ell')=\exp(\ell)\exp(\ell')$. In characteristic two, we have $\ell\cdot\ell^{[2i]}=(2i+1)\ell^{[2i+1]}=\ell^{[2i+1]}$ and $\ell^2=2\ell^{[2]}=0$, and hence
\[\exp(\ell)\ =\ (1+\ell)\cosh(\ell),\qquad \cosh(\ell)=\sum_{i\ge0}\ell^{[2i]},\qquad (1+\ell)^2=1 .\]
For a divided power series $\xi$, let $\langle\xi\rangle$ denote its coefficient at $y_1y_2\cdots y_m=y^{[(1,\dots,1)]}$. If $\ell_v=\sum_jb_{jv}y_j$ for $v\in V$, and if $\mu:V\to\N$ has $|\mu|=m$, then we can expand the product and obtain
\[\Big\langle\prod_v\ell_v^{[\mu_v]}\Big\rangle\ =\ \sum_{B}\ \prod_{j=1}^mb_{j,B(j)},\tag{*}\]
where we sum over the maps $B:[m]\to V$ with $|B^{-1}(v)|=\mu_v$. Note that only products of $y^{[\alpha]}$ with disjoint $0/1$-vectors contribute, with coefficient one.

\begin{lem}[Symmetric powers of a null cycle]\label{lem:null}
Let $b_v\in\fld^m$, $v\in V$, with $\sum_vb_v=0$, and let $\ell_v=\sum_jb_{jv}y_j$. Then we have $\prod_v(1+\ell_v)=\prod_v\cosh(\ell_v)$. Consequently, we have
\[\sum_{W\subseteq V,\ |W|=m}\det(b_w)_{w\in W}\ =\ \sum_{B}\ \prod_{j=1}^mb_{j,B(j)},\]
where the right sum is over the maps $B:[m]\to V$ all of whose fibres have even cardinality.
\end{lem}

\begin{proof}
We have $\prod_v(1+\ell_v)\cdot\prod_v\cosh(\ell_v)=\prod_v\exp(\ell_v)=\exp(\sum_v\ell_v)=1$. Multiplying this equation by $\prod_v(1+\ell_v)$ and using $(1+\ell_v)^2=1$, we obtain the first claim. For the second, we apply $\langle\cdot\rangle$ in degree $m$. On the left, $\langle\prod_{w\in W}\ell_w\rangle$ is the permanent of the columns $b_w$, $w\in W$, which in characteristic two is their determinant. On the right, the claim follows from $(*)$ with even $\mu$.
\end{proof}

\subsection{The interlacing identity}
The two products in Lemma~\ref{lem:null} retain, respectively, the choices of distinct columns and the choices with even multiplicities. To pass from evaluations to arbitrary stresses, we need the additivity that the ordered deleted product provides us with.

\begin{prp}\label{prp:interlace}
Let $a_1,\dots,a_n\in\fld^{2k}$ be arbitrary, let $\theta_j=\sum_va_{jv}x_v$, and for $|\beta|=k$ let $S_\beta=[\x^{2\beta}](\theta_1\cdots\theta_{2k})$ denote the coefficient of $\x^{2\beta}$. Then, for every linear stress $\Omega$ of degree $k$, and for every order of the vertices, we have
\[\sum_{|W|=2k}\Omega(x_{W_{\mathrm{odd}}})\,\Omega(x_{W_{\mathrm{even}}})\,[W]\ =\ \sum_{|\beta|=k}S_\beta\ \Omega(\x^\beta)^2 .\]
\end{prp}

\begin{proof}
\emph{Additivity.} The squarefree part of $\Omega$ is a $k$-stress on the complete $(k-1)$-skeleton $\varDelta_V^{(k-1)}$, by the argument of Lemma~\ref{lem:stress}(2). By Lemma~\ref{lem:moment}, the left side is $\langle\nu_\mu,Z(\Omega)\rangle$ for the moment curve map $\mu$, where $Z(\Omega)$ is the cycle of Proposition~\ref{prp:cycle}. For $k\ge2$, its polar form is $\langle\pi^\ast\nu_\mu,Z(\Omega,\Omega^\prime)\rangle=0$ by Lemma~\ref{lem:vk}, and for $k=1$ the same conclusion follows from equilibrium as in Lemma~\ref{lem:additive}. Hence the left side is additive and $c^2$-homogeneous in $\Omega$, and so is the right side.

\emph{Reduction to evaluations.} After extending scalars, we may assume that $\fld$ is infinite. The linear stresses are the linear forms on $(\fld[\x]/(\theta_1,\dots,\theta_{2k}))_k$, the space of polynomial functions of degree $k$ on the subspace $\ker\Theta\subseteq\fld^n$. They are spanned by the evaluations $\Omega=\mathrm{ev}_g$ with $g\in\ker\Theta$, and by additivity it suffices to treat these.

\emph{Evaluations.} For $\Omega=\mathrm{ev}_g$, let $b_v=g_va_v$, so that $\sum_vb_v=\Theta(g)=0$. The left side is $\sum_Wg^W[W]=\sum_W\det(b_w)_{w\in W}$, independently of the order, while the right side is $\sum_\beta S_\beta g^{2\beta}=\sum_B\prod_ja_{j,B(j)}g_{B(j)}=\sum_B\prod_jb_{j,B(j)}$ over maps $B$ with even fibres. The claim now follows from Lemma~\ref{lem:null}.
\end{proof}

\begin{proof}[Proof of Theorem~\ref{thm:quadratic-parseval}]
Lemma~\ref{lem:moment} identifies the pairs in Theorem~\ref{thm:van-kampen} with the alternating halves of the $2k$-sets. It remains to apply Proposition~\ref{prp:interlace} to $\Omega_u(g)=\Vol(ug)$ from Lemma~\ref{lem:stress}.
\end{proof}

\begin{ex}[The five crossings revisited]\label{ex:five}
In Figure~\ref{fig:five}, the right-hand drawing contributes $5/P=1/P$. On the other hand, in
\[
                    \prod_{i=1}^{4}(x_i+g_i x_5)
\]
the only term with all exponents even is $P x_5^4$, as each $x_i$ with $i<5$ occurs in just one factor. For $u=t^2$, the Parseval sum has the single term
\[
                P\,\Vol(t^2 x_5^2)^2=P(1/P)^2=1/P.
\]
We have counted one crossing, then five crossings, then one square. The same argument for the simplex in Example~\ref{ex:vKF} reads $\sum_\beta S_\beta g^{2\beta}=\prod_v g_v$ for the evaluation stress at $g$.
\end{ex}

\subsection{The full identity and the Wu class}\label{ssc:Frobenius}
So far, we have obtained the quadratic identity directly from crossings. But what about \emph{every} top-degree polynomial? In Theorem~\ref{thm:van-kampen}, the count does not depend on the drawing, and for a monomial we could therefore choose one with a single crossing. Here, it is the right hand side of the identity that respects the parameter relations. As it is a linear functional on the line $\AR^d$, it suffices to prove the identity for one monomial, and it then holds for all of them.

This is the argument of Adiprasito, Papadakis and Petrotou for lattice balls and spheres \cite[Theorem~2.8 and Section~7.1]{APP25}. Taking each simplex to be a unimodular lattice simplex, we obtain the case of simplicial face rings, as explained in \cite[Appendix~A, p.~43]{APP25}. We provide it for any linear system of parameters and any power of Frobenius. See also \cite[Theorem~1.1]{KLS26} for oriented pseudomanifolds and generic parameters. Another proof lifts Frobenius to a free resolution \cite[Theorem~3.3]{AKOPP26}, \cite[Theorem~1.1]{Poc26}.

Let $\fld$ have characteristic $p>0$, let $q=p^e$ with $e\ge1$, and consider an oriented $\fld$-homology $(d-1)$-sphere. We use $\Vol(x_F)=\varepsilon_F/[F]$ as in Section~\ref{sec:prelim}, and write $\Ev_q(\sum c_\alpha\x^\alpha)=\sum_{\alpha\in q\N^n}c_\alpha^{1/q}\x^{\alpha/q}$ over $\fld^{1/q}$. For $qi\le d$, we define
\[
 C_q:\AR^{d-qi}\longrightarrow \AR^{d-i}\otimes_\fld\fld^{1/q},
 \qquad C_q(v)=\Ev_q\big((\theta_1\cdots\theta_d)^{q-1}v\big).
\]
\begin{prp}[The adjoint of Frobenius]\label{prp:Frob-adjoint}
The map $C_q$ is well defined, and for $u\in\AR^i$ and $v\in\AR^{d-qi}$ we have
\[
   \Vol(u^q v)=\Vol(u C_q(v))^q .
\]
\end{prp}
\begin{proof}
Observe first that a surviving multiple of a nonface remains a multiple of that nonface after taking its $q$-th root. Moreover, a factor $\theta_j$ in $v$ gives $\theta_j^q$ before applying $\Ev_q$, and hence a factor $\theta_j$ afterwards. In degree $d$, the linear functional $z\mapsto\Vol(C_q(z))^q$ therefore descends to $\AR^d$. But $\AR^d$ is a line by Lemma~\ref{lem:vol}, and it suffices to compare this functional with $\Vol$ on one monomial.

To this end, let $z=x_F$ for a facet $F$. The only surviving monomial before extraction is $x_F^q$, and its coefficient is $[F]^{q-1}$. Indeed, a linear change of variables on $\fld[x_v:v\in F]/(x_v^q:v\in F)$ acts on the top line by the $(q-1)$st power of its determinant, as one can verify on diagonal matrices, permutations and elementary shears. It follows that the functional gives $[F]^{q-1}(\varepsilon_F/[F])^q=\Vol(x_F)$, and that the two agree on all of $\AR^d$. It remains to use $\Ev_q(u^qg)=u\Ev_q(g)$.
\end{proof}

In particular, $q=2$ and $i=0$ give the full Parseval--Rayleigh formula
\[
      \Vol(z)=\Vol\big(\Ev_2(\theta_1\cdots\theta_d\,z)\big)^2,\qquad \deg z=d .
\]
For $z=u^2$, we recover the last expression of Theorem~\ref{thm:quadratic-parseval}. Reading Proposition~\ref{prp:interlace} backwards, we now also recover Theorem~\ref{thm:van-kampen}.

\begin{rem}[Two descriptions of the middle square]\label{rem:wu}
Let us return to $d=2k$, and take $\fld=\Ft$. In every such reduction, there is by duality a unique $v_k$ that represents the linear functional $u\mapsto\Vol(u^2)$. We now have
\[
 v_k=C_2(1)=\sum_{|\beta|=k} S_\beta\,\x^\beta,\qquad
 \Vol(uv_k)=\big\langle w_1(\pi)^{2k-2},Z(u)\big\rangle .
\]
Here, the first formula follows from Proposition~\ref{prp:Frob-adjoint}, and the second from Theorem~\ref{thm:van-kampen}. On the left, we pair classes in the face ring, while on the right, we pair on the unordered deleted product of the skeleton.

But what space has this Wu class? For $K=\varSigma$, coordinate sign changes act on the real moment-angle complex
\[
 \mathcal Z_K=(D^1,S^0)^K
   =\bigcup_{\sigma\in K}[-1,1]^\sigma\times\{\pm1\}^{V\ssm\sigma}.
\]
The kernel of $\Theta:\Ft^V\to\Ft^{2k}$ acts freely, because the coordinates that vanish at a point form a face, and the columns there are linearly independent. The quotient $X_\Theta$ is a closed $\Ft$-homology manifold, as the link of a cube of type $\sigma$ upstairs is $\lk_K\sigma$. For the boundary of a simplicial polytope, this is a small cover of the dual simple polytope. By the Davis--Januszkiewicz calculation \cite[Theorems~5.9 and~5.12]{DJ91}, we have
\[
 H^*(X_\Theta;\Ft)=\AR,\qquad
 \Vol(u)=\langle u,[X_\Theta]\rangle\quad (u\in\AR^{2k}).
\]
For the second equation, observe that there is only one nonzero functional in top degree over $\Ft$. We conclude that $u v_k=u^2=\Sq^k u$ for $u\in H^k$, which is precisely Wu's formula \cite{Wu50}.

For the triangles in Figure~\ref{fig:join}, the quotient map is $S^2\times S^2\to\R P^2\times\R P^2$, with one antipodal involution per factor. The product of the parameters is
\[
  (x_1+x_3)(x_2+x_3)(x_4+x_6)(x_5+x_6).
\]
Its only even term is $x_3^2x_6^2$, which gives $v_2=st$. In Figure~\ref{fig:five} with all $g_i=1$, the quotient is $S^4\to\R P^4$, and the single even term $x_5^4$ gives $v_2=t^2$.
\end{rem}

For a quasitoric manifold and an odd prime $p$, let $\Theta$ be the reduction of its integral characteristic matrix. In $\AR^i=H^{2i}(M;\mathbb F_p)$, the map $C_p$ is adjoint to the top reduced power $\mathcal P^i$, as this is the $p$-th power on that degree \cite{DJ91,Hat02}.

\begin{rem}[Odd primes]\label{rem:p-fold}
The two parts of Wu's work also meet at an odd prime. Let $\fld$ have characteristic $p$, let $d=pk$ and $u\in\AR^k$, and let $X=\varSigma^{((p-1)k-1)}$. We take the product of $p$ copies of $Z_{(p-1)k}(u)$, and contract the coefficients by the exterior product, using $\bigwedge^{(p-1)k}E\cong\bigwedge^kE^*$. This gives zero if all $p$ faces share a vertex, and the product is therefore supported on the subcomplex $X^p_\Delta\subset X^p$ of tuples of faces with empty total intersection. Note that for odd $p$, two of the faces may meet. By the retraction of Section~\ref{ssc:several}, the cyclic quotient of $X^p_\Delta$ is a model for the space of $p$-tuples of points of $X$ that are not all equal, modulo cyclic permutation. This is the setting of Wu's $\Phi_{(p)}$-classes \cite{Wu57,Wu65}, see also Haefliger \cite{Hae61}. Counting each cyclic orbit of $p$-tuples of faces once, we obtain a cycle $Z^{(p)}(u)$. Let $e\in H^{p-1}(B\Z/p;\mathbb F_p)$ denote the Euler class of the reduced regular representation. We use the same letters for classes on $B\Z/p$ and their pullbacks by the classifying map of $X^p_\Delta\to X^p_\Delta/(\Z/p)$. Here, $e^m$ obstructs an embedding of $X$ in $\R^m$.
\end{rem}

\begin{mthmprime}\label{thm:p-fold}
Let $p$ be a prime, and let $\operatorname{char}\fld=p$ and $d=pk$ with $k\ge1$. Let $y\in H^{p-2}(B\Z/p;\mathbb F_p)$ be the class with Bockstein $e$ if $p$ is odd, and let $y=1$ if $p=2$. Then, for every $u\in\AR^k$, we have
\[
 \Vol(u^p)=\pm\big\langle e^{pk-2}\smile y,\ Z^{(p)}(u)\big\rangle ,
\]
where the sign depends only on $p$ and $k$, and is computed in Appendix~\ref{app:signs}.
\end{mthmprime}

For $p=2$, this is Theorem~\ref{thm:van-kampen}. For odd $p$, the class $e^{pk-2}\smile y$ is again, up to sign, the transfer of the linking class. Its Bockstein is $e^{pk-1}$, the obstruction to embedding $X$ in dimension $pk-1$, which vanishes because $X$ lies in $\varSigma$. For $p=3$, capping $Z^{(3)}(u)$ with $e^{3k-2}$ gives a weighted one-cycle on $X^3_\Delta/(\Z/3)$, and one can picture this cycle as the curves of triple points of a general position map $X\to\R^{3k-2}$. Up to sign, pairing with $y$ measures the monodromy of the cyclic cover along this cycle \cite[Sections~3.1 and~3.3]{Hat02}.

\begin{proof}[Proof of Theorem~\ref{thm:p-fold}]
For $p=2$, the theorem is Theorem~\ref{thm:van-kampen}. Assume now that $p$ is odd, and let $n=pk-1$, $G=\Z/p$ and $Z=Z_{(p-1)k}(u)$. A cyclic permutation of $p$ factors of the same degree has sign one, so that the contracted product $Z^p$ is $G$-invariant. A cell fixed by a nontrivial element of $G$ has all factors equal. It follows that $G$ acts freely on the cells of $\varSigma^p_\Delta$, and that $Z^p=\pi^!Z^{(p)}(u)$ for the quotient map $\pi$. As in Proposition~\ref{prp:cycle}, we conclude that $Z^{(p)}(u)$ is a cycle.

Puncture $\varSigma$ in the interior of a facet to obtain $N$, and let $U\subset N^p$ be the complement of the diagonal. We use coefficients in $\mathbb F_p$, and write $H=H^*(BG)$. The argument of Proposition~\ref{prp:homdiag} applies to $p$ factors: The space $N$ is acyclic, and $H^*(N^p,U)$ is $\mathbb F_p$ in degree $(p-1)n$ alone. The group $G$ acts trivially on it, as $p-1$ is prime to $p$. Hence $H^*_G(N^p,U)$ is a free $H$-module on a class of this degree, and as before its image in $H^*_G(N^p)=H$ is not zero, because $U/G$ has finite dimension. Now $H=\Lambda[s]\otimes\mathbb F_p[t]$, where $s$ has degree one and $t$ is its Bockstein. In particular, the Bockstein maps each odd degree isomorphically onto the next, and $y$ is well defined. The reduced regular representation is the sum of the characters $z\mapsto z^j$, $1\le j\le(p-1)/2$, and $e$ is therefore a nonzero multiple of $t^{(p-1)/2}$. We conclude that
\[
 H^*(U/G)=H/(e^n).
\]
In particular, $H^m(BG)\to H^m(U/G)$ is an isomorphism for $m=(p-1)n-1$.

Consider now a singular cocycle $c$ for the diagonal that gives a cocycle $c_p$ as in Section~\ref{ssc:several} on products of simplices, and write $c=\delta g$ on $N^p$. We claim that
\begin{equation}\label{eq:transfer-y}
 \operatorname{tr}[g|_U]=\pm e^{n-1}\smile y .
\end{equation}
Both sides come from $H^m(BG)$, and by the same calculation for a Euclidean ball in $N$ it suffices to compare them there. Over the ball, $U$ retracts equivariantly onto the unit sphere $S$ of the sum of $n$ copies of the reduced regular representation. Up to sign, $[g|_U]$ becomes the reduction of a generator of $H^m(S;\Z)$. As $S/G$ is a closed oriented $m$-manifold, transfer takes this generator to a generator $\zeta$ of $H^m(S/G;\Z)$.

The associated sphere bundle over $BG$ is homotopy equivalent to $S/G$. The integral Thom class of the disc bundle restricts to the Euler class on $BG$, which has order $p$. By the exact sequence of the two bundles, the coboundary of $\zeta$ is therefore $\pm p$ times the Thom class. It follows that a cocycle for $\zeta$ extends to an integral cochain on the disc bundle whose coboundary is $\pm p$ times a cocycle for the Thom class. Modulo $p$, we obtain a class in $H^m(BG)$ that restricts to the reduction of $\zeta$, and by definition its Bockstein is $\pm e^n$. On the other hand, the Bockstein of $e^{n-1}\smile y$ is $e^n$, as $e$ is a Bockstein and hence has Bockstein zero, which proves \eqref{eq:transfer-y}.

Finally, we fill $Z$ by $B$ in the complement of the open facet. Using Proposition~\ref{prp:several} with $q=p$ and all $u_j=u$, we obtain
\[
 \Vol(u^p)=\pm c(B\times Z^{p-1})=\pm g(Z^p)=\pm\langle g,\pi^!Z^{(p)}(u)\rangle
   =\pm\langle e^{n-1}\smile y,Z^{(p)}(u)\rangle .
\]
Here, $n-1=pk-2$. The sign in \eqref{eq:transfer-y} is determined on the ball, and the total sign therefore depends only on $p$ and $k$.
\end{proof}

\begin{rem}[The identity for cycles]\label{rem:cycles}
What happens on other complexes? Let $\varDelta$ be any $(d-1)$-dimensional complex with an l.s.o.p.\ $\Theta$, and let $c=\sum_F c_F F$ be a $(d-1)$-cycle with coefficients in $\fld$. Then there is a unique linear functional $\Vol_c$ on $\AR^d(\varDelta)$ such that $\Vol_c(x_F)=c_F/[F]$. Uniqueness follows from Lemma~\ref{lem:sqfree}, and for existence we repeat the proof of Theorem~\ref{thm:facet-form} with $c_F$ in place of $\varepsilon_F$ and $b$ indeterminate. The residues along a ridge add up to a multiple of its coefficient in $\partial c$, which vanishes. The map $C_q$ is defined as before, and the calculation on $x_F$ now gives
\[
   \Vol_c(u\,C_q(v))^q=\Vol_{c^{(q)}}(u^q v),\qquad c^{(q)}=\sum_F c_F^{\,q}\,F .
\]
By the relations at the ridges, every linear functional on $\AR^d(\varDelta)$ is some $\Vol_c$. It follows that $\AR^d(\varDelta)$ is dual to $\widetilde H_{d-1}(\varDelta;\fld)$, and that it suffices to check one monomial for each independent cycle. Under this duality, the right hand side of the identity becomes Frobenius on the coefficients. We conclude that the identity holds for $\Vol_c$ if and only if $c$ has coefficients in $\mathbb F_q$. In particular, it holds for the fundamental cycle of any pseudomanifold modulo two. We use this in Remark~\ref{sec:manifolds} and Appendix~\ref{app:surgery}.
\end{rem}

\section{Applications of the square}\label{sec:aniso}

\subsection{Anisotropy} We return to characteristic two.
On the moment curve, a stress contributes through pairs of interlacing faces. After Parseval--Rayleigh, its coefficients occur separately, each squared, and for generic parameters we can read off every one of these squares.

Over $\Ft$, the middle square takes values in a one-dimensional space and is linear. Over a rational function field, on the other hand, it is Frobenius-semilinear. This distinction is behind the following theorem of Papadakis and Petrotou \cite{PP20}, see also \cite{KX23,APP21}.

\begin{thm}[Anisotropy]\label{thm:anisotropy}
Consider an $\Ft$-homology $(2k-1)$-sphere $\varSigma$. If $\Theta$ is generic over a subfield $\fld_1$ of characteristic two and $\fld=\fld_1(a_{jv})$, then we have $\Vol(u^2)\ne0$ for every nonzero $u\in\AR^k$.
\end{thm}

\begin{lem}\label{lem:squares}
Let $\fld=\fld_1(a_1,\ldots,a_N)$, where the $a_i$ are algebraically independent over a field $\fld_1$ of characteristic two. Then the squarefree monomials $a^\varepsilon$, $\varepsilon\in\{0,1\}^N$, are linearly independent over $\fld^2$.
\end{lem}
\begin{proof}
Consider a relation $\sum_\varepsilon c_\varepsilon^2a^\varepsilon=0$, and clear denominators by multiplying it with the square of a common denominator. Then all exponents in the $\varepsilon$-summand are congruent to $\varepsilon$ modulo two, so that the summands have disjoint supports.
\end{proof}

\begin{proof}[Proof of Theorem~\ref{thm:anisotropy}]
Expanding the coefficients $S_\beta$ in Theorem~\ref{thm:quadratic-parseval}, we obtain
\[
 \Vol(u^2)=\sum_B\bigg(\prod_{j=1}^{2k} a_{j,B(j)}\bigg)
                       \Vol(u\,\x^{\beta(B)})^2 ,
 \qquad 2\beta(B)_v=|B^{-1}(v)|,
\]
where $B:[2k]\to V$ ranges over the maps with all fibres even. Each product picks one variable from each row of $\Theta$, and is therefore squarefree and determines $B$. By Lemma~\ref{lem:squares}, if the sum vanishes, then every square vanishes. But for each $(k-1)$-face $\sigma$ there is a map that hits every vertex of $\sigma$ twice, and the corresponding square is $\omega_u(\sigma)^2$. We conclude that $\omega_u=0$, and therefore $u=0$ by Lemma~\ref{lem:stress}.
\end{proof}

In particular, the van Kampen class of the $(k-1)$-skeleton of an $\Ft$-homology $(2k-1)$-sphere is nonzero. Indeed, for algebraically independent parameters a facet monomial is nonzero in top degree, and by Theorems~\ref{thm:van-kampen} and~\ref{thm:anisotropy} any factor $u$ of degree $k$ gives a cycle $Z(u)$ that detects this class.

\subsection{What does a vanishing crossing class imply?}
Suppose that we remove enough faces of this skeleton to kill the van Kampen class. Then the monomials on the removed faces must span the entire middle degree.

\begin{thm}\label{thm:face-bounds}
Consider an $a$-dimensional complex $\varGamma$ on $N$ vertices, $a\ge1$, with vanishing mod two van Kampen class in $\R^{2a}$. By Proposition~\ref{prp:homdiag}, this includes every such subcomplex of a triangulated $\Ft$-homology $2a$-sphere. Let $k=a+1$, and work over an infinite field of characteristic two. Then the following hold.
\begin{compactenum}[\rm (1)]
\item For every $\Ft$-homology $(2k-1)$-sphere $\varSigma\supseteq\varGamma$ and generic parameters, the monomials $x_\sigma$ with $\sigma\in\varSigma\ssm\varGamma$ and $|\sigma|=k$ span $\AR^k(\varSigma)$.
\item We have $f_a(\varGamma)\le\binom{N}{a+1}-\binom{N-a-2}{a+1}$, with $\binom{b}{c}=0$ for $b<c$. For $N\ge2a+2$, equality holds for the $a$-skeleton of the boundary of the cyclic $(2a+1)$-polytope on $N$ vertices.
\item In generic position in $\fld^{2k}$, the complex $\varGamma$ supports no nonzero $k$-stress. In particular, we have $f_a(\varGamma)\le(a+2)f_{a-1}(\varGamma)$.
\end{compactenum}
\end{thm}
\begin{proof}
(1) We first work over the rational function field in the entries of $\Theta$. If spanning fails, then by duality there is a nonzero $u\in\AR^k(\varSigma)$ with $\Vol(u x_\sigma)=0$ on every removed face. Its stress is supported on $\varGamma$, so that $Z(u)$ is a cycle in $\Sym{\varGamma}$. By naturality, we obtain
\[
 \Vol(u^2)=\big\langle\vk(\varSigma^{(k-1)}),Z(u)\big\rangle
          =\big\langle\vk(\varGamma),Z(u)\big\rangle=0,
\]
which contradicts Theorem~\ref{thm:anisotropy}. As spanning is a rank condition, it holds on a nonempty Zariski open set.

(2) For $N>2k$, let $\varSigma=\partial C(N,2k)$. By neighbourliness \cite{Gal63}, $\varSigma$ contains $\varGamma$, and the face ring of $\varSigma$ agrees with the polynomial ring through degree $k$. After reduction by $2k$ parameters, we therefore have
\[
  \binom Nk-f_{k-1}(\varGamma)\ \ge\ \dim\AR^k(\varSigma)
              =\binom{N-k-1}{k}.
\]
For $N\le2k$, the bound is immediate.

For equality, let $\varSigma'=\partial C(N,2k-1)$ with $N\ge2k$, whose $(k-1)$-skeleton embeds in $\R^{2k-2}$ by a Schlegel diagram, and let $b$ denote the number of missing $k$-sets. By neighbourliness, there are no smaller nonfaces, and the Hilbert series of its face ring therefore agrees through degree $k$ with $(1-t)^{-N}-bt^k$. Multiplying by $(1-t)^{2k-1}$, we obtain the $h$-polynomial through degree $k$ \cite[Section~II.1]{Sta96}. By the Dehn--Sommerville equations, we have
\[
  \binom{N-k}{k}-b=h_k(\varSigma')=h_{k-1}(\varSigma')
                   =\binom{N-k-1}{k-1}.
\]
Hence $b=\binom{N-k-1}{k}$, as claimed.

(3) For $N>2k$, we extend a stress by zero to $\partial C(N,2k)$. As equilibrium is preserved, the extension is $\omega_u$ for some $u$ by Remark~\ref{rem:Lee}, and we have $u=0$ by part (1). For $N\le2k$, independence of the columns suffices. It follows that the linear map from face weights to equilibrium conditions is injective. At each $(k-2)$-face $\rho$, the equation takes values in $\fld^{2k}/\spn\{a_v:v\in\rho\}$, which has dimension $k+1=a+2$. Counting equations, we obtain the bound.
\end{proof}

For $a=1$, the first bound gives $3N-6$ for planar graphs on $N\ge3$ vertices. The second gives the constant $a+2$ in the Gr\"unbaum--Kalai--Sarkaria problem \cite[Conjecture~5.1]{Kah19} under the vanishing assumption. See also \cite[Section~4.6]{Adi18} and \cite[Conjecture~1.4.4]{Gund09}.

The assumption on the ambient sphere matters. In Appendix~\ref{app:surgery}, we construct rational homology six-spheres that contain three-complexes with unbounded $f_3/f_2$. The same nine crossings that detect the obstruction explain why the construction introduces two-torsion.

\subsection{A Lagrangian criterion for weak Lefschetz}\label{sec:lagrange}
What happens to the kernel of a Lefschetz map when we vary the linear form? In the middle degrees, duality identifies the cokernel with the dual of the kernel. This leads to a symmetric version of Kronecker's perturbation argument, as sought in \cite[Lemma~6.1 and the beginning of Section~7]{Adi18}. We work over an arbitrary field $\fld$.

\emph{Symmetric perturbation.} Let $B,C$ be symmetric bilinear forms on a finite-dimensional space $E$, viewed as maps $E\to E^*$, and let $K=\ker B$. As $\im B$ is the annihilator of $K$, the map $K\to\operatorname{coker} B=K^*$ induced by $C$ is just the restriction of $C$ to $K\times K$. For an indeterminate $s$, we have
\[
 \operatorname{rank}_{\fld(s)}(B+sC)\ \ge\
 \operatorname{rank} B+\operatorname{rank}(C|_{K\times K}).
\]
To see this, we choose a complement of $K$ in $E$, and a complement in $K$ of the radical of $C|_{K\times K}$. On their direct sum, the lowest term of the determinant is the product of the determinants of $B$ on the first summand and $sC$ on the second. If $C(K)\cap\im B=0$, then the radical of the restriction is $K\cap\ker C$, and the inequality gives $\ker(B+sC)=\ker B\cap\ker C$ over $\fld(s)$, as in the perturbation lemma.

\emph{The two Lagrangians.} We fix an Artinian reduction of a $\fld$-homology $2k$-sphere $\varSigma$, $k\ge1$. For $\ell=\sum_v t_v x_v$, the middle multiplication map is represented by the symmetric form $B_t(u,w)=\Vol(\ell u w)$ on $\AR^k(\varSigma)$. By Lemma~\ref{lem:link}, we can write
\[
 W=\bigoplus_v\AR^k(\lk v),\qquad Ru=(r_vu)_v,\qquad
 B_t(u,w)=q(T_t Ru,Rw),
\]
where $q$ is the orthogonal sum of the link pairings scaled by $c_v$, and $T_t$ acts on the $v$-summand by $t_v$. The map $R$ is injective, as its kernel is killed by all variables and the socle is in degree $2k+1$. Let $U=\im R$, and consider on $W\oplus W$ the symplectic form
\[
 \omega\big((x,y),(x',y')\big)=q(x,y')-q(y,x').
\]
Then $U\oplus U^\perp$ and $\operatorname{graph}(T_t)$ are Lagrangian, by orthogonality and self-adjointness, respectively.

\begin{prp}[Lagrangian criterion]\label{prp:lagrange}
The form $\ell$ is weak Lefschetz if and only if these two Lagrangians are transverse. Moreover, for independent indeterminates $t_v$, the image of $\ker B_t$ in each vertex link is totally isotropic. In particular, if all the middle link pairings are anisotropic over $\fld(t)$, then $\ell$ is weak Lefschetz over this field.
\end{prp}
\begin{proof}
The map $u\mapsto(Ru,T_tRu)$ identifies $\ker B_t$ with
\[
       (U\oplus U^\perp)\cap\operatorname{graph}(T_t).
\]
If the middle map is an isomorphism, then we have surjectivity in all higher degrees by generation in degree one, and injectivity in all lower degrees by duality.

To see the second claim, we vary $t$ in a direction $\dot t$. The induced form on $\ker B_t$ is the crossing form
\[
 \omega\big((Ru,T_tRu),(0,T_{\dot t}Rw)\big)
 =\Vol\Big(\sum_v\dot t_v x_v u w\Big)
 =\sum_v\dot t_v c_v\Vol_{\lk v}(r_vu\cdot r_vw).
\]
Over $\fld(t)$, a further perturbation $t\mapsto t+s\dot t$ cannot increase the generic rank, so that by the rank inequality the crossing form vanishes identically. Varying one coefficient at a time, we obtain total isotropy on each link. If the link pairings are anisotropic, then it follows that $r_vu=0$ for every $v$ and every $u\in\ker B_t$, and therefore $u=0$ by injectivity of $R$.
\end{proof}

We now use characteristic two to supply the anisotropy in the criterion, see also \cite{PP20,APP21}.

\begin{thm}[Weak Lefschetz]\label{thm:weak-lefschetz}
Consider an $\Ft$-homology $(d-1)$-sphere $\varSigma$ and an infinite field $\fld$ of characteristic two. Then, for generic $(\Theta,\ell)$, multiplication by $\ell$ is injective from $\AR^i(\varSigma)$ to $\AR^{i+1}(\varSigma)$ for $2i<d$.
\end{thm}
\begin{proof}
We use independent parameters, and $\ell=\sum_v t_v x_v$ with the $t_v$ further indeterminates. For $d=2k+1$ and $i=k\ge1$, the parameters on every vertex link remain generic by Lemma~\ref{lem:link}(3), also after adjoining the $t_v$ to the ground field. The assertion then follows from Theorem~\ref{thm:anisotropy} and Proposition~\ref{prp:lagrange}. The case $d=1$ is immediate.

For $2i+1<d$, we use induction on the dimension, and restrict $\ell u=0$ to each vertex link. The restricted linear form is again generic, as its coefficients are $t_w+\lambda_wt_v$ for neighbours $w$ of $v$, with $\lambda_w$ independent of $t$. As $2i<d-1$, we have $r_vu=0$ for every $v$ by induction, and therefore $u=0$ by Lemma~\ref{lem:link}(1) and duality. The asserted genericity follows from the nonvanishing of maximal minors.
\end{proof}

\begin{rem}[Middle Lefschetz in manifolds and Hard Lefschetz]\label{sec:manifolds}
For a connected closed $\Ft$-homology $(d-1)$-manifold $M$, $d\ge2$, one also obtains Lefschetz in the same way after passing to the Gorensteinification, using Remark~\ref{rem:cycles} for the fundamental cycle, see \cite{Adi18} and \cite[Theorem~I]{APP21}. Similarly, one also rather immediately obtains the Hard Lefschetz isomorphisms, as discussed in these references, and the Lefschetz property for manifolds with boundary and cycles. However, the Lagrangian criterion above also gives a rather satisfying proof of that fact, and we do so in Appendix~\ref{app:applications}.
\end{rem}

\subsection{Monotonicity under simplicial maps}\label{ssc:monotonicity}
What happens to the pairing when we contract an edge? Unfortunately, the two ends acquire the same column, and the pulled-back linear forms cease to be a system of parameters. But if we separate the columns a little and let them come together again, then the intersection numbers of pulled-back classes have a limit. For the $g$-vector, we will also have to divide by a linear form before taking the limit.

\begin{thm}[Monotonicity]\label{thm:monotonicity}
Let $f:X\to Y$ be a simplicial map between $(d-1)$-dimensional Cohen--Macaulay complexes over $\fld$. If every point inverse is nonempty and $\fld$-acyclic, then we have
\[
             h_i(X)\ge h_i(Y)\qquad(0\le i\le d).
\]
For $\fld$-homology spheres, it suffices that $f$ has nonzero degree over $\fld$. For such a map between spheres in characteristic two, we also have
\[
             g_i(X)\ge g_i(Y)\qquad(1\le i\le d/2),\qquad g_i=h_i-h_{i-1}.
\]
In each comparison, equality at a positive index forces equality at every subsequent index.
\end{thm}

\begin{proof}
\emph{Which cycles do we need?} On a sphere, we can test a class against complementary monomials using the fundamental cycle. On a Cohen--Macaulay complex, we let the cycle depend on the monomial.

For a face $\tau\in Y$, let $\operatorname{cost}_Y\tau=\{\sigma\in Y:\tau\not\subseteq\sigma\}$. We use augmented chains, so that $\tau=\emptyset$ gives reduced homology. For the $h$-inequality, we will use only the surjectivity, for every $\tau$, of
\begin{equation}\label{eq:lift-relative}
 f_*:\widetilde H_{d-1}(X,f^{-1}\operatorname{cost}_Y\tau;\fld)
       \longrightarrow \widetilde H_{d-1}(Y,\operatorname{cost}_Y\tau;\fld).
\end{equation}
If the point inverses are acyclic, then these maps are isomorphisms. To see this, we filter the target pair by skeleta and the source pair by their preimages. Over each open simplex, the map is a product projection by barycentric rescaling, so that the successive relative groups are sums of the homology groups of the fibres, shifted by the dimensions of the simplices. For spheres, the restriction of $[Y]$ generates the target of \eqref{eq:lift-relative}, as one can see on $\lk_Y\tau$, and hence nonzero degree suffices.

\emph{Testing a class.} We choose linear parameters $\Theta$ on $Y$, extending the field if necessary. We order the facets $\sigma$, and use the points $p_\sigma$ of Section~\ref{sec:signed}, supported on $\sigma$ with $\Theta p_\sigma=b$ for an indeterminate vector $b$. For a top chain $c=\sum_\sigma c_\sigma\sigma$ and a polynomial $G$, we define
\[
       \Vol_c(G)=\sum_{\sigma}\frac{c_\sigma\,G(p_\sigma)}
                       {[\sigma]\prod_{w\in\sigma}p_\sigma(w)} .
\]
If $G$ vanishes on each ridge in $\supp\partial c$, then this is a polynomial in $b$. Indeed, as in the proof of Theorem~\ref{thm:facet-form}, the sum of the residues at a ridge is proportional to its coefficient in $\partial c$ times the restriction of $G$ to the ridge. Note that this works with any number of incident facets, in every dimension and characteristic.

We write $z_w$ for the variables of $Y$. For $|\alpha|=d-i$ and $\tau=\supp\alpha$, consider a top cycle $c$ relative to $\operatorname{cost}_Y\tau$. Then $P\mapsto \Vol_c(z^\alpha P)$ is a linear functional on $\AR^i(Y)$. Indeed, $z^\alpha$ vanishes on $\operatorname{cost}_Y\tau$, so that the result is constant by homogeneity. Moreover, we have $\Vol_c(z^\alpha\theta_r Q)=b_r\Vol_c(z^\alpha Q)=0$, as $\Vol_c(z^\alpha Q)$ is polynomial of negative degree.

For instance, the path $1,2,3$ has no absolute one-cycle, but $c=(1,2)+(2,3)$ is a cycle relative to the endpoints. Multiplying by $z_2$, we obtain the functional that takes $z_1$ to $1/\det(a_1,a_2)$, which suffices as $h_1=1$.

In general, these functionals span the dual. We give a direct proof, see also Gr\"abe's description of the canonical module \cite{Gra84}. The face ring is free over $\SR=\fld[\Theta]$ by Cohen--Macaulayness \cite[Chapter~II]{Sta96}. Using a homogeneous basis, we lift any functional on $\AR^i(Y)$ to an $\SR$-linear map $\varphi:\fld[Y]\to \SR$ of degree $-i$. Over the fraction field of $\SR$, restriction identifies the face ring with a product of copies of that field, one per facet. Indeed, restriction is injective, and $z_\sigma$ isolates the factor of $\sigma$. Consequently, we have
\[
 \varphi(P)(b)=\sum_\sigma
     \frac{H_\sigma(p_\sigma)P(p_\sigma)}
          {[\sigma]\prod_{w\in\sigma}p_\sigma(w)},\qquad
 H_\sigma(z)=[\sigma]\,\varphi(z_\sigma)\Big(\sum_{w\in\sigma}a_wz_w\Big).
\]
Here, we evaluate $\varphi(z_\sigma)\in \SR$ at the indicated parameter vector, so that the polynomials $H_\sigma$ have degree $d-i$. For a ridge $\rho$, we order each incident facet with $\rho$ first, apply $\varphi$ to
\[
       z_\rho\det(a_\rho,\Theta)=
           \sum_{w\in\lk_Y\rho}[\rho,w]z_{\rho\cup w}
\]
and restrict the parameter vector to the span of $a_\rho$. This says that the oriented sum of the $H_\sigma$ restricted to $\rho$ vanishes. For each $z^\alpha$, its coefficients in the $H_\sigma$ therefore form a cycle relative to $\operatorname{cost}_Y(\supp\alpha)$. Expanding the $H_\sigma$ in the expression for $\varphi(P)$, we obtain the assertion.

\emph{Bringing the vertices together.} For variables $x_v$ on $X$, let
\[
 y_w=\sum_{f(v)=w}x_v,\qquad q_v=t x_v,\qquad W=(y,q),\qquad W_0=(z,0).
\]
The substitution $z\mapsto y$ respects nonfaces, and while $t\ne0$, the $q_v$ separate vertices with the same image.

Consider $d+1$ linear forms $L_r(W)=\sum_s a_{rs}W_s$ with independent indeterminates as coefficients, and let $F=\fld(a_{rs})$ and $\mathcal O=F[t]_{(t)}$. We evaluate the first $d$ forms at $W$ and $W_0$ to obtain Artinian reductions $\AR_X$ over $F(t)$ and $\AR_Y$ over $F$. Both parameter matrices have algebraically independent entries over $\fld$. We denote the last forms by $\ell_X,\ell_Y$, and let $\BR_X=\AR_X/(\ell_X)$, and similarly for $Y$.

In $\AR_X$ and $\BR_X$, consider the $\mathcal O$-subalgebras $\FR$ and $\TR$, respectively, generated by the entries of $W$. Their graded pieces are finitely generated and torsion-free, and therefore finite free over $\mathcal O$. Inverting $t$ recovers the full algebras. We claim that $W\mapsto W_0$ induces the first isomorphism below in general, and the second for homology spheres in characteristic two.
\begin{equation}\label{eq:monotone-fibres}
 \FR/(t,q_v:v\in V(X))\cong\AR_Y,\qquad
 \TR/(t,q_v:v\in V(X))\cong \BR_Y.
\end{equation}
The reverse maps are already defined by $z_w\mapsto y_w$, as the linear forms agree modulo the $q_v$. It remains to check that every relation among the entries of $W$ specializes to a relation on $Y$.

\emph{The intersection number.} Consider a homogeneous $P$ of degree $i$ over $\mathcal O$ and a test $z^\alpha,c$ on $Y$ as above, with $\tau=\supp\alpha$. By \eqref{eq:lift-relative}, we can lift $c$ to a top chain $c'$ on $X$ with boundary in $f^{-1}\operatorname{cost}_Y\tau$, and $y^\alpha$ vanishes on this subcomplex. We claim that
\begin{equation}\label{eq:degree-specialization}
 \Vol_{c'}(y^\alpha P(W))\in\mathcal O,\qquad
 \overline{\Vol_{c'}(y^\alpha P(W))}= \Vol_c(z^\alpha\overline P(W_0)),
\end{equation}
where bars denote reduction modulo $t$.

To see this, we group the columns in each facet $\sigma$ of $X$ by image under $f$. We keep one per group, subtract it from the others in that group, and divide each difference by $t$. By genericity, the resulting matrix is invertible at zero. Its coordinates for $b$ are the group sums of the $p_\sigma(v)$ and the $t p_\sigma(v)$ for the remaining columns. It follows that $W(p_\sigma)$ is regular, and that $[\sigma]$ has order $d-|f(\sigma)|$. By Cramer's rule, $p_\sigma(v)$ has order $-1$ in a nonsingleton group and zero otherwise, and the contribution therefore vanishes to order at least the number of nonsingleton groups. As $f_*c'$ and $c$ agree on all facets that contain $\tau$, we obtain \eqref{eq:degree-specialization} from the surviving terms.

If $P(W)=0$ in $\AR_X$, then the evaluation on $X$ vanishes by the same argument with the parameter relations as on $Y$. It follows that all tests of $\overline P(W_0)$ vanish, and this proves the first isomorphism in \eqref{eq:monotone-fibres}.

\emph{Dividing by the Lefschetz element.} From now on, $X,Y$ are homology spheres, $f_*[X]=\delta[Y]$ with $\delta\ne0$, and $\operatorname{char}\fld=2$. Taking $c'=[X]$ and $y^\alpha=1$ in \eqref{eq:degree-specialization}, we obtain for any homogeneous $H$ of degree $d$ over $\mathcal O$ that
\begin{equation}\label{eq:sphere-specialization}
       \overline{\Vol_X(H(W))}=\delta\,\Vol_Y(\overline H(W_0)).
\end{equation}
Above the middle, $\BR_Y$ vanishes by Theorem~\ref{thm:weak-lefschetz} and duality. Let $P$ be homogeneous over $\mathcal O$ of degree $1\le i=j+1\le d/2$, and assume that
\[
             P(W)=\ell_X u\quad\text{in }\AR_X,\qquad u\in\AR_X^j.
\]
Alas, the coefficients of $u$ may have poles, and we therefore follow the linear stress of $u$ from Lemma~\ref{lem:stress},
\[
               \Omega_u(D)=\Vol_X(uD),\qquad \deg D=d-j,
\]
and show that its values on products of entries of $W$ are regular, and vanish modulo $t$ whenever one factor is a $q_v$.

To this end, let $m=d-2j$, and let $N$ be the maximum of zero and the pole orders of $\Omega_u(W^\alpha)$ for $|\alpha|=d-j$. For a product $M$ of $m-1$ entries of $W$, we differentiate after applying the degree map, and obtain
\[
 \partial_{a_{d+1,s}}\Omega_u(P(W)M)
 =\partial_{a_{d+1,s}}\Vol_X(u^2\ell_X M)
 =\Vol_X(u^2W_sM).
\]
Indeed, $\Vol_X$ is independent of the last row, and derivatives kill squares. The left side has pole order at most $N$, because $P$ has regular coefficients and these derivatives preserve $\mathcal O$.

We now apply the Parseval--Rayleigh identity of Proposition~\ref{prp:Frob-adjoint} with $q=2$. For a product $C$ of $m$ entries of $W$, we obtain
\[
 \Vol_X(u^2 C)=
 \Omega_u\big(\Ev_2(C L_1(W)\cdots L_d(W))\big)^2.
\]
If we expand the right hand side, then each term is a product of one coefficient from each row times a square. It follows that
\begin{equation}\label{eq:stress-specialization}
 \partial_{a_{1s_1}}\cdots\partial_{a_{ds_d}}\Vol_X(u^2 C)
     =\Omega_u\big(\Ev_2(C W_{s_1}\cdots W_{s_d})\big)^2 .
\end{equation}
Note that the dependence of $u$ and $\Vol_X$ on the parameters is inside the squares.

We split the $2(d-j)=m+d$ factors of $(W^\alpha)^2$ into $m$ for $C$ and $d$ for the derivatives. On the right, we then obtain $\Omega_u(W^\alpha)^2$, with pole order at most $N$ by the preceding estimate. Hence $2N\le N$, and therefore $N=0$.

Assume now that $W^\alpha$ contains $q_v$. We replace one of the corresponding two factors in $(W^\alpha)^2$ by $y_{f(v)}$, and split again. Of the terms of $x_v y_{f(v)}$, only $x_v^2$ survives extraction, and hence
\[
                  \Ev_2(q_v y_{f(v)})=t^{-1/2}q_v.
\]
The right hand side of \eqref{eq:stress-specialization} is now $t^{-1}\Omega_u(W^\alpha)^2$, and as it is regular we conclude that $\Omega_u(W^\alpha)$ vanishes modulo $t$.

\emph{The limiting stress.} The functional $D(z)\mapsto\overline{\Omega_u(D(y))}$ kills nonfaces and multiples of the parameters of $Y$, as $L_r(y,0)$ is a linear combination of the $q_v$ in $\AR_X$ for $r\le d$. By duality, it is $\Omega_{u_0}$ for some $u_0\in\AR_Y^j$. For any $D(z)$ of degree $d-i$, we obtain from \eqref{eq:sphere-specialization} that
\[
 \delta\,\Vol_Y(\overline P(W_0)D)
     =\overline{\Omega_u(\ell_X D(y))}
     =\Vol_Y(u_0\ell_Y D).
\]
We conclude that $\delta\,\overline P(W_0)=\ell_Y u_0$, and this proves the second isomorphism in \eqref{eq:monotone-fibres}.

\emph{Equality.} For Cohen--Macaulay complexes, $\FR/t\FR$ has the graded dimensions of $\AR_X$, namely the $h_i(X)$. For homology spheres in characteristic two, $\TR/t\TR$ has those of $\BR_X$, namely the $g_i(X)$ through the middle by Theorem~\ref{thm:weak-lefschetz}. In either special fibre $\DR$, let $\JR$ be the ideal generated by the images of the $q_v$. By \eqref{eq:monotone-fibres}, the dimensions of its graded pieces are the differences $h_i(X)-h_i(Y)$ or $g_i(X)-g_i(Y)$, respectively, and both inequalities follow. As $\DR$ is generated in degree one and $\JR$ by linear forms, we have $\JR_{i+1}=\DR_1\JR_i$ for $i\ge1$. Hence equality persists.
\end{proof}

For a map of nonzero degree between homology spheres that identifies vertices, we have $h_1(X)>h_1(Y)$ by surjectivity. By symmetry, the inequality is also strict at $d-1$, and hence at every interior index.

\section{Squares in twisted cohomology}\label{sec:tate}

So far, we have used exterior coefficients on the faces of $\varSigma$. We now let the same columns act on an exterior algebra by monodromy, which realizes the entire multiplication in $\AR$ by a cup product. We then keep the space fixed and change the coefficients. This puts two recent theorems of Choi \cite{Cho26}, Singer vanishing and Gal's conjecture, into the same picture. The arguments are similar in part, and in Remark~\ref{rem:choi} we compare them and say what is more general here. We kept the notation similar to his.

\subsection{The face ring as a twisted cup product}\label{ssc:generic}
For a simplicial complex $\varSigma$ on $V$ and $\fld$ of characteristic two, let
\[
 \FR=\fld[\varSigma],\qquad B_\varSigma=(\R P^\infty,*)^\varSigma
 =\bigcup_{\sigma\in\varSigma}(\R P^\infty)^\sigma\times\{*\}^{V\ssm\sigma}.
\]
The fundamental group of $B_\varSigma$ is the right-angled Coxeter group $W_\varSigma$ with generators $s_v$ of order two that commute along edges \cite[Corollary~3.4]{PV16}. We write $W_\sigma=\langle s_v:v\in\sigma\rangle$.

\begin{lem}\label{lem:poly-model}
For a left $\fld W_\varSigma$-module $N$, the cellular cochains of $B_\varSigma$ are
\[
 \mathcal P_\varSigma(N)=\left(\FR\otimes_\fld N,\quad
 \delta=\sum_v x_v(1+s_v)\right)
\]
in polynomial degree. If $N$ is free over $\fld W_\sigma$ for each face $\sigma$, then the squarefree subcomplex $\bigoplus_{\sigma\in\varSigma}x_\sigma N^{W_\sigma}$ computes the same cohomology.
\end{lem}
\begin{proof}
A product cell corresponds to a monomial supported on a face. We use products of the usual lifted cells of $\R P^\infty$ based at a common lift. Each positive coordinate $v$ contributes $1+s_v$ to the boundary, and dualizing we obtain $\delta$. With trivial coefficients, this identifies the cup product with multiplication in $\FR$ by restriction from the full product \cite[Section~3.2]{AGIJLW25}.

On the squarefree subcomplex, $1+s_v$ kills the summand at $\sigma$ for $v\in\sigma$, and maps its coefficients into $N^{W_{\sigma\cup v}}$ for $v\in\lk\sigma$. We filter by support size at least $a$. The graded piece of support $\sigma$ is $x_\sigma\fld[x_v:v\in\sigma]\otimes_\fld N$ with differential $\sum_{v\in\sigma} x_v(1+s_v)$. As $\fld W_\sigma$ is exterior on the $1+s_v$, each free summand gives a Koszul complex, whose top exterior line consists of the invariants, and taking cohomology sets all the variables of $\sigma$ to zero in the polynomial factor after $x_\sigma$. It follows that exactly $x_\sigma N^{W_\sigma}$ survives. As the filtration is finite, this proves the claim.
\end{proof}

Given an l.s.o.p.\ $\theta_i=\sum_v a_{iv}x_v$, let $M_\Theta=\Lambda(y_1,\dots,y_d)$ with $s_v$ acting by multiplication by $1+\ell_v(y)$, where $\ell_v(y)=\sum_i a_{iv}y_i$. As $\ell_v^2=0$, this defines an action. Moreover, it follows from linear independence on each face $\sigma$ that $M_\Theta$ is free over $\fld W_\sigma$.

\begin{obs}\label{obs:generic}
Let $\varSigma$ be Cohen--Macaulay of dimension $d-1$, and let $\AR=\FR/(\Theta)$ and $Y=y_1\cdots y_d$. Then we have $H^j(B_\varSigma;M_\Theta)=\AR^jY$.
\end{obs}
\begin{proof}
The differential $\sum_v x_v\ell_v(y)=\sum_i\theta_i y_i$ is Koszul for the regular sequence $\Theta$ \cite[Chapter~II]{Sta96}, and only the top exterior degree survives. Hence the coefficient map $1\mapsto Y$ induces the quotient $\FR\to \AR$ followed by multiplication by $Y$.
\end{proof}

\begin{rem}\label{rem:Lee}
For an $\Ft$-homology sphere $\varSigma$, every $k$-stress is of the form $\omega_u$, see also Lee's description over the reals \cite[Theorems~9--11]{Lee96}. Here is a proof in characteristic two that uses the support filtration of Lemma~\ref{lem:poly-model}. Let $Y=y_1\cdots y_d$ in the exterior module $M_\Theta$ of Observation~\ref{obs:generic}. The squarefree subcomplex there computes $\AR^k(\varSigma)Y$ in exterior degree $d$ and cochain degree $k$, and its generators in this bidegree are $x_\sigma Y$ with $|\sigma|=k$. The incoming differential at $\rho$, $|\rho|=k-1$, sends $x_\rho\mu$ to
\[
  \sum_{v\in\lk\rho}x_{\rho\cup v}\,\ell_v\mu,
  \qquad \mu\in \ell_\rho\Lambda\cap\Lambda^{d-1},\quad
  \ell_\rho=\prod_{w\in\rho}\ell_w.
\]
The perfect exterior pairing identifies these $\mu$ with the functionals $\lambda$ that vanish on the columns of $\rho$, via $\ell_v\mu=\lambda(a_v)Y$. Indeed, multiplication by each $\ell_w$ for $w\in\rho$ kills $\mu$, and conversely we may complete those independent forms to a basis. It follows that the dual of this presentation consists exactly of the $k$-stresses, and Poincar\'e duality identifies it with $\AR^{d-k}(\varSigma)$ by $u\mapsto\omega_u$.
\end{rem}

\begin{prp}[The intersection product as a twisted cup product]\label{prp:face-square}
Under the assumptions of Observation~\ref{obs:generic}, let $\AR=\AR(\varSigma;\Theta)$ and $M=M_\Theta$. Then there is an identification
\[
 H^j(B_\varSigma;M\otimes_\fld M)\ \cong\ \AR^j\otimes_\fld\Lambda(z_1,\dots,z_d)
\]
under which the swap acts as the identity and
\[
 (uY)\smile(vY)\ \longmapsto\ uv\otimes z_1\cdots z_d .
\]
In particular, the cup square recovers the Frobenius square of $\AR$.
\end{prp}

\begin{proof}
We write $M\otimes_\fld M=\Lambda(y,z)$, $r_i=y_i+z_i$, $P=r_1\cdots r_d$ and $Z=z_1\cdots z_d$. In the diagonal action, we have
\[
 1+s_v\otimes s_v=\ell_v(r)(1+\ell_v(z)),\qquad
 \delta=\sum_i r_i\theta'_i,\quad
 \theta'_i=\sum_v a_{iv}x_v(1+\ell_v(z)).
\]
The substitution $x_v\mapsto x_v(1+\ell_v(z))$ is an involutive automorphism of $\FR\otimes_\fld\Lambda(z)$, as it preserves the nonface ideal, and it carries $\Theta$ to $\Theta'$. Applying the Koszul calculation in the $r_i$, we obtain representatives $P f(x,z)$ with $f$ taken modulo $(\Theta')$. We now undo the substitution and drop $P$ to obtain the asserted identification. The swap fixes $r_i$ and sends $z_i$ to $z_i+r_i$, so that it fixes each $P f(x,z)$.

It remains to prove the formula. To this end, we lift $u,v$ to $\FR$. By naturality of the cup product under $1\mapsto Y$, the product of their images is represented by the product of the lifts times $YZ=PZ$. But the substitution has no effect after multiplication by $Z$, and the formula follows.
\end{proof}

Theorems~\ref{thm:mixedlink} and~\ref{thm:van-kampen} now identify three intersections for a middle class of an $\Ft$-homology $(2k-1)$-sphere. Taking the coefficient of $Z$, we obtain
\[
 \Vol\big([Z]((uY)\smile(uY))\big)=\Vol(u^2)=I(Z_k(u),B)
 =\big\langle\vk(\varSigma^{(k-1)}),Z(u)\big\rangle ,
\]
where $\partial B=Z_k(u)$. For generic $\Theta$, this square detects $u$ by Theorem~\ref{thm:anisotropy}, even though $H^0(B_\varSigma;M_\Theta\otimes_\fld M_\Theta)\ne0$. We will see next how vanishing for tensor coefficients can itself force injectivity.

\subsection{From the diagonal to the middle square}
We work over $\Ft$. For a local system $M$, let $P=M\otimes_{\Ft}M$ with the diagonal action, and let $\tau$ interchange the factors. We call the elements of the image of $1+\tau$ \emph{norms}. In the preceding example, the change of scalars $P\to M\otimes_\fld M$ respects $\tau$, and on the target cohomology the norms vanish. In general, we take the quotient by them.

\begin{thm}\label{thm:middle-square}
Consider a connected CW complex $X$ with fundamental group $G$, and an $\Ft[G]$-module $M$. If $H^j(X;P)=0$ for all $j<n$, then $H^j(X;M)=0$ for $2j<n$. Moreover, if $n=2p>0$, then the map
\[
 H^p(X;M)\longrightarrow H^n(X;P)/(1+\tau)H^n(X;P),
                \qquad [a]\longmapsto[a\smile a]
\]
is well defined, additive and injective.
\end{thm}
\begin{proof}
Let $S=\ker(1+\tau)$ and $I=\im(1+\tau)$ in $P$. In a tensor basis, $S$ is spanned by the sums over two-element orbits and the diagonal tensors, and the former span $I$. It follows that $m\mapsto m\otimes m$ induces an equivariant isomorphism $M\to S/I$. We write $\varphi:S\to M$ for the quotient followed by its inverse.

We use a simplicial model for $X$, and will simply write $H^j(-)=H^j(X;-)$. Assume that $q$ is the first degree with $H^q(M)\ne0$ and $2q\le n$, where $n>0$. Then $q>0$, because a nonzero invariant would have a nonzero invariant tensor square. The sequences
\[
 0\to S\to P\xrightarrow{1+\tau}I\to0,\qquad
 0\to I\to S\xrightarrow{\varphi} M\to0
\]
give $H^q(S)=0$. Indeed, we have $H^0(S)=0$, and for $i<q$ it follows from $H^{i-1}(M)=H^i(S)=0$ and the second sequence that $H^i(I)=0$. By the first sequence, we then have $H^{i+1}(S)=0$, as $i+1<n$.

Consider now a cocycle $a$ that represents a nonzero class in degree $q$. On the universal cover, with simplex orders lifted from $X$, Steenrod's equivariant cup-$i$ diagonals \cite{Ste47,MM23} give $c_i=(a\otimes a)\Delta_i$ in degree $2q-i$ with
\[
 c_0=a\smile a,\qquad \delta c_i=(1+\tau)c_{i-1},\qquad
 c_q(s)=a(s)\otimes a(s).
\]
Suppose that $[c_0]=(1+\tau)[w]$ for a cocycle $w$, which is automatic if $2q<n$. We write $b_0=c_0+(1+\tau)w=\delta w_0$, and inductively define $b_i=c_i+(1+\tau)w_{i-1}$. Then we have
$\delta b_i=(1+\tau)(c_{i-1}+b_{i-1})=0$, as $(1+\tau)^2=0$.
For $1\le i<q$, we can write $b_i=\delta w_i$ by vanishing in degree $2q-i$. Finally, $b_q$ is an $S$-valued cocycle with $\varphi(b_q)=a$, which contradicts $H^q(S)=0$.

This shows the vanishing and the injectivity. The square is well defined by the cohomological cup product, and it is additive modulo norms because by the cup-one identity the two mixed products differ by the swap in cohomology.
\end{proof}

\subsection{Separating translates}\label{ssc:separation}
Let $G$ be residually torsion-free nilpotent with a fixed bi-order, let $k$ be any field, and let $\DR$ denote the division closure of $kG$ in the Malcev--Neumann series ring $k((G))$. For $a\in \DR$, we write $a=\sum_x a_x x$. We give $\TR=\DR\otimes_k\DR$ its outer $\DR$-bimodule structure and the commuting right action $(a\otimes b)h=ah\otimes h^{-1}b$, which preserves the product of two translates. It turns out that we can still extract their coefficients after imposing arbitrary module relations.

\begin{thm}\label{thm:separation}
For every left $kG$-module $M$, the natural map
\begin{equation}\label{eq:sep}
 \Phi_M:\TR\otimes_{kG}M\longrightarrow\prod_{g\in G}M,\qquad
 (a\otimes b)\otimes m\longmapsto
 \left(\sum_{xy=g} a_x b_y\, x m\right)_{g\in G}
\end{equation}
is injective. In particular, $\TR$ is faithfully flat over $kG$.
\end{thm}

We prove this in Appendix~\ref{app:separation}, and first discuss the consequence for local coefficients. Let $Y\to X$ be a connected regular $G$-cover, and give $\DR\otimes_k\DR$ the diagonal left action of $G$. Inversion extends to an anti-involution $*$ of $\DR$. Indeed, the opposite division ring with the inverted embedding of $G$ is again Hughes-free, and Hughes uniqueness therefore gives the extension, whose square fixes the generators \cite[Section~2.3]{JZ21}. If we convert to a right action by inversion, then $a\otimes b\mapsto a^*\otimes b$ identifies the module with $\TR$. It follows that
\begin{equation}\label{eq:regular}
 H_j(X;\DR\otimes_k \DR)\cong H_j(\TR\otimes_{kG} C_\bullet(Y;k))
       \cong \TR\otimes_{kG}H_j(Y;k).
\end{equation}

\begin{cor}\label{cor:regular}
Let $Y\to X$ be such a cover of a finite connected simplicial complex that satisfies Poincar\'e duality of dimension $n$ over $\Ft$ with all local coefficients. Assume that $Y$ is $\Ft$-acyclic, and take $k=\Ft$. Then we have $H^j(X;\DR)=0$ for $2j\ne n$, and for $n=2p>0$ the cup square induces an additive injection
\[
 H^p(X;\DR)\ \lhook\joinrel\longrightarrow\ \DR/\{b+b^*:b\in \DR\}.
\]
\end{cor}
\begin{proof}
By duality and \eqref{eq:regular}, we have $H^j(X;\DR\otimes_k\DR)=0$ for $j<n$, and the lower half follows from Theorem~\ref{thm:middle-square}. For the upper half, observe that cochains with coefficients in $\DR$ are the $\DR$-dual of $\DR\otimes_{kG}C_\bullet(Y;k)$, with right multiplication on $\DR$. The involution exchanges this convention with that of duality, and we conclude that $\dim_{\DR} H^j=\dim_{\DR} H_j=\dim_{\DR} H^{n-j}$.

In degree $n$, cap product with the fundamental class identifies $H^n(X;\DR\otimes_k \DR)$ with $\DR\otimes_{kG}\DR\cong \DR$ by multiplication. Indeed, the elements that pass through the tensor sign for all outer factors form a division subring containing $kG$. In diagonal coordinates, $a\otimes b$ goes to $a^*b$ and the swap to $*$. It remains to apply Theorem~\ref{thm:middle-square}.
\end{proof}

\begin{cor}[Singer vanishing]\label{cor:singer}
Let $X$ be a finite connected aspherical simplicial complex that satisfies Poincar\'e duality of dimension $n$ over $\Ft$ with all local coefficients. If its fundamental group is virtually residually torsion-free nilpotent, then we have
\[
 b_j^{(2)}(X)=b_j^{(2)}(X;\Ft)=0 \qquad (2j\ne n).
\]
In particular, this holds if the group virtually embeds in a right-angled Artin group.
\end{cor}
\begin{proof}
We pass to a finite connected cover $X'$ whose group is residually torsion-free nilpotent. Duality passes to $X'$ by Shapiro's lemma, as induction and coinduction agree at finite index. The group has a bi-order, as it embeds in a product of torsion-free nilpotent groups, and we can apply Corollary~\ref{cor:regular} to the universal cover. For $F=\Q,\Ft$, let $\DR_F$ denote the corresponding division closure for $\pi_1X'$. The normalized dimension
\[
 \frac{\dim_{\DR_F} H_j(X';\DR_F)}{[X':X]}
   =\inf_{X''\to X'} \frac{b_j(X'';F)}{[X'':X]}
\]
over finite connected covers is $b_j^{(2)}(X;F)$, with the usual $L^2$-Betti number for $F=\Q$ \cite[Section~2.1 and Theorem~2.5]{AOS24}. By universal coefficients, the rational infimum is bounded by the mod two one, which vanishes for $2j\ne n$.

For a subgroup of a right-angled Artin group, the central filtration with torsion-free abelian factors \cite[Theorems~4.12 and~6.4]{Wad11} gives residual torsion-free nilpotence, and a bi-order by the first nonzero term.
\end{proof}

\subsection{The real moment-angle complex}\label{ssc:coxeter}
Let us return to $\mathcal Z_K$ of Remark~\ref{rem:wu}, now for a flag $\Ft$-homology $(d-1)$-sphere $K$ on $m$ vertices. Note that we need no choice of parameters on $K$. The space $B_K$ classifies $W_K$ \cite[Corollary~3.4]{PV16}. The commutator subgroup $G_K=[W_K,W_K]$ has index $2^m$, and is the fundamental group of $\mathcal Z_K$. This closed $\Ft$-homology $d$-manifold has a contractible Davis cover with cubes $wW_\sigma$ \cite{Dav08,DO01}. We write $\gamma_K(z)=\sum_i\gamma_i(K)z^i$ as in Section~\ref{sec:signed}.

Here, duality holds with all local coefficients. To see this, observe that the block dual to a cube of type $\sigma$ is the cone on the subdivided link $\lk_K\sigma$, whose homology relative to the base is the fibre at the centre in degree $d-|\sigma|$ alone. We filter the barycentric subdivision by dual block dimension, as in Proposition~\ref{prp:homdiag}. In the boundary of the sum of maximal flags starting at a cube, the interior faces cancel in pairs, and deleting the first cube gives the immediate cofaces, with coefficient transport between centres. It follows that the sole surviving row is the cubical cochain complex in reversed degrees. Moreover, this identification is natural with respect to the local system.

\begin{cor}[Charney--Davis and the middle square]\label{cor:CD}
For the Hughes-free division ring $\DR$ of $\Ft[G_K]$, we have $H^j(\mathcal Z_K;\DR)=0$ for $2j\ne d$. If $d=2p>0$, then the middle square is injective modulo norms, and $\dim_{\DR} H^p(\mathcal Z_K;\DR)=2^{m-d}\gamma_p(K)$.
\end{cor}
\begin{proof}
The group $G_K$ embeds in a right-angled Artin group \cite[Proposition~5(2)]{LOS12}. We can therefore apply Corollary~\ref{cor:regular} to the Davis cover, using the order and filtration in the proof of Corollary~\ref{cor:singer}. For even $d$, counting cubes gives
$\chi(\mathcal Z_K)=\sum_{\sigma\in K}(-1)^{|\sigma|}2^{m-|\sigma|}=2^{m-d}h_K(-1)=(-1)^p2^{m-d}\gamma_p(K)$.
\end{proof}

In particular, we obtain the Charney--Davis inequality \cite{CD95}. But why change coefficients? With ordinary mod two coefficients, every positive-degree class on $\mathcal Z_K$ has square zero. Indeed, the stable splitting \cite[Section~4, especially Remark~4.3.2]{AGIJLW25} gives
\[
 \widetilde H^j(\mathcal Z_K;\Ft)\cong
 \bigoplus_{\emptyset\ne I\subseteq V}\widetilde H^{j-1}(K[I];\Ft)
\]
compatibly with Steenrod squares, where $K[I]$ is the full subcomplex on $I$. For $j>0$, $\Sq^j$ vanishes on each summand by instability. In Remark~\ref{rem:wu}, we obtained a nonzero square by passing to a quotient of $S^2\times S^2$. Here, we keep the space $\mathcal Z_K$ and change the coefficients.

To compare the squares on $B_K$, let $W=W_K$, $G=G_K$ and
\[
 N=\mathrm{Coind}_G^W \DR=\mathrm{Hom}_{\Ft[G]}(\Ft[W],\DR),\qquad (wf)(r)=f(rw).
\]
This module has right $\DR$-dimension $2^m$, and is free over each $\Ft W_\sigma$, as $W_\sigma$ acts freely on $G\backslash W$. Shapiro's lemma \cite[Proposition~III.6.2]{Brown82} identifies $H^j(\mathcal P_K(N))$ with $H^j(\mathcal Z_K;\DR)$.

The same comparison works for the square via
\[
 N\otimes_{\Ft}N\cong\mathrm{Coind}_G^W(\DR\otimes_{\Ft}N|_G),\qquad
 f\otimes b\longmapsto\big(w\mapsto f(w)\otimes wb\big).
\]
On each coset, this changes the second factor by an invertible map. By normality, $N|_G$ is a sum of conjugate twists of $\DR$, each isomorphic to $\DR$ by Hughes uniqueness \cite[Section~2.3]{JZ21}. Hence we have $H^j(B_K;N\otimes_{\Ft}N)=0$ for $j<d$ by Shapiro and \eqref{eq:regular} with duality. For even $d>0$, restriction to $G$ and evaluation at $1$ on both factors respect the swap, and carry the square of Theorem~\ref{thm:middle-square} to that of Corollary~\ref{cor:CD}.

\begin{table}[ht]
\centering\small
\begin{tabular}{@{}lll@{}}
\toprule
On $B_K$, $d=2p>0$ & Exterior coefficients $M_\Theta$ & Coinduced coefficients $N$\\
\midrule
Cohomology & $\AR^j(K;\Theta)Y$ & $H^j(\mathcal Z_K;\DR)$\\
Middle dimension & $h_p(K)$ over $\fld$ & $2^{m-d}\gamma_p(K)$ over $\DR$\\
Injectivity from & genericity of $\Theta$ & vanishing for $N\otimes_{\Ft}N$\\
\bottomrule
\end{tabular}
\caption{Two coefficient systems for the same polynomial differential.}\label{tab:dictionary}
\end{table}

\begin{samepage}
\begin{rem}[Anisotropy over a division ring]\leavevmode\label{rem:wu-division}%
What has become of the Frobenius in the last column of Table~\ref{tab:dictionary}? Let $h$ be a hermitian form on a right vector space $V$ over a division ring $D$ of characteristic two with involution $*$. Its algebraic Wu class \cite[Section~4]{Ran01} is the map
\[
 V\longrightarrow\widehat H^0(C_2;D)=\frac{\{s\in D:s^*=s\}}{\{b+b^*:b\in D\}},
 \qquad u\longmapsto [h(u,u)].
\]
We make this Tate cohomology group a right $D$-vector space by putting $[s]\cdot a=[a^*sa]$. The map is then linear. Indeed, whether we add two scalars or two vectors, the mixed terms add up to a norm. For $D=\fld$ with the trivial involution, we get back $\fld$, with $a$ acting by $a^2$. Taking $h(u,v)=\Vol(uv)$, we recognize the square of Theorem~\ref{thm:anisotropy}. In Corollary~\ref{cor:regular}, we take the middle pairing induced by $a\otimes b\mapsto a^*b$. In both cases, the assertion is that the Wu class is injective.

Which symmetric elements do we get this way? In Corollary~\ref{cor:regular}, for $n=2p>0$, we get all of them modulo norms. In other words, the square gives an isomorphism
\[
 H^p(X;\DR)\longrightarrow\widehat H^0(C_2;\DR).
\]
Indeed, put $P=\DR\otimes_{\Ft}\DR$ and compute the cohomology of $(C^*(X;P)[t,t^{-1}],\delta+t(1+\tau))$, with $\deg t=1$, in the two orders. Both filtrations are finite in each total degree. Taking $1+\tau$ first gives the cochains with coefficients in $\DR$ by the diagonal, so that only degree $p$ on $X$ survives. Taking $\delta$ first leaves only degree $2p$ by duality and \eqref{eq:regular}, with the swap acting on $\DR$ by $*$. To see that the isomorphism is indeed the square, take the $c_i$ in the proof of Theorem~\ref{thm:middle-square} with $q=p$. In the cocycle $\sum_{i=0}^p t^i c_i$, the coefficient of $t^p$ gives $a$ by the diagonal, and the constant term is $a\smile a$.
\end{rem}
\end{samepage}

Let $\fld=\Ft(\mathbf a)$ be the field of the generic parameters $\Theta$. We adjoin the entries of $\mathbf a$ to $\DR$ as iterated central Laurent series variables to obtain a division ring $\DR'$ containing $\fld$ centrally, and let $N'=N\otimes_{\DR} \DR'$.

\begin{cor}\label{cor:art-coeff}
For $d=2p>0$, the complex $(\AR(K;\Theta)\otimes_\fld N',\ \sum_v x_v(1+s_v))$ has cohomology only in degree $p$, of dimension $2^m\gamma_p(K)$ over $\DR'$.
\end{cor}
\begin{proof}
We extend scalars in $\mathcal P_K(N)$ to $\DR'$, and divide out the parameters successively. On the current complex $C$ the next parameter $\theta$ is regular, and the sequence $0\to C[-1]\xrightarrow{\theta}C\to C/\theta C\to0$ is therefore exact. If $C$ has cohomology only in degree $p$, then by the long exact sequence the same is true for $C/\theta C$, with twice the dimension. As there are $d$ steps, the claim follows.
\end{proof}

\subsection{Equilibrium and the gamma numbers}\label{ssc:gal}

How do we get from the middle number to all the others? We return to the equilibrium equations of Section~\ref{sec:prelim}. This time, the weight at a vertex will itself be a stress on its link. The critical observation is that imposing equilibrium once lowers the degree of the homology by one, which allows us to iterate.

Let $R=\operatorname{Hom}_{\DR'}(N',\DR')$ and
\[
 R_\sigma=\{\lambda\in R:\lambda s_v=\lambda\text{ for }v\in\sigma\},
 \qquad T_\sigma=\prod_{v\in\sigma}(1+s_v)\quad(\sigma\in K).
\]
On each regular summand for $W_\sigma$, $T_\sigma$ is the norm. It therefore maps $N'$ onto $(N')^{W_\sigma}$, and pullback along it identifies the dual of this space with $R_\sigma$, of left dimension $2^{m-|\sigma|}$. For a missing edge $uv$, the nontrivial element $(s_us_v)^2\in G$ acts on each coset coordinate by a conjugate of this element, whose difference from $1$ is invertible there, and hence $R_u\cap R_v=0$. By flagness, we conclude that $R_\sigma=0$ on nonfaces.

We start with $U^0_\sigma=R_\sigma$, and write $\sigma+v=\sigma\cup\{v\}$, where we allow $v\in\sigma$. At step $j$, let $t=d-2j$. For $t>0$, let $a_v^{(t)}$ denote the first $t$ entries of column $v$ of $\Theta$, and define
\begin{equation}\label{eq:gamma-step}
 U^{j+1}_\sigma=\ker\left(\bigoplus_{v\in V} U^j_{\sigma+v}
 \longrightarrow \fld^t\otimes_\fld U^j_\sigma,\qquad
 (\lambda_v)_v\longmapsto\sum_v a_v^{(t)}\otimes\lambda_v\right).
\end{equation}
The inclusions for reverse face containment are inherited at each step. For instance, a first stress in $U^1_\emptyset$ is a family $\lambda_v\in R_v$ that satisfies $\sum_v a_v\otimes\lambda_v=0$. For a second stress, the weights are first stresses in $U^1_v$, and we use two fewer rows. In $U^1_v$, the nonneighbours of $v$ have weight zero, and eliminating the weight at $v$ we obtain precisely the equations on $\lk_K v$ with columns projected modulo $a_v$.

\begin{prp}[Gal's conjecture]\label{prp:gal}
The maps in \eqref{eq:gamma-step} are onto. Moreover, for $\eta\in K$ we have
\[
 \dim_{\DR'} U^j_\eta=2^{m-|\eta|-j}j!\,\gamma_j(\lk_K\eta).
\]
In particular, $\gamma_j(K)$ is nonnegative, and if it vanishes, then so do all subsequent $\gamma$-numbers.
\end{prp}
\begin{proof}
For each face $\eta$, we form the complex
\[
 A^j_\eta(q)=\bigoplus_{\substack{\sigma\supseteq\eta\\|\sigma|-|\eta|=q}}U^j_\sigma
\]
with boundary deleting one vertex outside $\eta$ by inclusion. We show by induction that
\begin{equation}\label{eq:gamma-concentration}
 U^j_\eta=0\quad\text{if }|\eta|>t,\qquad
 H_q(A^j_\eta)=0\quad\text{unless }2q=t-|\eta|.
\end{equation}

At $j=0$, the complex is dual to cubical cochains on the slice of $\mathcal Z_K$ obtained by setting the coordinates in $\eta$ to zero. To see this, observe that the cochains of type $\sigma$ are $(N')^{W_\sigma}$ by evaluation on the cubes $wW_\sigma$. Adding $v$ acts by $1+s_v$, which is dual to inclusion because $T_{\sigma+v}=(1+s_v)T_\sigma$ for $v\notin\sigma$. Slicing retains exactly the types that contain $\eta$, with unchanged centres and incidence transports. Each component is a copy of $\mathcal Z_{\lk_K\eta}$, and as the link is induced, coordinate projection gives a retraction onto a chosen copy. Its group therefore embeds in $G$, and the restricted order realizes its division ring inside $\DR$. Hence Corollary~\ref{cor:CD} applies by scalar extension. For a facet, the slice consists of points.

Assume now that \eqref{eq:gamma-concentration} holds at step $j$, and let us prove surjectivity in \eqref{eq:gamma-step} by descending induction on $|\sigma|$. Above size $t$, both spaces vanish. At size $t$, the terms indexed by $v\in\sigma$ give an isomorphism by independence of the columns. Below size $t$, vanishing of $H_0(A^j_\sigma)$ says that
\[
 U^j_\sigma=\sum_{w\notin\sigma}U^j_{\sigma+w}.
\]
But each summand tensored with $\fld^t$ is already reached by surjectivity one face higher.

Applying \eqref{eq:gamma-step} over all $\sigma\supseteq\eta$, we obtain a short exact sequence of complexes. In the middle complex, each summand indexed by $v\notin\eta$ is contractible. Indeed, we can pair $\sigma$ missing $v$ with $\sigma+v$ by the identity on $U^j_{\sigma+v}$, and adding $v$ on the first member and taking zero on the second contracts the summand. Each $v\in\eta$, on the other hand, contributes a copy of $A^j_\eta$. On homology, the map to the last complex is therefore the column map for $\eta$ tensored with the identity. It is injective by independence, or by vanishing if $|\eta|>t$, and we conclude that
\[
 H_q(A^{j+1}_\eta)\cong
 \big(\fld^t/\spn\{a_v^{(t)}:v\in\eta\}\big)\otimes_\fld H_{q+1}(A^j_\eta).
\]
This proves the next concentration. The new spaces already vanish at sizes at least $t$. At size $t-1$, the new $H_0$ vanishes and has no incoming term, which proves the support assertion as well.

It remains to count. Let $L=\lk_K\eta$ and $s=d-|\eta|$. Differentiating the face polynomial
\[
 f_L(x)=\sum_{\tau\in L}x^{|\tau|}
 =(1+2x)^s\gamma_L\left(\frac{x(1+x)}{(1+2x)^2}\right)
\]
and using $f'_L=\sum_{v\in L}f_{\lk_L v}$, we obtain
\[
 \sum_{v\in L}\gamma_j(\lk_L v)
 =2(s-2j)\gamma_j(L)+(j+1)\gamma_{j+1}(L).
\]
On the other hand, taking dimensions in \eqref{eq:gamma-step} gives
$\dim U^{j+1}_\eta=\sum_{v\in L}\dim U^j_{\eta+v}-(s-2j)\dim U^j_\eta$.
The formula follows by induction from $\dim R_\eta=2^{m-|\eta|}$. Finally, if $U^j_\emptyset=0$, then all its subspaces vanish, and we have $U^{j+1}_\emptyset=0$ by \eqref{eq:gamma-step}.
\end{proof}

\begin{rem}\label{rem:choi}
Singer vanishing for groups that virtually embed in right-angled Artin groups and Gal's conjecture was also proven by Choi \cite[Theorems~1.1 and~1.2]{Cho26}. The two arguments run in parallel. The vanishing below the middle degree in Theorem~\ref{thm:middle-square} is \cite[Proposition~4.4]{Cho26}, with the same cup-$i$ argument. Theorem~\ref{thm:separation} is a bit more general than \cite[Lemma~3.3]{Cho26}, and both proofs embed a tensor ring in a division ring. Duality on $\mathcal Z_K$ is also found in \cite[Lemma~4.6]{Cho26}.

What is more general here? Choi proves injectivity for the boundary map of a tree, and by induction he obtains the Tor vanishing for subgroups of right-angled Artin groups \cite[Theorem~3.5]{Cho26}. If we record the product of translates in a second copy of the group, then we obtain an injection for every module, and no tree is needed. Hence the Tor vanishing holds for all residually torsion-free nilpotent groups, and Corollary~\ref{cor:singer} for all groups that are virtually of this kind. In Corollary~\ref{cor:regular}, an $\Ft$-acyclic regular cover replaces asphericity. Finally, starting the cup-$i$ argument with a square that is a norm gives injectivity also in the middle degree.

Note that a residually torsion-free nilpotent group need not virtually embed in a right-angled Artin group. To see this, consider the mapping torus of a Dehn twist along an essential separating curve on a closed surface of genus at least two. Its group is residually torsion-free nilpotent, as the twist acts trivially on homology \cite[Example~7.20]{DS21}. However, it does not virtually embed in a right-angled Artin group, because this graph manifold is not nonpositively curved \cite[Theorem~1.1 and Section~2.2]{Liu13}. There are also examples with nonzero middle $L^2$-Betti number. Let $B$ be a closed aspherical manifold with residually torsion-free nilpotent group and $\chi(B)\ne0$, and pull the surface bundle back along a map $B\to S^1$ that is nontrivial on fundamental groups. The group of the total space is again residually torsion-free nilpotent \cite[Corollary~7.18]{DS21}, and it contains the group of the mapping torus of a power of the twist.

For Gal's conjecture, the last step differs. In \cite[Section~5]{Cho26}, the auxiliary maps enter a single complex whose Euler characteristic gives the answer, and their kernel dimensions $d-2j$ are the numbers of equilibrium rows here. We dualize the cubical cochains first. At each step, the link homology then makes the equilibrium map onto, and counting its kernel gives the next $\gamma$-number. Moreover, if one $\gamma$-number vanishes, then so do all subsequent ones.
\end{rem}

%\clearpage
\appendix
\parskip=4pt plus 1pt minus 1pt

\section{Separation of translates}\label{app:separation}

We embed a tensor ring in a division ring, and use a second copy of the group to record the product of two translates. See Remark~\ref{rem:choi} for the relation to the Tor calculation.

\begin{proof}[Proof of Theorem~\ref{thm:separation}]
Each sum is finite by well-ordering of the two supports \cite[Section~1.5]{Co06}. Balancing follows if we replace $(x,y)$ with $(xh,h^{-1}y)$, which preserves $xy$ and replaces $xm$ with $x(hm)$.

\emph{The rank input.} For a division ring $\ER$, consider a second copy of $G$ with symbols $[g]$ commuting with $\ER$. The division closure of $\ER[G]$ in $\ER((G))$ is Hughes-free. Indeed, the division closure of a subgroup algebra has support in that subgroup, and distinct cosets have disjoint supports. By Jaikin-Zapirain \cite[Theorem~1.1 and Section~2.5]{JZ21}, for every matrix $B$ over $\ER[G]$ we have
\begin{equation}\label{eq:rank}
  \operatorname{rk}_{\ER}\epsilon(B)\leq \operatorname{rk}_{\ER((G))}B,\qquad
  \epsilon:\ER[G]\longrightarrow \ER,\quad [g]\longmapsto 1 .
\end{equation}
Here, it is important that the theorem allows noncommutative $\ER$.

It follows that a rational expression over $\ER[G]$ that vanishes in $\ER((G))$ and is defined after augmentation also vanishes after augmentation. To see this, we write it as $uP^{-1}v$, with $P$ square over $\ER[G]$ and invertible in both evaluations. Constants have $P=(1)$, and sums use block diagonal matrices. For the product of $uP^{-1}v$ and $wQ^{-1}z$, we use
\[
  (u,0)
  \begin{pmatrix} P&-vw\\0& Q\end{pmatrix}^{-1}
  \binom{0}{z}.
\]
For the inverse of $uP^{-1}v$, we take the negative of the bottom right entry of
$\left(\begin{smallmatrix}P&v\\u&0\end{smallmatrix}\right)^{-1}$.
These constructions are valid recursively whenever the stated inverses exist. Finally, $\left(\begin{smallmatrix}P&v\\u&0\end{smallmatrix}\right)$ has rank $\operatorname{size}(P)+\operatorname{rk}(uP^{-1}v)$ in both evaluations, and \eqref{eq:rank} therefore proves the assertion. Note that no augmentation of an infinite series is involved.

\emph{The coefficient calculation.} Let $\mathcal U=\TR\otimes_{kG}M$ and $z_m=(1\otimes1)\otimes m$. In the outer $\DR$-bimodule $\mathcal U$, we have $z_{xm}=xz_mx^{-1}$. We embed the tensor ring
$\DR\oplus\mathcal U\oplus(\mathcal U\otimes_{\DR}\mathcal U)\oplus\cdots$
in a division ring $\ER$ by \cite[Corollaries~2.5.2 and~7.5.14]{Co06}, taking the division closure so that $k$ remains central. In particular, the degree-one summand embeds. Moreover, there is a ring embedding
\[
  \DR\longrightarrow \ER((G)),\qquad
  a\longmapsto\widehat a=\sum_{x\in G}a_x\,x[x].
\]
Indeed, we have $x[x]\,y[y]=xy[xy]$, and supports are unchanged. For $\xi=\sum_i(a_i\otimes b_i)\otimes m_i$, let $F=\sum_i\widehat a_i z_{m_i}\widehat b_i$. The coefficient of $[g]$ is
\[
  \sum_{i,\,xy=g}(a_i)_x(b_i)_y\,x z_{m_i}y
  =z_{\Phi_M(\xi)_g}\,g .
\]
Assume now that $\Phi_M(\xi)=0$, and therefore $F=0$. We express each $a_i,b_i$ rationally over $kG$. Replacing $x$ by $x[x]$, we obtain rational expressions for their hats, and under $\epsilon$ every intermediate denominator returns to its original nonzero value in $\DR$. Using \eqref{eq:rank}, we conclude that $\sum_i a_i z_{m_i} b_i=0$ in $\ER$, which says that $\xi=0$ in $\mathcal U$.

Naturality of \eqref{eq:sep} shows that $\TR\otimes_{kG}-$ preserves injections, and it detects nonzero modules because $\Phi_M(z_m)_1=m$.
\end{proof}

In particular, we have $\operatorname{Tor}^{kG}_j(\DR,\DR)=0$ for $j>0$. Indeed, for a free left resolution $P_\bullet$ of $k$, the tensor product $P_\bullet\otimes_k\DR$ with diagonal action is a free resolution of $\DR$. The identification $a\otimes(p\otimes b)\mapsto(a\otimes b)\otimes p$ then reduces the calculation to $\TR\otimes_{kG}P_\bullet$, whose higher homology vanishes by flatness.

%\clearpage
\section{Nine vertices and a change of coefficients}\label{app:surgery}

The moment curve gives nine crossings for the complete three-skeleton on nine vertices. Can one put this skeleton in a homology six-sphere? For a mod two homology sphere, Proposition~\ref{prp:homdiag} and Example~\ref{ex:vKF} give a negative answer. Over the rationals, on the other hand, one can absorb each crossing into the intersection pairing of the ambient space, and then cancel this pairing on the marked cycles by changing the vertex links. A linking number of two yields both the required half in the intersection calculation and two copies of $\Z/2$ in the link.

\begin{thm}\label{surg:construction}
For every $n\ge9$, there is a simply connected triangulated rational homology six-sphere $S_n$ that contains $P_n=(\Delta^{n-1})^{(3)}$ as an induced subcomplex. Its only singularities are the $n$ vertices of $P_n$, whose links $L_v$ are simply connected smooth rational homology five-spheres with
\[
 H_2(L_v;\Z)=(\Z/2)^{2r_v},\qquad r_v>0,\qquad
                   \sum_v r_v=4\binom n7 .
\]
\end{thm}

Two consequences explain the relevance of the original triangulation. First, $f_3(P_n)/f_2(P_n)=(n-3)/4$ is unbounded, and already $f_3(P_9)=126$ exceeds the cyclic bound $125$ in Theorem~\ref{thm:face-bounds}. Second, for any seven parameters $\Theta$ and linear form $\ell$ over a field $\fld$ of characteristic zero, restriction gives
\[
 \operatorname{coker}\bigl(\ell:\AR^3(S_n)\longrightarrow\AR^4(S_n)\bigr)
   \twoheadrightarrow\bigl(\fld[P_n]/(\Theta,\ell)\bigr)_4 .
\]
At least $n-8$ variables remain, and there are no relations in degree four among them. It follows that the corank is at least $\binom{n-5}4$, with generic equality by Proposition~\ref{rp:corank}. As $h_3=h_4$, weak Lefschetz fails for every choice.

\begin{rem}[Correction to {\cite{Adi18}}]
In the argument just before \cite[Theorem~9.1]{Adi18}, I sketched how to use simple connectivity of links to complete the railway construction in the case of rational homology manifolds. The examples above show that this does not suffice, and ignores the mod-2 obstruction. They disprove \cite[Theorems~9.1(1) and~9.2(1)]{Adi18} in the stated generality. Note that on a rational homology sphere, the lower socle vanishes. The examples also disprove the extension of the Gr\"unbaum--Kalai--Sarkaria bound in \cite[Remark~1.1]{Adi18} to rational homology spheres. The singular vertices are essential to this construction. The PL manifold and Euclidean embedding statements are unaffected.
\end{rem}

\subsection{Moving crossings to vertices}
We work over $\Q$ unless specified. Let $P=P_n$, number the vertices from $0$ to $n-1$, and orient the tetrahedra in increasing order. We write $u_\sigma$ for the coefficient of $\sigma$ on three-chains. We place the vertices at $p_i=(i,i^2,\ldots,i^6)$, extend affinely, and translate the second factor by $w=\varepsilon e_6$ for $0<\varepsilon\ll1$. Let $T_{\sigma\tau}=p(\sigma)\cdot(p(\tau)+w)$ denote the signed intersection. We choose an order of the tetrahedra, and define
\[
 D=\sum_{\substack{\sigma<\tau\\\sigma\cap\tau=\emptyset}}
 T_{\sigma\tau}\,u_\sigma\wedge u_\tau,\qquad
 C=\tfrac12\sum_{\substack{\sigma<\tau\\|\sigma\cap\tau|=1}}
 (T_{\sigma\tau}-T_{\tau\sigma})\,u_\sigma\wedge u_\tau .
\]
Here, $(u\wedge v)(x,y)=u(x)v(y)-u(y)v(x)$. The disjoint intersections persist with opposite signs in the two orders. Pairs that share an edge are separated, because $e_6$ lies outside the span of differences on at most six vertices by Vandermonde. It follows that $D+C$ is the alternating part of $T$, and that
\[
               (D+C)|_{H_3(P)\times H_3(P)}=0 .
\]
Indeed, we have $H_3(P)=Z_3(P)$, and two compact cycles in $\R^6$ have zero intersection number.

By Lemma~\ref{lem:moment}, there is one disjoint crossing per eight-set. On a seven-set $A$, let $\lambda_i=\prod_{j\in A\ssm\{i\}}(i-j)^{-1}$. Interpolation gives $\sum\lambda_i=0$ and $\sum\lambda_i p_i=e_6$, with signs $+,-,+,-,+,-,+$. For a hit with common vertex $v$, the difference of the two barycentric vectors must be $\varepsilon\lambda$. Hence the three vertices exclusive to the first tetrahedron have positive signs, and those exclusive to the second have negative signs. Each choice of $v$ among the four positive vertices works, with weights $\varepsilon|\lambda_i|$ off $v$ and the remaining weight at $v$ on each side. All these hits are interior and transverse, and a small generic perturbation of the $p_i$ preserves the list and signs and avoids triple points. We conclude that $D$ has $\binom n8$ nonzero coefficients $\pm1$, and that $C$ has $4\binom n7$ coefficients $\pm1/2$. Note that every vertex can occupy an odd position on some seven-set.

\emph{Why a half?} On $P_9$, let $z_A=\partial[0,A]$ for four-sets in $\{1,\ldots,8\}$. For an alternating form $h$ with odd denominators, we sum $h(z_A,z_B)$ modulo two over unordered partitions into two four-sets. On $u_\sigma\wedge u_\tau$, this sum is one precisely for disjoint tetrahedra. Indeed, if one misses $0$, then it forces its entire block, and the other must fit the remaining block together with $0$. If both contain $0$, then disjoint triples can be completed in two ways and overlapping triples in none. The sum for $D$ is therefore $9\bmod 2=1$, and it follows that no alternating correction supported on incident tetrahedra with only odd denominators can cancel $D$ on cycles.

\subsection{Realizing the half by linking}
We compactify to $S^6$. At each double point, we replace a small coordinate ball by $S^3\times S^3$ punctured at the intersection of its factors, where an orientation-reversing boundary identification matches the ordered pair of coordinate two-spheres. The two punctured factors are disjoint three-balls, and replacing the two disks therefore gives a PL embedding of $P$ in $M=\#^{\binom n8}(S^3\times S^3)$. The pullback of its pairing is $-D$. To see this, observe that in each summand the two factor coefficients are the corresponding tetrahedron coefficients in the replacement orientations. The gluing reverses ambient orientation, and reversing both capping disks leaves their product sign unchanged. Moreover, different summands are orthogonal.

We now remove disjoint open conical balls at the marked vertices. In the boundary $S^5$ at $v$, the trace is $K_v=\lk_P v$. We orient $vI$ with $v$ first for a triangle $I$ in $K_v$, and each summand of $-C$ now reads $\pm\tfrac12 u_{vI}\wedge u_{vJ}$. Consider a meridian two-sphere about an interior point of each of $I,J$, using distinct points and disjoint normal disks throughout, and orient the disks to meet the triangles positively. Linking with the trace of a cycle $x$ then gives $u_{vI}(x),u_{vJ}(x)$ up to a common boundary sign.

We give each pair linking number $2$ or $-2$ by tubing one member to two oriented small meridians of the other. The added disks miss $K_v$ and the other pairs, and by general position the tubes can follow disjoint arcs off them. This preserves the trace linkings and keeps different pairs unlinked. The normal three-plane bundles are trivial, as they are stably trivial over $S^2$. Attaching framed three-handles along these spheres off $K_v$, we obtain $W$.

By the handle sequence, the old basis of $H_3(M)$ together with the handle cores capped by bounding chains in the boundary collars gives a basis of $H_3(W)$, as the punctured $M$ has $H_2=0$. Old cycles avoid the collars. If we put the caps at different depths, then the attaching cylinder of the deeper cap meets the other cap with intersection number the mutual linking up to a fixed sign. The new orthogonal blocks can therefore be chosen to be
\[
 H_b=\begin{pmatrix}0&b\\-b&0\end{pmatrix},\qquad b=\pm2.
\]
The same $2r_v$ handles at $v$ attached to a six-ball fill the new boundary $L_v$ up to orientation. The only reduced homology of this filling is in degree three, and the absolute-to-relative map there has the indicated blocks up to sign. Integral duality and the boundary sequence give $H_3(L_v;\Z)=0$ and $H_2(L_v;\Z)=(\Z/2)^{2r_v}$. The link is simply connected, because disks avoid the attaching spheres in $S^5$, and the pieces $D^3\times S^2$ and their attaching boundaries are simply connected. This proves the claimed link homology.

We cone off each $L_v$ to form $X$, coning $K_v$ back to $v$ to recover $P$. Now $H_3(W)\to H_3(X)$ is a rational isomorphism. Let $R=HE$, where $E$ represents $H_3(P)\to H_3(X)$ and $H$ is the ambient pairing. The old pairings with marked cycles are unchanged. Each new pair of rows of $R$ is $u_{vI},u_{vJ}$ up to a common sign, as only the cap meets the product of the trace with the collar. Hence, in
\[
                E^{\mathsf T}HE=R^{\mathsf T}H^{-\mathsf T}R
\]
the block $H_b$ contributes $b^{-1}u_{vI}\wedge u_{vJ}$. We choose its sign to realize the prescribed term of $-C$, and conclude that the pullback is $-D-C=0$.

\subsection{Surgery in the complement}
The oriented rational homology manifold $X$ is simply connected with $H_2(X)=0$ by the handle construction and the link calculation. We extend the isotropic image of $H_3(P)$ to a Lagrangian $\Lambda$ of dimension $m=\binom n8+4\binom n7$, and represent a basis up to multiples by disjoint framed three-spheres off $P$.

Let $Y$ be $P$ together with the spheres already chosen. By duality, as in Proposition~\ref{prp:homdiag}, the map
\[
 H_3(X)\longrightarrow H_3(X,X\ssm Y)\simeq H^3(Y)
\]
records intersection with the image of $H_3(Y)$, and the next class therefore lifts to $H_3(X\ssm Y)$. This complement is a simply connected smooth manifold. Indeed, the punctured cones are collars, loops move into the interior of $W$, and bounding disks there can avoid the three-dimensional pieces by general position. The connected sums and handles were taken in smooth charts, and the collars extend their smooth structure. After clearing denominators, we can use Barden's lemma \cite[Lemma~4.1]{Bar65} to represent the resulting integral class by an embedded three-sphere, as its argument by the Hurewicz map and the Whitney trick applies in the open complement. The normal bundle is trivial, as $\pi_2(SO(3))=0$.

We now remove the open tubular neighbourhoods, leaving $B$. In degrees one through five, the only relative group is $H_3(X,B)=\Q^m$, and the map to it records intersection with the spheres. It is onto with kernel $\Lambda^\perp=\Lambda$, and hence $H_3(B)\simeq\Lambda$ and $H_1(B)=H_2(B)=0$. We glue in $D^4\times S^2$ on each boundary to form $S_n$. Now the only relative group in this range is $H_4(S_n,B)=\Q^m$, and its boundary gives parallel copies of the spheres, a basis of $H_3(B)$. This kills the middle homology, and by duality we obtain the rational homology of $S^6$. Simple connectivity follows by general position and van Kampen's theorem. Note that all cone germs are unchanged.

\subsection{Recovering the original tetrahedra}
Let us now see how to postpone triangulation until after surgery. Consider a compatible PL triangulation that induces a geometric subdivision of $P$ in its original simplex. By \cite[Theorem~1.1]{AdPak}, this subdivision and $P$ have a common stellar subdivision there. We perform the moves from the first to the common subdivision also in the ambient space. It then remains to reverse the moves from $P$ to the common subdivision, and to this end we adapt the argument of \cite{AdPa} to the isolated singularities.

At a reverse step, let $b$ be the vertex inserted in a face $F$, and let $a$ be a vertex of $F$. Contracting $ab$ to $a$ restores the preceding complex on the marked subspace. There, we have $\lk a\cap\lk b=\lk(ab)$, because in $\lk b=\partial F*\lk_{\rm old}F$ the faces missing $a$ that cannot join $a$ contain $F\ssm\{a\}$, and therefore cannot lie in $\lk a$. We enforce the same condition in the ambient triangulation. For any offending face $T\in(\lk a\cap\lk b)\ssm\lk(ab)$, at least one of $a*T,b*T$ lies outside the current marked subcomplex, and we stellarly subdivide that simplex. The new vertex misses the opposite endpoint, and no simplex containing $ab$ is changed, so that the number of offending faces strictly decreases.

The deleted vertex $b$ was inserted in the relative interior of a positive-dimensional face, and is never an original vertex of $P$. Hence $\lk b$ in the ambient space is a PL five-sphere. By Newman's theorem \cite[Theorem~1.26]{Hud69}, deleting $a$ from this link gives a PL ball $D'$ with boundary $\lk(ab)$. By the link condition, the contraction replaces $b*\lk b$ by $a*D'$ along precisely the same boundary $\lk b$. The boundary identification extends over the two PL balls by coning, and we conclude that the ambient PL type and all original vertices are preserved. Finally, we stellarly subdivide the remaining faces spanned by marked vertices but outside $P$, in decreasing dimension. This makes $P$ induced, and proves Theorem~\ref{surg:construction}.

\subsection{What remains modulo two}
The integral Euler class of six copies of the line bundle of the deleted product of $P_9$ has order two. Indeed, it reduces to the nonzero crossing class, and by transfer twice this class is zero, as the ordered pullback vanishes \cite{Sha57,Wu65,Mel09}. The sixth power of the covering class on the unordered configuration space of $S_n\ssm\{a\}$ therefore stays nonzero for every $a\notin P_n$, by restriction to $P_9$. The local group $H_3(S_n,S_n\ssm\{v\};\Ft)=\Ft^{2r_v}$ explains why Proposition~\ref{prp:homdiag} does not apply.

Globally, we have $b_3(S_n;\Ft)\ge\sum_v r_v$. To see this, we remove the open cones, leaving $N$, which is simply connected by van Kampen's theorem and satisfies $H_2(N;\Q)=0$ by the boundary homology. Over $\Ft$, universal coefficients give $b_2(N)\le b_3(N)$, because the two-primary torsion in integral $H_2$ contributes to both. It follows that
\[
 2\sum_v r_v=b_2(\partial N)\le b_3(N,\partial N)+b_2(N)
             \le 2b_3(N,\partial N)=2b_3(S_n).
\]

Finally, we work over the rational function field in the entries $\mathbf a$ of $\Theta,\ell$ over $\Ft$. Let $\JR$ be the radical of the fundamental cycle pairing on $\AR(S_n)$, see \cite{APP21}. The Parseval--Rayleigh identity holds for this cycle by Remark~\ref{rem:cycles}. If $\ell u\in \JR$ for $u\in\AR^3$, then we obtain
\[
  0=\Vol(\ell u^2)
    =\sum_{|\beta|=4} [\x^{2\beta}](\theta_1\cdots\theta_7\ell)\,
                         \Vol(u\,\x^\beta)^2.
\]
For every four-set $F$, selecting each vertex of $F$ twice yields a squarefree product of entries of the eight rows with coefficient $\Vol(u x_F)^2$. By Lemma~\ref{lem:squares}, all these coefficients vanish, and hence $u\in \JR$ by squarefree spanning. Duality gives bijectivity in the middle on $\AR/\JR$. Writing $\JR^4$ for the degree four part, we obtain
\[
                \AR^4=\ell\AR^3+\JR^4,\qquad
                \dim \JR^4\ge\binom{n-5}{4}.
\]
In other words, the entire cokernel detected on $P_n$ disappears on the Gorenstein quotient.

\subsection{Which links can support a kernel?}\label{rp:support}
Let $S$ be a rational homology $(d-1)$-sphere. We work over $K=\Q(\mathbf a,\mathbf t)$ for generic parameters $\Theta=(a_{iv})$ and an independent form $\ell=\sum t_vx_v$, and let $\AR=K[S]/(\Theta)$ and $\Phi=(\Theta,\ell)$. We call a nonempty face \emph{exceptional} if its link fails to be an $\Ft$-homology sphere, testing all links as usual, and define
\[
 D_r=\{\tau\in S:\text{every nonempty }\sigma\subseteq\tau
                       \text{ with }|\sigma|\le r\text{ is exceptional}\}.
\]

\begin{prp}\label{rp:restriction}
For $0\le 2j<d$ and $r=d-2j$, the degree pairing and restriction give
\[
  \ker(\ell:\AR^j\to\AR^{j+1})^*
       \ \simeq\ (K[S]/(\Phi))^{d-j}
       \ \xrightarrow{\ \sim\ }\ (K[D_r]/(\Phi))^{d-j}.
\]
\end{prp}
\begin{proof}
Consider first an $\Ft$-homology sphere of socle degree $e\ge2j$. For generic parameters, we claim that
\[
                       u\in\AR^j,\quad u^2=0\quad\Longrightarrow\quad u=0
\]
over both $\Ft$ and $\Q$ with the parameter variables adjoined, see also \cite{PP20,APP21}. In characteristic two, we start at $e=2j$ with Theorem~\ref{thm:anisotropy} (the case $j=0$ is clear). For $e>2j$, we restrict to all vertex links and use induction on $e$. By Lemma~\ref{lem:link}, we then have $x_vu=0$ for every $v$, and therefore $u=0$. To lift this to $\Q$, we form the reduction over the discrete valuation ring $\Z[\mathbf a]_{(2)}$. Each degree is free, because its two fibres have the same dimension, the corresponding $h$-number \cite[Chapter~II]{Sta96}. Here, we use that the sphere condition lifts to $\Q$ by universal coefficients. A nonzero solution over the fraction field could then be scaled to have nonzero reduction, a contradiction. Finally, adjoining unused indeterminates preserves the assertion, as one can see by taking leading coefficients after clearing denominators.

The first isomorphism follows by duality. If $\ell u=0$, then differentiating with respect to $t_v$ we obtain
$x_vu^2=-\ell u\,\partial_{t_v}u=0$ for every $v$, and as $2j<d$ we conclude that $u^2=0$. For every nonexceptional $\sigma$ with $1\le|\sigma|\le r$, the preceding argument on its link gives $r_\sigma u=0$, and hence $x_\sigma u=0$. But these $x_\sigma$ generate the kernel of restriction to $D_r$. It follows that every functional on $(K[S]/(\Phi))^{d-j}$, being of the form $\Vol(u\,{-})$, factors through the target. Restriction is therefore injective as well as surjective.
\end{proof}

For $d=2k+1$ and $j=k$, we have $D_1=S[V]$ for the exceptional vertices $V$. We may enlarge $V$, as restriction factors through any intermediate subcomplex. If $|V|\le2k+2$, then the rows of $\Phi$ span all the variables on $V$, and the middle map is bijective by duality. With $2k+3$ vertices, the rows leave one variable, of which each $x_v$ is a nonzero multiple. The corank is then one if $S[V]$ contains the full $k$-skeleton, and zero otherwise.

\begin{prp}\label{rp:corank}
Let $d=7$, and assume that $S$ contains the complete three-skeleton on $n\ge9$ marked vertices $V$ including all exceptional vertices, as in Theorem~\ref{surg:construction}. Then we have
\[
 \dim_K\ker(\ell:\AR^3\to\AR^4)=\binom{n-5}{4},\qquad
 \dim_K F=\binom{n-4}{4},\qquad F=\{u\in\AR^3:u^2=0\}.
\]
In fact, $F$ is a vector space, $F\cdot F=0$, and $F$ consists of the classes whose restrictions to all vertex links are isotropic.
\end{prp}
\begin{proof}
Let $E=\ker(\Theta|_V)$, and extend its vectors by zero. Through degree four, the reduction of $S[V]$ is the polynomial ring on $E$, as no nonface relation enters. Proposition~\ref{rp:restriction} identifies the dual of the kernel with the quartics on $E\cap\ker\ell$, which gives the first count.

For $b\in E$, we define $f_b\in\AR^3$ by $\Vol(f_bg)=g(b)$ for $g\in\AR^4$. For independent $b,c$, the vectors
\[
               b\,f_c(b)=\bigl(\Vol(x_v f_b f_c)\bigr)_v=c\,f_b(c)
\]
must vanish. This extends to all pairs by polynomiality, as $\dim E=n-7\ge2$, and we conclude by duality that $f_bf_c=0$. Conversely, a class with square zero restricts to zero on every unmarked star, as above. Its functional therefore factors through the quartics on $E$, whose dual is spanned by evaluations because $K$ is infinite. This proves the second count. Finally, $u^2=0$ is equivalent to $\Vol(x_vu^2)=0$ for all $v$, and the last assertion follows from Lemma~\ref{lem:link}.
\end{proof}

For $n=9$, the kernel is a line in a five-dimensional space of mutually orthogonal cubics. Its generator $f_b$ for $0\ne b\in E\cap\ker\ell$ is detected at every marked vertex, as by genericity we have $\Vol(x_v^4f_b)=b_v^4\ne0$ there.

\subsection{Three hyperbolic planes from a double cover}\label{rp:space}
Torsion in the space itself can change the pairing even if every nonempty face has a PL sphere as link. We follow \cite{RPv1}. Let $\varDelta$ triangulate $\R P^3$ on $n$ vertices. For $\operatorname{char}\fld\ne2$, this is a $\fld$-homology sphere \cite[Example~2.42]{Hat02}. Let $K=\fld(\mathbf a)$ for four generic parameters, $\AR=K[\varDelta]/(\Theta)$ and $q(u,v)=\Vol(uv)$ on $\AR^2$.

\begin{thm}\label{rp:witt}
The Witt index of $q$ is at least three, and exactly three for $\fld=\Q$. Hence, in every characteristic other than two, there is a three-dimensional space of quadratics with pairwise zero products, contradicting generic anisotropy for homology spheres over the given field \cite[Conjecture~1.2]{Fan24}.
\end{thm}
\begin{proof}
\emph{Facet evaluations.} We use the diagonal form from Theorem~\ref{thm:facet-form} at $b=e_4$. For each facet $F$, let $p_F$ be the point supported on $F$ such that $\Theta p_F=e_4$. Its four coordinates on $F$ are nonzero. Let $\BR=K[\varDelta]/(\theta_1,\theta_2,\theta_3)$, and let $E_j\subset V=K^{\{\text{facets}\}}$ be the evaluations of $\BR^j$ at the $p_F$. Evaluation along the lines $tp_F$ embeds $\BR$ in $\prod_F K[t]$. Indeed, both are free over $K[\theta_4]$ of rank $h_\varDelta(1)=\dim V$ by regularity \cite[Chapter~II]{Sta96}, with $\theta_4$ acting by $t$ on the right, and the facet monomials have independent images. It follows that $E_4=V$ and $E_j/E_{j-1}=\AR^j$ for $j>0$. We give $V$ the diagonal form $D$ with weights
\[
 w_F=\Vol(x_F)/x_F(p_F),\qquad
 \sum_F w_F G(p_F)=\Vol(\theta_4^{4-j}G)\quad(G\in \BR^j,\ j\le4).
\]
The formula holds on the facet basis in degree four, and follows by multiplication by $\theta_4$ below. Hence $E_2\subseteq E_1^\perp$, and equality follows from $\dim E_1=n-3$, $\dim E_2=n-3+h_2$ and $\dim V=2(n-3)+h_2$. We conclude that $q$ is the form on $E_1^\perp/E_1$.

\emph{The other isotropic subspace.} We lift the parameters to the double cover $S^3\to\R P^3$ by $x_v\mapsto x_{v^+}+x_{v^-}$. The facet matrices are unchanged, so that the parameters remain regular and the same evaluation argument applies to both lifts of each facet. We choose one lift per facet to evaluate anti-invariant forms in $V$. The $n$ differences $x_{v^+}-x_{v^-}$ then give a space $W$ of dimension $n$. Indeed, vanishing on the chosen lifts implies vanishing on both, and hence membership in the span of the first three lifted parameters, which are invariant.

Products of two anti-invariant forms descend, because every monomial orbit sum of positive degree is pulled back from the base, and the weighted sum vanishes in degrees below four. It follows that $W$ is totally isotropic, and orthogonal to the evaluations of anti-invariant quadratics. Splitting hyperbolic planes $\mathbb H$ along $E_1$ and along $W$, and cancelling \cite[Chapter~I, \S4]{Lam05}, we obtain
\[
 q\simeq\mathbb H^{\perp 3}\perp(W^\perp/W),\qquad
                     \dim(W^\perp/W)=h_2-6 .
\]

\emph{Reduction modulo two.} Let $\fld=\Q$ and $\FR=\Z[\mathbf a]_{(2)}$, with residue field $\kappa=\Ft(\mathbf a)$. Over $\kappa$, the reduction of $\varDelta$ modulo the socle below degree four is Gorenstein with middle dimension $h_2-\binom42=h_2-6$ by Schenzel \cite{Sch81}, since $\widetilde b_0=0$ and $b_1=1$. Its middle pairing is anisotropic \cite{APP21}: The Parseval--Rayleigh identity holds for the fundamental cycle by Remark~\ref{rem:cycles}, and by Lemma~\ref{lem:squares} a zero square forces all pairings with quadratic monomials to vanish, as in the proof of Theorem~\ref{thm:anisotropy}.

Consider now quadratic monomials $m_i$ that form a basis of this middle quotient. We lift each to one sheet over its support, and evaluate the difference of the two lifts to obtain $z_i\in W^\perp$. The coordinates on $F$ of $p_F$ and the weights $w_F$ are units of $\FR$ by the minor formulas, and $z_i(F)$ therefore reduces to $m_i(\bar p_F)$. The weighted sum on quartics still kills the parameter ideal after reduction, and has the normalized values on facets. Hence we have
\[
                   \overline{D(z_i,z_j)}=\Vol_\kappa(m_i m_j).
\]
We can scale any nonzero coefficient vector over $K$ to be integral with a unit entry, and by anisotropy modulo two we then have $D(\sum c_i z_i,\sum c_i z_i)\ne0$. We conclude that the $h_2-6$ classes of the $z_i$ are independent modulo $W$ and span $W^\perp/W$, and that its form is anisotropic.
\end{proof}

\section{The signs in linking and transfer}\label{app:signs}

\emph{Linking.} For $K=(k_1,\ldots,k_q)$ and $n=d-1$, the sign in Proposition~\ref{prp:several} is $(-1)^{S(K)}$, where
\[
 S(K)=(q-1)(d-1)+
     \sum_{\substack{i<j\\ j-i\ \mathrm{even}}}k_i k_j .
\]
For $q=2$, the wedge of the dual forms gives the determinant in the original order.
To match Theorem~\ref{thm:mixedlink}, let
$I(A,B)=(-1)^{na-\binom{a+1}{2}}c_2(B\times A)$, $a=\dim A$.
The increment $n-a$ from $a-1$ to $a$ cancels the product boundary sign.
For $a=k_1-1$, the combined exponent is $n(k_1-1)+k_1k_2\equiv n\pmod 2$, as claimed.

In the induction of Section~\ref{ssc:several}, we subtract one from $k_1$, and discard it if it becomes zero.
We write $K'=(b_1,\ldots,b_r)$ for the resulting degrees on the link and
$\ell=d-2$ for its dimension. Only the first dual form contributes when we insert $a_i$, and moving $a_i$ past
the $d-k_1$ columns of the first factor costs $(-1)^{d-k_1}$.
When $k_1=1$, inserting $[\varSigma]$ in the first slot preserves the normalization.

For the $r$ remaining cones, the sign of
$c^L([L]^{r-1}\times w)$ has exponent $\binom r2\ell+(r-1)(\ell+1)$, from
$\kappa$ and the boundary of the last cone. In~\eqref{eq:cones}, before
normalization, the exponent is $r+1+\sum_j(r-j)(\ell-b_j)$ by
$\partial P=R+(-1)^rP\partial$ on a filling in the first slot. As
$\sum_j b_j=\ell+1$, the three exponents add up modulo two to
\[
 d-k_1+r-1+\sum_{j=1}^r(j-1)b_j
     \equiv S(K)-S(K')\pmod 2 .
\]
This proves the formula by induction.

\emph{Transfer.} In Theorem~\ref{thm:p-fold}, let $p=2h+1$ be odd, $G=\Z/p$ and $n=pk-1$. We orient $W=\R^p/\R\mathbf1$ by the images of the first $p-1$ coordinate vectors. With $e=e(W)$ and $\beta y=e$, we have
\[
 \Vol(u^p)=(-1)^{h\binom{k-1}{2}}
      \big\langle e^{pk-2}\smile y, Z^{(p)}(u)\big\rangle .
\]

To see this, we give $S=S(W^{\oplus n})$ the boundary orientation and $S/G$ the quotient orientation. Let $\zeta_+\in H^m(S/G;\Z)$ evaluate to one on $[S/G]$, where $m=(p-1)n-1$. In the sphere bundle of Theorem~\ref{thm:p-fold}, each fibre maps to $S/G$ by the covering. It follows that $\zeta_+$ evaluates to $p$ on the fibre, and that its coboundary is $+p$ times the Thom class. As in the proof, the class on $BG$ restricting to $\zeta_+$ modulo $p$ has Bockstein $e^n$, and it therefore equals $e^{n-1}\smile y$. Hence we have
\[
 \big\langle e^{n-1}\smile y,[S/G]\big\rangle=1 .
\]

In a regular ball about $w$, a small transverse disc in the slice $[\varSigma]^{p-1}\times w$ pairs to one with $c$, and its oriented boundary therefore pairs to one with $g$. The slice orders the normal coordinates by factor first. Ordering them by tangent coordinate first, as in $W^{\oplus n}$, gives
$(-1)^{\binom{p-1}{2}\binom n2}=(-1)^{h\binom n2}$.
This is the sign in~\eqref{eq:transfer-y}, as the chain transfer of $[S/G]$ is $[S]$ \cite[Sections~3.G and~4.D]{Hat02}.

The $h^2$ pairs with $j-i$ even give the linking sign $(-1)^{hk}$. The formula now follows from $n=k-1+2hk$, which gives
$h(\binom n2+k)\equiv h\binom{k-1}{2}\pmod 2$.

% Applications (December 25, 2026)
\section{Applications}\label{app:applications}
% Retain the numbering of the results within each of the nine subsections.
\counterwithin{thm}{subsection}
\renewcommand{\theHthm}{\theHsubsection.\arabic{thm}}
\setcounter{secnumdepth}{2}

\subsection{One more linear form}\label{sec:one-more}

Consider a planar graph on $n\ge3$ vertices. It has at most $3n-6$ edges, and in one proof of this fact the number $3n-6$ arises as the rank of the rigidity matrix of the complete graph in three-space. But why should a graph that is drawn in the plane have independent rows in a matrix that comes from three-space?

To see why, we complete the drawing to a triangulation of the two-sphere, allowing new vertices, and divide its face ring by three generic linear forms. Multiplication by a fourth form then takes degree one onto degree two, and this surjection passes to the graph, where it says precisely that there is no nonzero stress on a generic realization in three-space. We shall see that this argument works in every even dimension, and that by keeping track of the failure of surjectivity we obtain a version for manifolds.

But what if the edges are allowed to cross? Then there is no triangulation to complete, but we can still take a stress on the graph and square it. In characteristic two, Theorem~\ref{thm:van-kampen} expresses this square as a weighted count of the pairs of disjoint edges that cross an odd number of times, and for generic positions a nonzero stress has a nonzero square by Theorem~\ref{thm:anisotropy}. It follows that there is again no stress if any two disjoint edges cross an even number of times. On other surfaces, the square also sees the intersection form, and we have to ask how many stresses this form can account for. This argument, too, works in every even dimension, and it applies to maps that are far from being embeddings, which is exactly what we need in order to count crossings.

The goal of this appendix is to collect and extend the combinatorial applications of \cite{Adi18}. Some of them are well known by now, and we include them so that everything can be found in one place. We state each result under the algebraic property that its proof uses, that is, a Lefschetz property or the anisotropy of the middle degree, and discuss afterwards where this property is known. A single middle map suffices for the embedding bounds, and for the vertex bounds we use multiplication on the links. It is only when we count two homology groups at once in Theorem~\ref{mixed} that we need higher powers of a linear form.

What is new here? For a fixed number of vertices, Theorem~\ref{ratio} gives a sharp bound on $f_k/f_{k-1}$ when there are no nonzero stresses and shows that equality forces every $k$-set to be a face. But how large can the space of stresses be? If a map into a manifold has vanishing mod two crossing class, Theorem~\ref{rank} bounds the dimension of this space in terms of the rank of the intersection form restricted to the image of middle homology. We obtain K\"uhnel's inequality for almost embeddings and prove a conjecture of Pat\'ak and Tancer \cite[Conjecture~18]{PT19} on bilinear forms on the cycle space of a complete skeleton (Theorem~\ref{form}). Finally, for maps in general position into manifolds of every even dimension, Theorem~\ref{crossing} gives a lower bound on the number of pairs of disjoint faces that cross an odd number of times.

Let us state the bound behind our planar graph example. Consider a $k$-complex $X$ on $n\ge2k+2$ vertices that has a map to $\R^{2k}$ in general position under which any two disjoint $k$-faces cross an even number of times, as is the case for every $k$-complex embedded in $\R^{2k}$. Then we have
\[
  \frac{f_k(X)}{f_{k-1}(X)}
      \le \frac{\binom n{k+1}-\binom{n-k-2}{k+1}}{\binom nk},
\]
where the right hand side is the ratio for the $k$-skeleton of the boundary of the cyclic $(2k+1)$-polytope. The proof amounts to choosing independent equilibrium equations on the full simplex and averaging over all permutations of the vertices, see Sections~\ref{sec:emb} and~\ref{sec:cross}. If $f:X\to M$ satisfies the same parity condition in a closed $2k$-manifold $M$, the bound on $f_k(X)$ increases by at most
\[
  \binom{2k+1}k r(f)\le \binom{2k+1}k b_k(M;\F_2),
\]
where $r(f)$ is the rank of the intersection form on $f_*H_k(X;\F_2)$. For complete skeleta this gives the inequality that K\"uhnel conjectured for embeddings.

Consider now an arbitrary map $X\to\R^{2k}$ in general position, and let $C$ denote the number of pairs of disjoint $k$-faces that cross an odd number of times. Then we have the inequality
\[
  C\ \ge\ \frac{f_k(X)^{k+2}}{(k+3)^{k+2}\,f_{k-1}(X)^{k+1}}
\]
provided $f_k(X)\ge(k+3)f_{k-1}(X)$. For graphs, this is the independent odd crossing version of the celebrated crossing inequality of Ajtai, Chv\'atal, Newborn and Szemer\'edi \cite{ACNS} and Leighton \cite{Lei}, see \cite{Scha}.

\subsubsection{Conventions}
We set up some of the basic notions. All complexes are finite, and a complex of dimension $d-1$ has \Defn{rank} $d$. We use $n$ for its number of vertices and $f_i$ for its number of $i$-faces, where $f_{-1}=1$, and set $\binom ab=0$ for $a<b$ and $b\ge0$. We fix a field $\kk$, which we extend by independent parameters whenever necessary. All homology is considered over $\kk$, and $b_i=\dim_\kk\Hh_i$ denotes a reduced Betti number. We will simply write spheres, balls and manifolds to mean homology spheres, balls and manifolds over this field. Manifolds of positive dimension are connected unless otherwise stated, and closed manifolds are those without boundary.

Let $\FR(X)=\kk[x_v:v\in V(X)]/\IR_X$ denote the face ring of $X$, where $\IR_X$ is generated by the squarefree monomials on nonfaces. Given $d$ generic linear forms $\Theta=(\theta_1,\ldots,\theta_d)$ and one more form $\ell$, we consider the quotients
\[
 \AR(X)=\FR(X)/(\Theta),\qquad \PR(X)=\FR(X)/(\Theta,\ell).
\]
On a subcomplex, we retain the ambient forms and set the other variables to zero, so that in particular we may use more forms than the rank. Note that every restriction to a subcomplex is surjective on these quotients. For a face $\sigma$, let $\st_X\sigma$ denote its closed star. Eliminating the variables of $\sigma$, we obtain an isomorphism
\begin{equation}\label{cone}
 \AR(\st_X\sigma)\simeq \AR(\lk_X\sigma),
\end{equation}
where the remaining $d-|\sigma|$ parameter rows are projected along the columns of $\sigma$. These rows and the image of $\ell$ are again generic on the link. Indeed, after fixing the independent columns on $\sigma$, we can vary the remaining columns freely. Moreover, finitely many such generic requirements can be imposed simultaneously.

\subsubsection{Lefschetz properties and anisotropy}
For a closed orientable manifold $M$ of rank $d\ge2$, we consider the quotient
\[
 \BR(M)=\AR(M)\big/\bigoplus_{i<d}(\soc \AR(M))^i,\qquad
 \soc \AR=\{u:x_vu=0\text{ for every }v\}.
\]
Novik and Swartz \cite[Theorems~1.3 and~1.4]{NS} proved that $\BR(M)$ is a Poincar\'e duality algebra of formal dimension $d$. For a proof using the partition complex, see Adiprasito \cite[Proposition~3.8 and Corollary~3.10]{Adi18} and the detailed treatment by Adiprasito and Yashfe \cite[Theorem~38 and Proposition~43]{AY21}. On a sphere we simply have $\BR=\AR$.

Given a Poincar\'e duality algebra $\DR$ of formal dimension $s$, we shall use the following properties:
\begin{align*}
 \text{\Defn{weak Lefschetz} (WLP)}\qquad&
   \ell:\DR^i\longrightarrow \DR^{i+1}\text{ is injective for }2i<s,\\
 \text{\Defn{hard Lefschetz} (HL)}\qquad&
   \ell^{s-2i}:\DR^i\longrightarrow \DR^{s-i}\text{ is bijective for }2i\le s,\\
 \text{\Defn{anisotropy}}\qquad&
   u^2\ne0\text{ for every nonzero }u\in \DR^{s/2},\text{ where $s$ is even.}
\end{align*}
We say that a sphere has one of these properties if its algebra $\AR$ does. The choices are generic, and for anisotropy we take the entries of the parameters to be algebraically independent over the prime field, and $\kk$ to be the field that they generate.

By duality, WLP implies surjectivity for $2i+1\ge s$, so that in odd formal dimension the middle map is an isomorphism. Moreover, HL implies WLP by factoring the power of $\ell$. On closed orientable manifolds, the Hilbert functions are determined by Schenzel's formula and the socle theorem \cite{Sch81,NS}, and therefore WLP and HL hold for generic choices as soon as they hold for one.

In the results below, these properties appear as assumptions. But first, let us ask which manifolds have them.

\subsection{Hard Lefschetz for manifolds and cycles}\label{sec:hl}

How do we pass from biased pairings to hard Lefschetz? We can perturb the linear form \cite[Lemma~6.1 and Theorem~6.6]{Adi18} or use the suspension trick \cite[Lemmas~7.6 and~9.3]{Adi18}. For cycles, see also \cite[Sections~4.2 and~4.3]{APP21}. Here we use the two Lagrangians of Section~\ref{sec:lagrange}. For $r>0$, varying one coefficient of $\ell$ brings us from $\ell^r$ to $r\ell^{r-1}$ on a vertex link. What do we vary when $r=0$? For a manifold with boundary we shall vary the last parameter, and the links that appear will be those in the boundary.

\subsubsection{Compact support and relative cycles}
Let $X$ have rank $d$, let $Y\subseteq X$ be a subcomplex and let $\mu=\sum_F\mu_F F$ be a simplicial $(d-1)$-cycle relative to $Y$. We use augmented chains and take the representative supported outside $Y$. Let $\FR(X,Y)$ be the ideal of $\FR(X)$ spanned by the monomials whose support is not in $Y$, and put
\[
  \AR(X,Y)=\FR(X,Y)/\Theta\FR(X,Y).
\]
For $Y$ void we recover $\AR(X)$. For $(M,\partial M)$ we think of the elements of $\FR(M,\partial M)$ as functions with compact support in the interior.

By the facet formula of Section~\ref{ssc:monotonicity}, we have a functional $\Vol_\mu$ on $\AR^d(X,Y)$ given by $\Vol_\mu(x_F)=\mu_F/[F]$ for $F\notin Y$. Indeed, a relative monomial vanishes on the ridges of $\partial\mu$. Divide the two factors of
\[
 \AR^i(X,Y)\times\AR^{d-i}(X)\longrightarrow\kk,\qquad
                  (u,w)\longmapsto\Vol_\mu(uw)
\]
by their respective radicals, and denote the resulting dual spaces by $\BR_\mu^i(X,Y)$ and $\BR_\mu^{d-i}(X)$. Inclusion of the ideal induces a map from the relative to the absolute quotient, since a class pairing trivially with every absolute class pairs trivially with every relative one. Thus for $r=d-2i\ge0$ the map
\[
 \ell^r:\BR_\mu^i(X,Y)\longrightarrow\BR_\mu^{d-i}(X)
 \quad\text{is represented by}\quad
 B_t(u,w)=\Vol_\mu(\ell^r u w),\qquad \ell=\sum_v t_vx_v,
\]
a symmetric form on the relative space. For $r=0$ we are asking whether the map induced by inclusion is an isomorphism.

The zero cycle gives zero spaces. Otherwise we may restrict $X$ and $Y$ to the support of $\mu$, since both restrictions are surjective on the reductions and the pairing factors through them. For $Y$ void both quotients give the Gorensteinification of \cite[Section~2]{APP21}. What about a relative cycle? Cap off $\mu$ with a new vertex $p$, extending $\Theta$ by a generic column. In the Gorensteinification $A$ of the absolute cycle
\[
             \widehat\mu=\mu-p*\partial\mu
             \qquad\text{on } X\cup(p*Y),
\]
let $I$ be the ideal generated by the $x_\sigma$ for $\sigma\in X\setm Y$. Then $\BR_\mu(X,Y)\simeq I$ and $\BR_\mu(X)\simeq A/\operatorname{ann} I$, in the notation of \cite[Section~4.1]{APP21}. Indeed, $x_pI=0$ and the new facets contribute nothing to the pairing with $I$. Thus testing against the old variables suffices, and by duality the orthogonal complement of $I$ is its annihilator.

For the fundamental cycle of a connected orientable manifold we omit the subscript $\mu$. For closed $M$ we recover $\BR(M)$ of Section~\ref{sec:one-more}. For $M$ with boundary the module duality, see \cite[Corollary~1.4]{MNY}, \cite[Proposition~3.12, \href{https://webusers.imj-prg.fr/\string~karim.adiprasito/bpa.pdf\#page=24}{homepage version}]{Adi18} or \cite[Theorem~44]{AY21}. Indeed, their pairing is multiplication followed by a nonzero functional on the one-dimensional relative top degree, hence a multiple of $\Vol$. On a sphere or ball we need not divide at all.

\begin{thm}[Hard Lefschetz for manifolds]\label{hlm}
Consider a compact connected mod two homology manifold $M$ of rank $d\ge2$, with or without boundary, and an infinite field $\kk$ of characteristic zero or two over which $M$ is orientable. Then, for generic $\Theta$ and $\ell$ and for all $2i\le d$, we have an isomorphism
\[
     \ell^{d-2i}:\BR^i(M,\partial M)\longrightarrow \BR^{d-i}(M).
\]
\end{thm}

If $M$ is closed, this is simply HL for $\BR(M)$. In characteristic two the theorem applies to every triangulation of a compact topological manifold. Factoring the map, we see that $\BR^i(M,\partial M)\to\BR^i(M)$ is injective for $2i\le d$, which for balls is the biased pairing property at the boundary \cite[Section~7.1]{FAQ}. For $2i<d$, multiplication by $\ell$ is injective on $\BR^i(M,\partial M)$ and maps $\BR^{d-i-1}(M)$ onto $\BR^{d-i}(M)$.

\begin{thm}[Hard Lefschetz for relative cycles]\label{hlcycles}
Let $\kk$ be an infinite field of characteristic two and let $\mu$ be a simplicial $(d-1)$-cycle of $(X,Y)$ over $\kk$, with $X$ of rank $d$. For generic $\Theta$ and $\ell$ and all $2i\le d$, we have an isomorphism
\[
     \ell^{d-2i}:\BR_\mu^i(X,Y)\longrightarrow \BR_\mu^{d-i}(X).
\]
Over the rational function field in the independent coefficients of $\Theta$ and $\ell$, we have $\Vol_\mu(\ell^{d-2i}u^2)\ne0$ for every nonzero $u\in\BR_\mu^i(X,Y)$.
\end{thm}

For $Y$ void this recovers Theorem~I of \cite{APP21}. Taking $\mu$ to be the relative fundamental cycle gives Theorem~\ref{hlm} in characteristic two.

\subsubsection{The crossing form}
Let us first see what becomes of Proposition~\ref{prp:lagrange} when the graph varies nonlinearly. Let $U\subseteq W$ be fixed and let $Q_t:W\to W^*$ be symmetric, with entries rational in independent variables $t$. In $W\oplus W^*$ with the symplectic form
\[
 \omega((x,\xi),(y,\eta))=\eta(x)-\xi(y)
\]
the two Lagrangians are $U\oplus U^\circ$ and $\operatorname{graph}(Q_t)$, where $U^\circ$ is the annihilator of $U$. Their intersection consists of the $(x,Q_tx)$ with $x$ in the radical of $Q_t|_U$.

Take such an $x=x(t)$, put $t'=t+sh$ and write $x'=x(t')$. Both graph points lie in the first Lagrangian. Hence
\[
  0=\omega\big((x,Q_t x),(x',Q_{t'}x')\big)
    =(Q_{t'}-Q_t)(x,x').
\]
Taking the coefficient of $s$, we obtain $\dot Q_h(x,x)=0$, where $\dot Q_h=[s]Q_{t+sh}$.

In characteristic two we can even let the first Lagrangian move. Suppose only that $Q_t(x,x)=0$ and take for $U$ the line spanned by $x(t)\ne0$. Writing $\xi=Q_t x$ and $\xi'=Q_{t'}x'$, we have $\xi(x)=\xi'(x')=0$. Hence
\[
   \omega\big((x,\xi),(x',\xi')\big)
       =(\xi'-\xi)(x-x')\equiv0\pmod{s^2}.
\]
Thus the crossing form still vanishes on $x$.

\emph{The link spaces.}
Working on the support of $\mu$, write $(L_v,D_v)=(\lk_X v,\lk_Y v)$, with $D_v$ void if $v\notin Y$. Let $\mu_v$ be the link cycle, placing $v$ first in each incident facet. Restriction to the star followed by \eqref{cone} gives maps $r_v$ on both the absolute and the relative reductions. As in Lemma~\ref{lem:link}, expansion along the column of $v$ gives, for some $c_v\ne0$,
\begin{equation}\label{volstar}
   \Vol_\mu(x_vuw)=c_v\Vol_{\mu_v}(r_vu\cdot r_vw)
   \qquad (u\text{ relative},\ w\text{ absolute},\ \deg u+\deg w=d-1).
\end{equation}
Indeed, multiplication by $x_v$ takes a relative polynomial $g$ on the star to a relative polynomial on $X$, independently of the lift, since $x_v$ kills the kernel of restriction to the star. This descends to the reductions and gives $\Vol_\mu(x_vg w)=c_v\Vol_{\mu_v}(g\,r_vw)$ for any relative link class $g$. It suffices to check this on facet monomials, by Lemma~\ref{lem:sqfree} applied on the link. Its proof works unchanged for relative monomials, since enlarging their support keeps them relative.

In degrees below $d$ the radical on either side is precisely the common kernel of the restrictions to the corresponding link quotients. On the relative side, test against all $x_vw$ and use surjectivity of absolute restriction. On the absolute side, test against all $x_vg$ as above, since every squarefree relative monomial of positive degree has this form for some $v$. In particular, for $r=d-2i>0$ we have an injection
\[
 R:\BR_\mu^i(X,Y)\longrightarrow W=\bigoplus_v\BR_{\mu_v}^i(L_v,D_v),
 \qquad Ru=(r_vu)_v .
\]
Take $U=\im R$ and $\ell_v=r_v\ell$. The form on $W$ whose graph we need is
\[
 Q_t(z,z')=\sum_v t_v c_v\,\Vol_{\mu_v}(\ell_v^{r-1}z_v z'_v).
\]
Indeed, $Q_t(Ru,Rw)=B_t(u,w)$ by \eqref{volstar}. Thus the desired isomorphism is equivalent to transversality. As the $\ell_v$ also move, it is easiest to compute the crossing form after pulling back by $R$. Varying $t_v$ alone, we find
\begin{equation}\label{eq:hl-crossing}
 \dot Q_{e_v}(Ru,Ru)
   =[s]\Vol_\mu\big((\ell+s x_v)^r u^2\big)
   =r c_v\Vol_{\mu_v}\big(\ell_v^{r-1}(r_vu)^2\big).
\end{equation}
Here we hold $u$ fixed in taking the coefficient. The expression vanishes at every vertex if $u$ is in the kernel of $B_t$, and in characteristic two as soon as $B_t(u,u)=0$.

\begin{proof}[Proof of Theorem~\ref{hlcycles}]
We work with independent coefficients $\mathbf a,t$ of $\Theta,\ell$ and prove the stronger assertion about squares by induction on $d$. Rank zero is immediate. The induced parameters and linear form on each link are again independent by \eqref{cone}. Adjoining further indeterminates preserves anisotropy, as we see by clearing denominators and taking leading coefficients.

\emph{The middle square.}
Let $d=2i$. For a mod two cycle we can read off the pairings with all monomials as in Theorem~\ref{thm:anisotropy}. For arbitrary weights, we must account for the Frobenius on the coefficients in Remark~\ref{rem:cycles}. We may first extend the constant field to its perfect closure, leaving $\mathbf a,t$ indeterminate. Put $\nu_F=\sqrt{\mu_F}$. Then $\nu$ is again a relative cycle and for $u\in\AR^i(X,Y)$ we have
\[
 \Vol_\mu(u^2)=
 \sum_{B:[d]\to V(X)}\!
       \bigg(\prod_{j=1}^d a_{j,B(j)}\bigg)
       \Vol_\nu(u\,\x^{\beta(B)})^2 ,
 \qquad 2\beta(B)_v=|B^{-1}(v)|,
\]
where the sum is over maps with all fibres even. Indeed, apply Remark~\ref{rem:cycles} to $\nu$ after capping if necessary, and expand as in Theorem~\ref{thm:anisotropy}. Every term involving $p$ vanishes since $x_pu=0$ on the capped complex.

Let $N_\mu,N_\nu$ be the left radicals in $\AR^i(X,Y)$. The products of entries in the sum are distinct and squarefree, and every degree $i$ monomial occurs as $\x^{\beta(B)}$. Thus by Lemma~\ref{lem:squares}, $\Vol_\mu(u^2)=0$ implies $u\in N_\nu$. In particular $N_\mu\subseteq N_\nu$. But Frobenius on the constants, extended to fix $\mathbf a,t$, carries $N_\nu$ onto $N_\mu$. They have the same dimension and hence coincide.

\emph{Positive powers.}
If $r$ is odd and $B_t(u,u)=0$, then \eqref{eq:hl-crossing} and induction give $r_vu=0$ on every link. Thus $Ru=0$ and $u=0$.

If $r=2s>0$, the factor $r$ in \eqref{eq:hl-crossing} vanishes. We can now use the middle square on $X$ itself, since
\[
              B_t(u,u)=\Vol_\mu\big((\ell^s u)^2\big).
\]
By the middle case, a zero forces $\ell^s u=0$ in the relative quotient. Restricting to the links gives $\ell_v^s r_vu=0$. Since $s\le r-1$, multiplying by $\ell_v^{r-1-s}$ and passing to the absolute link quotient gives $r_vu=0$ by the link isomorphism. Again $Ru=0$, finishing the induction.

Thus $B_t$ is nonsingular. In other words, on monomial representatives its rank equals the rank of the pairing of $\AR^i(X,Y)$ with $\AR^{d-i}(X)$. Since the entries are rational functions, both matrices retain these ranks on a common nonempty open set, simultaneously for all $i$.
\end{proof}

\begin{proof}[Proof of Theorem~\ref{hlm} in characteristic zero]
Write $\mu$ for the fundamental cycle of $(M,\partial M)$. We work over $\Q(\mathbf a,t)$ and specialize by the same rank argument. We first lift the assertion about squares for mod two homology spheres and balls. For these, both the absolute and the relative reductions over $\Z[\mathbf a,t]_{(2)}$ are free in each degree. Indeed, the homology conditions lift to $\Q$ by universal coefficients, and the dimensions in the two fibres agree by Cohen--Macaulayness and the $h$-vector formula \cite[Chapter~II]{Sta96}. The oriented degree map reduces to the mod two degree map, as is clear on facet monomials. A nonzero isotropic vector could therefore be scaled to have nonzero reduction, contradicting Theorem~\ref{hlcycles}.

For a general $M$, torsion can change the dimensions. We only need the lifting on links, however, and these are spheres or balls. Indeed, if $r>0$ and $u$ belongs to the kernel, then \eqref{eq:hl-crossing} gives
\[
          r c_v\Vol_{\mu_v}\big(\ell_v^{r-1}(r_vu)^2\big)=0
          \qquad\text{for every }v .
\]
As $r\ne0$ in the field, all $r_vu$ vanish. The two Lagrangians are therefore transverse.

\emph{The middle degree at the boundary.}
For $d=2i$ the map is the identity if $M$ is closed. Otherwise write $\Theta=(\Theta',\theta)$ with $\theta=\sum_v s_vx_v$. This time we use one coordinate per facet. For an ordered facet $F$ let $q_F$ be the vector of cofactors of the last row of $\Theta_F$, extended by zero off $F$. Thus $\Theta' q_F=0$ and $\theta(q_F)=[F]$. Put
\[
 e_F=\frac{\varepsilon_F}{\prod_{w\in F}q_F(w)},\qquad
 J(H)=\sum_F e_F H(q_F).
\]
For relative $G$ of degree $d$, the facet formula of Section~\ref{ssc:monotonicity} at $b=e_d$ gives
\[
           \Vol(G)=\sum_F e_F\,\frac{G(q_F)}{\theta(q_F)}.
\]
For arbitrary $H$ of degree $d-1$ we have
\[
           J(H)=(-1)^{d-1}\Vol_{\partial M}(H|_{\partial M})
\]
with parameters $\Theta'$ on the boundary. Indeed, $J$ kills $\Theta'$ and for a ridge $\rho$ we have $J(x_\rho)=\sum_w\varepsilon_{(\rho,w)}/[\rho]'$, where $[\rho]'$ is the minor of $\Theta'$ and the sum runs over the incident facets. This is the asserted formula on ridges, which suffice by the proof of Lemma~\ref{lem:sqfree} in degree $d-1$.

Let $U$ be the space of evaluations $(u(q_F))_F$ of relative polynomials of degree $i$, before reduction. It is independent of $s$. On the facet space take the diagonal form
\[
             Q_s=\operatorname{diag}_F\big(e_F/\theta(q_F)\big).
\]
If $u$ maps to zero in $\BR^i(M)$, its evaluation $x$ lies in the radical of $Q_s|_U$ by the facet formula. Thus $(x,Q_s x)$ lies in the intersection of our two Lagrangians, and the crossing form for $s_v$ gives
\[
       0=-\sum_{F\ni v}e_F q_F(v)
                       \left(\frac{u(q_F)}{\theta(q_F)}\right)^2 .
\]
On the star of $v$ we have $u=\theta g_v$ modulo $\Theta'$ for some $g_v$ of degree $i-1$, since the absolute restriction of $u$ vanishes. Thus $u(q_F)/\theta(q_F)=g_v(q_F)$ whenever $v\in F$, and we obtain $J(x_v g_v^2)=0$ using any lift of $g_v$ from the star.

For $v\in\partial M$ this is a nonzero multiple of the middle square of the restriction of $g_v$ to $\lk_{\partial M}v$, by the formula for $J$ and \eqref{volstar}. This sphere has rank $d-2=2(i-1)$, so the restriction vanishes by the lifting above. Hence $g_v$ can be chosen relative on the star modulo $\Theta'$. Indeed, the short exact sequence of face modules for the relative star, the star and the boundary star remains exact modulo $\Theta'$, since the boundary star is a Cohen--Macaulay cone and its face ring is free over $\kk[\Theta']$ \cite[Chapter~II]{Sta96}. Thus $u=\theta g_v$ holds in the relative star modulo $\Theta'$ as well. At an interior vertex the relative and absolute stars coincide. It follows that all relative restrictions of $u$ vanish, proving injectivity and hence the isomorphism.
\end{proof}

The injectivity also holds for a locally finite triangulation of an open manifold under the same homology and orientability assumptions, with independent coefficients and classes of finite support modulo the common kernel of the link restrictions. In degree zero there is nothing to prove. In positive degree let $S$ consist of the vertices of a representative and their neighbours. Take the finite union of their closed stars, relative to the faces disjoint from $S$. The truncated fundamental chain is a relative cycle. The stars at $S$ are unchanged and the representative restricts to zero on all other stars. Thus a class whose image vanishes on the original links maps to zero in the absolute quotient of this pair. In characteristic two apply Theorem~\ref{hlcycles}. In characteristic zero only links at $S$ enter the crossing argument for $r>0$, and for $r=0$ the original map is the identity.

\topic{What is known.}
As observed by Stanley \cite{Sta80}, HL over $\Q$ follows for boundaries of simplicial polytopes from the hard Lefschetz theorem for projective toric varieties. For PL spheres and closed orientable PL manifolds in characteristic zero see \cite{Adi18}, and for balls see \cite[Theorem~3.1]{FAQ}. In characteristic two, Papadakis and Petrotou deduced HL for spheres from anisotropy \cite[Sections~3 and~9]{PP20}. Adiprasito, Papadakis and Petrotou proved HL for cycles \cite[Theorem~I]{APP21}. Their Corollary~II for pseudomanifolds covers all closed mod two homology manifolds in characteristic two, and their Corollary~III gives HL for PL spheres in characteristics zero and two. For restriction to links up to the penultimate power see \cite[Section~8.1]{AY21}. Finally, WLP for closed manifolds is the algebraic form of Kalai's manifold $g$-conjecture, see \cite[Conjecture~4.1]{MNY}.

Can one weaken the condition on the links? Unfortunately, a rational homology sphere need not have WLP in characteristic zero. The examples of Theorem~\ref{surg:construction} in Appendix~\ref{app:surgery} correct the unrestricted assertion in \cite[Section~9]{Adi18}. Nor does anisotropy itself pass to manifolds in characteristic zero. It fails for every triangulation of the real projective three-space (Theorem~\ref{rp:witt}), but HL holds there by Theorem~\ref{hlm}.

\subsection{Face numbers and stacked fillings}\label{sec:g}
We start with spheres, where the quotient by a Lefschetz element gives the $g$-vector. For a complex $X$ of rank $d$, we define
\[
 h_X(t)=\sum_{i=0}^d h_i t^i
       =\sum_{i=0}^d f_{i-1}t^i(1-t)^{d-i},
 \qquad g_i=h_i-h_{i-1},\qquad h_{-1}=0 .
\]
Note that we define the differences also beyond the middle, which will be useful when we sum over links.

\begin{thm}[The $g$-theorem under WLP]\label{gthm}
Consider a sphere $\varSigma$ of rank $d$ with WLP. Then its face vector is also the face vector of a simplicial $d$-polytope. More precisely, we have
\[
 \operatorname{Hilb}(\PR(\varSigma),t)=
       \sum_{i=0}^{\lfloor d/2\rfloor}g_i(\varSigma)t^i .
\]
\end{thm}
\begin{proof}
We follow the argument of Stanley \cite{Sta80}. The face ring of a sphere is Cohen--Macaulay, and dividing by $\Theta$ therefore gives the Hilbert series $h_\varSigma(t)$ \cite[Chapter~II]{Sta96}. We have $h_i=h_{d-i}$ by duality. In the degrees where multiplication by the last form is injective, we subtract the dimensions in consecutive degrees, and where it is surjective, the quotient is zero.

Consequently, the first half of $g$ is an $M$-vector, that is, the Hilbert function of a standard graded algebra, and by the work of Billera and Lee \cite{BL} it is therefore the $g$-vector of a simplicial $d$-polytope. The symmetry recovers $h$, and the change of variables recovers $f$.
\end{proof}

The same argument applies to a closed orientable manifold with WLP on $\BR$, and shows that the first differences of $h''_i=\dim \BR^i$ through the middle form an $M$-vector. These are again numerical conditions on $f$ and the topology of the manifold, as by \cite{Sch81,NS} we have
\begin{equation}\label{hdouble}
 h''_i=h_i-\binom di\sum_{a=1}^i(-1)^{i-a}b_{a-1},
 \qquad h''_d=1,
\end{equation}
for $0\le i<d$. In both cases, a zero in the Hilbert function of the quotient by $\ell$ forces every subsequent entry to vanish.

\topic{What is known.}
By Theorem~\ref{hlm}, this applies to all mod two homology spheres and to all closed mod two homology manifolds, in characteristic two, and in characteristic zero provided they are orientable. In particular, it covers every triangulation of a topological sphere or closed manifold.

\subsubsection{What does equality fill?}
For $r\ge1$, we define
\[
 \varSigma(r-1)=\{F\subseteq V(\varSigma):G\in\varSigma
                 \text{ whenever }G\subseteq F,\ |G|\le r\}.
\]
In other words, we keep the $(r-1)$-skeleton and fill every simplex permitted by it.

\begin{thm}[Generalized lower bound theorem]\label{glbt}
Consider a sphere $\varSigma$ of rank $d$ with WLP, and let $1\le r\le d/2$. Then we have $g_r=0$ if and only if $\varSigma$ bounds a homology $d$-ball with no interior faces of dimension at most $d-r$. Moreover, such a ball is unique and equals $\varSigma(r-1)$.
\end{thm}

The topological conclusion and the canonical module argument are due to Murai and Nevo \cite[Theorems~2.3 and~5.3]{MN}, who state their Theorem~5.3 in characteristic zero. For the Cohen--Macaulay step we use the first Koszul homology to lift multiplication by the variables. This argument works directly from WLP over the chosen field, in any characteristic. We note that the argument of \cite{TC} are also characteristic independent (though stated in characteristic zero), but our proof here is different.

\begin{proof}
Assume first that $g_r=0$. Let $\kk[\mathbf x]=\kk[x_1,\ldots,x_n]$ and $\FR=\FR(\varSigma)$, and consider the ring
$\DR=\kk[\mathbf x]/(\IR_\varSigma)_{\le r}$, where $(\IR_\varSigma)_{\le r}$ is the ideal generated by the elements of $\IR_\varSigma$ of degree at most $r$. This is the face ring of $\varSigma(r-1)$. We let $\TR=\kk[t_1,\ldots,t_{d+1}]$ act via the forms $L=(\Theta,\ell)$.

\emph{Lifting the generators.}
The quotient $\DR/L\DR$ agrees with $\PR(\varSigma)$ through degree $r$, and hence everywhere, as both vanish from degree $r$ on. By regularity of $\Theta$, the first Koszul homology $H_1(L;\FR)_a$ is the kernel of $\ell:\AR^{a-1}(\varSigma)\to \AR^a(\varSigma)$. It vanishes for $a\le r+1$. Indeed, the map onto $\AR^r$ is bijective, and the next map is injective by WLP if $2r<d$ and by duality if $2r=d$.

It follows that $H_1(L;\DR)_a=0$ for $a\le r+1$ as well, because in these strands the positive Koszul terms are identical for $\DR$ and $\FR$, and a cycle over $\DR$ is a cycle over $\FR$. Consider now a graded space $V\subset \DR$ lifting a basis of $\DR/L\DR$, with $1\in V$. Then the map
\[
                  \TR\otimes_\kk V\twoheadrightarrow \DR
\]
is an isomorphism through degree $r+1$, since the minimal $\TR$-relations are measured by $H_1(L;\DR)$.

This allows us to lift multiplication by each $x_i$ on $V$ uniquely to $\TR\otimes V$, and to extend it $\TR$-linearly. The resulting operators commute, and their combinations $L$ act by the variables of $\TR$: To check these identities, it suffices to test them on $V$, that is, in degrees at most $(r-1)+2$. For the same reason, every defining relation of $\DR$ kills $1$, and acting on $1$ we obtain a $\TR$-linear section $\DR\to \TR\otimes V$. By the isomorphism in low degrees, its image contains $V$, and it is therefore onto. We conclude that $\DR$ is free over $\TR$, and hence Cohen--Macaulay of dimension $d+1$, with $h_{\DR}(t)=\sum_{i<r}g_it^i$.

\emph{Recognizing the ball.}
Let $\KR=\ker(\DR\to \FR)$. By symmetry and Theorem~\ref{gthm}, we have
\[
 h_{\KR}(t)=h_{\DR}(t)-(1-t)h_\varSigma(t)=t^{d+1}h_{\DR}(1/t),
\]
where $h_{\KR}$ is the numerator over $(1-t)^{d+1}$. In particular, $\KR$ vanishes through degree $d-r+1$.

Now that $\DR$ is Cohen--Macaulay, we can follow \cite[Theorem~5.3]{MN}. There, $\KR$ is identified with the canonical module of $\DR$, and local duality shows that $\varSigma(r-1)$ is a homology ball with boundary $\varSigma$. Characteristic zero is needed only to see that the total degrees of $\Tor^{\kk[\mathbf x]}_c(\DR,\kk)$, where $c=n-d-1$, are at most $c+r-1$. Over any field, we can instead reduce modulo the $d+1$ regular forms and use the remaining $c$ Koszul variables. Finally, $\KR$ is spanned by the monomials whose support is an interior face, so that the degree bound on $\KR$ is exactly the desired restriction on these faces.

Conversely, consider such a ball $\varDelta$. The canonical module of its face ring is the relative face module of $(\varDelta,\varSigma)$ \cite{Sta96,MN}, and the numerator $t^{d+1}h_\varDelta(1/t)$ of the latter vanishes through degree $d-r+1$. Hence $\deg h_\varDelta\le r-1$, and comparing both sides of $(1-t)h_\varSigma=h_\varDelta-t^{d+1}h_\varDelta(1/t)$ in degree $r$ we obtain $g_r=0$. The uniqueness follows from \cite[Theorem~2.3]{MN}.
\end{proof}

\topic{What is known.}
By Theorem~\ref{hlm}, the theorem applies to all mod two homology spheres, in characteristics zero and two. Note that neither $g_r$ nor $\varSigma(r-1)$ depends on the field, so that if $g_r=0$, then $\varSigma(r-1)$ is a homology ball in both characteristics.

\subsection{How many vertices does homology require?}\label{sec:vertices}

The same quotient $\PR$ has a second interpretation. As a cohomology class restricts to zero on every star, we can look for its image among the elements of a face ring that vanish under all star restrictions. The number of independent copies that we find there depends on how many linear forms we divide out.

\subsubsection{The partition complex}
Let $M$ have rank $d$. For now, it suffices to assume that $M$ is pure and that the links of its nonempty faces are Cohen--Macaulay. Consider the kernel
\[
 \SR^j(M)=\ker\left(\AR^j(M)\longrightarrow\bigoplus_v \AR^j(\st_M v)\right),
\]
and observe that it is annihilated by every variable. Indeed, multiplication by $x_v$ factors through the restriction to $\st_M v$, since the monomials that we lose in the restriction are precisely those killed by $x_v$ before reduction.

\begin{lem}[Partition of unity]\label{partition}
For every $1\le j\le d$, we have a natural isomorphism
\[
 \SR^j(M)\simeq\Hh^{j-1}(M)\otimes\bigwedge^j\kk^d .
\]
For an arbitrary subcomplex $X\subseteq M$, the restriction of $\SR^j(M)$ to $\AR^j(X)$ factors through the restriction of cohomology tensored with $\bigwedge^j\kk^d$.

Assume further that $M$ is closed and that its vertex links have WLP. Then, for every $1\le j\le d/2$, we have an injection
\begin{equation}\label{primitive}
 \Hh^{j-1}(M)\otimes\bigwedge^j\kk^{d+1}
 \hookrightarrow \PR^j(M)
\end{equation}
whose image restricts to zero on all vertex stars. If $2j<d$ and the edge links have WLP as well, then the image is the full kernel of these restrictions.
\end{lem}
\begin{proof}
We recall the double complex of \cite[Section~5]{AY21}, and include the extra linear form for the second assertion. For $m=d$ or $d+1$, consider the first $m$ forms of $(\Theta,\ell)$, and in total degree $p-q$ let
\[
 C^{p,-q}=\bigoplus_{\substack{\sigma\in M\\|\sigma|=p}}
        \FR(\st_M\sigma)_{j-q}\otimes\bigwedge^q\kk^m ,
\]
where column zero uses the empty face with star $M$. The horizontal maps are the alternating restrictions to larger faces, and the vertical maps are given by the Koszul differential with the usual totalization sign.

We first compute horizontally. In a positive polynomial degree, a monomial of support $F$ occurs on exactly the faces of $\st_M F$, and its summands form the augmented cochains of a cone. Only the constants remain, in row $q=j$, and we obtain
\[
 H^0(\operatorname{Tot} C)=\Hh^{j-1}(M)\otimes\bigwedge^j\kk^m .
\]
Note that this calculation works for every complex. The projection to column zero gives a map into degree $j$ of the quotient by the $m$ forms. Both operations commute with the restriction to $X$, as we can discard the faces outside $X$ and restrict the other summands to their stars in $X$.

For $m=d$, we now compute vertically first. In positive columns, regularity on the stars leaves only row zero, and total degree zero is therefore the kernel at the first arrow of that row. This proves the first assertion, including the factorization.

For $m=d+1$, there is just one other possible row in positive columns, namely $q=1$, where the term at $\sigma$ is
\[
 \ker\bigl(\ell:\AR^{j-1}(\st_M\sigma)\longrightarrow \AR^j(\st_M\sigma)\bigr).
\]
For $p=1$, it vanishes by \eqref{cone}, since $2(j-1)<d-1$. Consequently, column zero detects all of total degree zero, and its image lies in the kernel of the first horizontal arrow. The only possible further differential out of that kernel has target $(p,-q)=(2,-1)$, and for $2j<d$ the assumption on the edge links makes this target zero as well.
\end{proof}

In the middle degree, an injection is all we can ask for: On a polygon with $n>3$ vertices, $\PR^1$ has dimension $n-3$ and all vertex stars have $\PR^1=0$, but $\Hh^0$ of the polygon is zero.

\subsubsection{Closed manifolds}
Here and in the next result, $M$ is a triangulated homology $(d-1)$-manifold on $n$ vertices, where $d\ge2$. The proofs do not require orientability.

\begin{thm}\label{closed}
Assume that $M$ is closed and that its vertex links have WLP. Then we have
\begin{equation}\label{heawood}
   \binom{d+1}{j} b_{j-1}(M)\le\binom{n-d+j-2}{j},
                 \qquad 1\le j\le d/2 .
\end{equation}
For every closed $M$, even without WLP, we have
\begin{equation}\label{allj}
   \binom d j b_{j-1}(M)\le\binom{n-d+j-2}{j},
                 \qquad 1\le j<d .
\end{equation}
\end{thm}
\begin{proof}
For \eqref{heawood}, it suffices to count dimensions in \eqref{primitive}, as the quotient $\PR$ is generated by $n-d-1$ linear elements.

For \eqref{allj}, we use a vertex variable in place of a generic last form. We claim that $\SR^j(M)\cap x_v \AR^{j-1}(M)=0$ for every $v$. Let $x_v u\in \SR^j(M)$, and restrict to the star of a neighbour $w$ of $v$. There, multiplication by $x_v$ gives an injection
\[
 \AR^{j-1}(\st_M\{v,w\})\hookrightarrow \AR^j(\st_M w).
\]
Indeed, after eliminating $w$ we are on the sphere $\lk_M w$, and on a sphere the deletion of a vertex is a Cohen--Macaulay ball, so that the exact sequence of the ideal of that variable and the face rings of the sphere and of the deletion remains exact after dividing by the parameters. Before reduction, this ideal is the face ring of the star shifted by one \cite[Lemma~37]{AY21}.

It follows that $u$ vanishes on the stars of all edges through $v$, and under \eqref{cone} these test all vertex stars of $\lk_M v$. As $j-1<d-1$, partition of unity on that sphere implies $u|_{\st_M v}=0$ (for degree zero this is immediate), and therefore $x_vu=0$. We conclude that $\SR^j(M)$ injects into $(\AR(M)/(x_v))^j$, which is again a quotient of the degree-$j$ polynomials in $n-d-1$ variables.
\end{proof}

Note that we do have to exclude degree $d$. In top degree, the left side of \eqref{allj} is at most one, and the inequality holds for $n\ge d+2$, but it fails on the boundary of the $d$-simplex.

\topic{What is known.}
The bound \eqref{allj} needs no Lefschetz property. The bound \eqref{heawood} was conjectured by K\"uhnel \cite{Kuh}, and under the assumption on the links it is due to Novik and Swartz \cite[Theorem~4.3]{NSk} for orientable $M$, and to Murai \cite[Theorem~5.1]{Mur} in general. As the vertex links of a PL manifold are PL spheres, and those of a mod two homology manifold are mod two homology spheres, it follows from Theorem~\ref{hlm} that it holds for both, with Betti numbers in characteristic zero or two. Compare also \cite{Adi18}.

\subsubsection{A mixed inequality, also with boundary}
So far, we have multiplied by the Lefschetz element only once. Its powers become useful when we want to count two different homology groups in a single graded piece.

\begin{thm}\label{mixed}
Allow $M$ to have boundary, and assume HL on the spherical vertex links and on the spheres obtained by capping each ball link with a cone over its boundary. Then, for $1\le a\le j\le d/2$, we have
\begin{equation}\label{mixedbound}
 \binom dj b_{j-1}(M)+\binom d{a-1}b_{d-a}(M)
       \le \binom{n-d+j-1}{j}.
\end{equation}
\end{thm}
\begin{proof}
For every vertex link $L$, the map $\ell^{d-2a+1}: \AR^{a-1}(L)\to \AR^{d-a}(L)$ is onto. On a ball, this follows by restriction from its capped sphere, with the original ball as a subcomplex. We now factor the map through degree $j-1$, multiply by the corresponding $x_v$ using \eqref{cone}, and sum over all vertices. As every monomial has a vertex factor, the maps from the sums of star spaces onto the positive degrees of $\AR(M)$ are surjective, and we obtain a surjection
\[
        \ell^{d-j-a+1}:\AR^j(M)\longrightarrow \AR^{d-a+1}(M).
\]
Its kernel contains $\SR^j(M)$, and its image contains $\SR^{d-a+1}(M)$. It remains to apply Lemma~\ref{partition} to both. The sum of their dimensions is at most $\dim \AR^j(M)$, which in turn is bounded by the number of degree-$j$ monomials in $n-d$ variables.
\end{proof}

For $a=j$, this is the two-term K\"uhnel bound, where the coefficients count the exterior powers in the source and target of a single map.

\topic{What is known.}
The mixed inequality is already implicit in Adiprasito's proof of the case $a=j$ \cite[proof of Theorem~4.10 in \href{https://webusers.imj-prg.fr/\string~karim.adiprasito/bpa.pdf\#page=24}{homepage version}]{Adi18}. One need only observe that the surjection there from degree $a$ to degree $d-a+1$ factors through degree $j$ when we take the multiplier to be $\ell^{d-2a+1}$. For $a=j$ see also the argument in \cite[Section~8.2]{AY21} and, for orientable $M$, Novik and Swartz \cite[Theorem~6.1]{NSb}. A PL ball with a cone over its boundary is a PL sphere, and a mod two homology ball with a cone over its boundary is a mod two homology sphere. By Theorem~\ref{hlm}, the assumption is therefore satisfied for PL manifolds and for mod two homology manifolds, with or without boundary, in characteristics zero and two.

\subsection{Induced homology and common fillings}\label{sec:induced}

Let $X[W]$ denote the induced subcomplex on a set of vertices $W\subseteq V(X)$. We consider two questions. How large can $b_{k-1}(\varSigma[W])$ be on average among sets of a given size? And how large can it be for a single $W$? The answers rely on different consequences of the Lefschetz property.

\subsubsection{The sum at a fixed cardinality}
\begin{prp}\label{average}
Consider a sphere $\varSigma$ with WLP, and let $\varSigma_{\rm BL}$ denote the Billera--Lee sphere with the same $h$-vector. Then, for every $m$ and every $k\ge1$, we have
\begin{equation}\label{sum}
 \sum_{|W|=m}b_{k-1}(\varSigma[W])
       \le \sum_{|W|=m}b_{k-1}(\varSigma_{\rm BL}[W]).
\end{equation}
\end{prp}
\begin{proof}
For $m<k$, both sides vanish. For $m\ge k$, the left side equals
$\dim_\kk\Tor^{\kk[\mathbf x]}_{m-k}(\FR(\varSigma),\kk)_m$ by Hochster's formula \cite{Sta96}, and by WLP we can apply the Gorenstein bound of Migliore and Nagel \cite[Theorem~8.13(a)]{MiN}. In characteristic zero, the Billera--Lee construction attains this bound \cite[Theorem~9.5(b)]{MiN}.

It remains to consider positive characteristic. The numerical upper bound uses the graded Betti numbers of lex ideals, and is independent of the field by the stable ideal formula \cite{EK}. On the other hand, the Betti numbers of the induced complexes of the Billera--Lee sphere over $\kk$ are at least the rational ones by universal coefficients, and we obtain \eqref{sum} in positive characteristic as well.
\end{proof}

\topic{What is known.}
By Theorem~\ref{hlm}, this applies to all mod two homology spheres. For triangulated spheres, the inequality was conjectured by Codenotti, Santos and Spreer in a first version of \cite{CSS}, see \cite[Theorem~1.3]{CSS}.

\subsubsection{A single induced subcomplex}
Here we use real coefficients, as in the stress theorem of \cite{TC}. By extension of scalars, the conclusions also apply to rational homology, and the same deductions work over any field for which the corresponding stress estimate holds.

\begin{prp}\label{sup}
Consider a sphere $\varSigma$ of rank $d$, and assume that $\varSigma$ and its vertex links have WLP. Then we have
\[
             b_{k-1}(\varSigma[W])\le g_k(\varSigma)
   \qquad(1\le k\le d/2,\ W\subseteq V(\varSigma)).
\]
\end{prp}
\begin{proof}
Let $t=d-k$ and $\AR_i(X)=(\AR^i(X))^*$. We recall the precise input of toric chordality \cite[Lemma~6.1 and Corollary~6.5]{TC}. Consider a proper realization in dimension $d$. If every link of a face of size less than $d-t$ has zero reduced homology in degree $t-1$, and the dual multiplication
\[
    \ell^*:\AR_t(\st v)\longrightarrow \AR_{t-1}(\st v)
\]
is injective at every vertex, then the degree-$(t-1)$ reduced Betti number of any induced subcomplex is at most
$\dim\coker(\ell^*:\AR_{t+1}(\varSigma)\to \AR_t(\varSigma))$.

Let us verify these conditions. The condition on the homology holds because the links in question have dimension at least $t$, and the realization is proper because generic parameters are independent on every face. As $2t\ge d$, the condition at the vertices follows from \eqref{cone} and the surjectivity in degrees $t-1$ to $t$ on the rank-$(d-1)$ links. By WLP on $\varSigma$, the cokernel has dimension $h_t-h_{t+1}=g_k$. It remains to apply the estimate to the complementary vertex set, and to use Alexander duality \cite[Section~2]{CSS}. Indeed, the complement of an induced subcomplex retracts onto the complementary induced subcomplex by renormalizing barycentric coordinates.
\end{proof}

\topic{What is known.}
As the vertex links of a mod two homology sphere are again mod two homology spheres, the proposition holds for all of them by Theorem~\ref{hlm}.

\subsubsection{A set of vertices that works for every cycle}
For a closed manifold $M$, we consider
\[
 \kappa_i(W)=\dim\ker\bigl(\Hh_i(M[W])\longrightarrow\Hh_i(M)\bigr),
\]
that is, we count only those cycles that bound in the whole manifold. The following theorem uses the estimate for a single subcomplex only on the links, and works over any field.

\begin{thm}\label{exception}
Let $1\le k$ and $2k<d$, and assume that $b_{k-1}(L[U])\le g_k(L)$ for every vertex link $L$ of $M$ and every $U\subseteq V(L)$. Then we have
\begin{align}
 \kappa_{k-1}(W)&\le \sum_{v\notin W}g_k(\lk_M v),\label{kerbound}\\
 E=\{v:g_k(\lk_M v)>0\}\quad &\text{satisfies}\quad
        \kappa_{k-1}(W\cup E)=0\quad\text{for every }W,\label{fills}\\
 |E|&\le (k+1)g_{k+1}(M)+(d+1-k)g_k(M).\label{ecount}
\end{align}
Here, the $g$-numbers on the right are differences of ordinary $h$-numbers.
\end{thm}
\begin{proof}
We add the omitted vertices one at a time. When we add $v$ to $U$, the new faces form a cone over $(\lk_M v)[U\cap V(\lk_M v)]$ relative to its base. By the exact sequence of the pair, the kernel in degree $k-1$ at this step has dimension at most the reduced Betti number in degree $k-1$ of that base, which is at most $g_k(\lk_M v)$ by assumption. Summing over all steps, we obtain \eqref{kerbound}. If we start with $W\cup E$, then every step is injective, which gives \eqref{fills}.

For \eqref{ecount}, we count a face with a distinguished vertex in the definition of $h$, and obtain $\sum_v h_i(\lk_M v)=(i+1)h_{i+1}(M)+(d-i)h_i(M)$. It remains to subtract the formula at $i=k-1$ from the one at $i=k$, and to note that each vertex of $E$ contributes at least one.
\end{proof}

For a sphere, this proves the common filling assertion of \cite[Theorem~6.9]{TC}. On a manifold, it says that a cycle on $W$ that bounds in $M$ already bounds on $W\cup E$, and the same $E$ works even for the cycles that are introduced by adjoining $E$.

\topic{What is known.}
By Proposition~\ref{sup}, the assumption is satisfied over $\R$ if the vertex and edge links have WLP, which by Theorem~\ref{hlm} is the case for PL manifolds and for mod two homology manifolds.

\topic{Common fillings over the coefficient field.}
For \eqref{fills} and \eqref{ecount}, WLP on the vertex links alone suffices over $\kk$. To see this, consider such a link $L$ with $g_k(L)=0$. By Theorem~\ref{glbt}, the ball $Y=L(k-1)$ agrees with $L$ through dimension $k$, as $d-1-k\ge k$, and its face ring is free over $d$ parameters with generators in degrees at most $k-1$. By the same Koszul calculation as in the proof of Theorem~\ref{glbt}, its $i$-th Tor over the polynomial ring on the vertices then vanishes in degrees above $i+k-1$, and using Hochster's formula we obtain
\[
           b_{k-1}(L[U])=b_{k-1}(Y[U])=0
           \qquad\text{for every }U\subseteq V(L).
\]
This is all that the vertex addition argument needs outside $E$. Moreover, each link has $g_k\ge0$ by WLP, and the count is therefore unchanged.

\topic{The middle degree.}
If $d=2k$ and $k\ge2$, then Alexander duality in a vertex link $L$ gives
\[
          b_{k-1}(L[U])=b_{k-2}(L[V(L)\setm U]).
\]
With WLP on the vertex links, we may therefore use
\[
 E=\{v:g_{k-1}(\lk_M v)>0\},\qquad
 |E|\le k g_k(M)+(d+2-k)g_{k-1}(M)
\]
in \eqref{fills}, by applying the preceding vanishing argument with $k-1$ on each link. Unfortunately, the original count \eqref{ecount} cannot simply be continued to $2k=d$: For a quadrilateral, we have $d=2$ and $k=1$, and the right side is zero, but two opposite vertices are disconnected.

\topic{A complementary estimate.}
Let $M$ be closed and orientable, let $2\le k\le d/2$, and let $T=V(M)\setm W$. Then we have
\[
           \kappa_{k-1}(W)=\kappa_{d-k-1}(T).
\]
Indeed, the kernel on the left has the dimension of the cokernel of $H_k(M)\to H_k(M,M[W])$, and the complement of $|M[T]|$ retracts onto $M[W]$. By Poincar\'e--Alexander duality, this map is therefore identified with the restriction from $H^{d-k-1}(M)$ to $H^{d-k-1}(M[T])$, and the claim follows by dualizing.

Assume now that the estimate of Proposition~\ref{sup} holds on the vertex links in degree $k-2$. We then start from $T$, and add the vertices of $W$. In each link of dimension $d-2$, degree $d-k-1$ is Alexander dual to degree $k-2$ on the complementary vertex set, and we obtain
\[
           \kappa_{k-1}(W)\le\sum_{v\in W}g_{k-1}(\lk_M v).
\]
In other words, one can count the cost of filling on either side of the partition.

\subsection{How many faces can one embed?}\label{sec:emb}

Fix $k\ge1$. For a complex $X$, let $\delta(X)$ denote the dimension in degree $k+1$ of its face ring modulo $2k+2$ generic linear forms, which depends only on the $k$-skeleton. We shall see that $\delta(X)$ is the number of independent stresses on $X$, and that it controls the number of $k$-faces.

We first bound $\delta(X)$ in the case that $X$ is a subcomplex of a closed orientable manifold $M$ of dimension $2k$. Let $d=2k+1$. The last form $\ell$ brings the total number of rows to $2k+2$, so that $\delta(X)=\dim \PR^{k+1}(X)$. We write
\[
 \rho_M(X)=\rank\bigl(H_k(X)\longrightarrow H_k(M)\bigr),\qquad
 c_k=\binom{2k+1}k.
\]
The following proposition is the only place where the embedding argument uses the Lefschetz property.

\begin{prp}\label{defect}
Assume that the middle multiplication $\BR^k(M)\to \BR^{k+1}(M)$ is onto. Then we have
\begin{equation}\label{defectbound}
 \delta(X)\le c_k\,\rho_M(X)\le c_k\,b_k(M).
\end{equation}
Equality holds throughout if $X$ contains the $k$-skeleton of $M$. In particular, we have $\delta(X)=0$ for a subcomplex of a sphere with WLP.
\end{prp}
\begin{proof}
For a sphere, we simply pass to a quotient. In general, the assumption says that
\[
             \AR^{k+1}(M)=\ell \AR^k(M)+\SR^{k+1}(M),
\]
as $\SR^{k+1}(M)$ is the socle in this degree by Lemma~\ref{partition} and the dimension formula of \cite{NS}. It follows that $\SR^{k+1}(M)$ maps onto $\PR^{k+1}(X)$. By the naturality in Lemma~\ref{partition}, this map factors through $\binom{2k+1}{k+1}$ copies of the image of $H^k(M)\to H^k(X)$, and it remains to dualize the last map.

Assume now that $X$ contains the $k$-skeleton. Then $H_k(X)$ maps onto $H_k(M)$, and $\PR^{k+1}(X)=\PR^{k+1}(M)$. By duality, the middle multiplication on $\BR(M)$ is also injective. Hence, if $\ell u$ lies in $\SR^{k+1}(M)$, then $u$ lies in the socle and $\ell u=0$. We conclude that $\SR^{k+1}(M)$ maps injectively to $\PR^{k+1}(M)$.
\end{proof}

\topic{What is known.}
By Theorem~\ref{hlm}, the assumption is satisfied for every closed mod two homology manifold in characteristic two, and for the orientable ones in characteristic zero.

\subsubsection{The equilibrium equations}
We still need to know how much the dimension of this quotient tells us about the number of faces. For this purpose, we recall the squarefree presentation, in a form that also applies to graphs (see \cite{Lee96} and Remark~\ref{rem:Lee}).

\begin{lem}\label{equilibrium}
Consider $m$ generic linear forms $L$ on a complex $X$, and let $a_v\in\kk^m$ denote their columns. Then, for every $1\le j\le m$, the dual of $(\FR(X)/(L))_j$ is the space of weights $w_F$ on $j$-element faces that satisfy
\begin{equation}\label{equil}
 \sum_{v:\,\sigma\cup\{v\}\in X,\ v\notin\sigma}
 w_{\sigma\cup\{v\}}a_v=0\quad\bmod \langle a_u:u\in\sigma\rangle
                       \quad (|\sigma|=j-1).
\end{equation}
\end{lem}
\begin{proof}
We filter the degree-$j$ strand of the Koszul complex on $L$ by monomials with support of size at least $s$. In the associated graded complex, the summand of support $F$, $|F|=s$, is $x_F$ times the Koszul complex on the restrictions to $\kk[x_v:v\in F]$ in degree $j-s$. The restricted forms span those $s$ variables, and after a row operation the other $m-s$ forms are zero. The only homology is therefore in degree $j-s$, where it is
\[
 x_F\bigwedge^{j-s}\{\lambda\in(\kk^m)^*:\lambda(a_v)=0\ (v\in F)\}.
\]
As these terms lie on one diagonal, only the differential that increases the support by one can survive. At the last step, it sends $x_\sigma\lambda$ to $\sum_{v\notin\sigma}\lambda(a_v)x_{\sigma\cup\{v\}}$, where nonfaces are omitted. This presents the degree-zero Koszul homology, and taking the dual we obtain \eqref{equil}.
\end{proof}

For $j=k+1$ and $m=2k+2$, we call these weights the \Defn{stresses} on $X$. They form a space of dimension $\delta(X)$, and as each $k$-element face accounts for $k+2$ scalar equations, we obtain
\begin{equation}\label{basicgks}
             f_k(X)\le(k+2)f_{k-1}(X)+\delta(X).
\end{equation}
Together with Proposition~\ref{defect}, this gives the Gr\"unbaum--Kalai--Sarkaria bound and its correction for manifolds \cite[Section~4.6]{Adi18}. So far, we have only counted the equations. To account for their dependencies as well, we do the same calculation on the full simplex.

\subsubsection{The sharp ratio}
We can do better if we fix the number of vertices. For the role of cyclic polytopes in this question, see \cite[Remark~4.9]{Adi18} and the discussion preceding Theorem~3 of \cite{HNS}. Let
\[
             D_k(n)=\binom n{k+1}-\binom{n-k-2}{k+1}.
\]
\begin{thm}\label{ratio}
Consider a complex $X$ with $n=|V(X)|\ge k+1$. Then we have
\begin{equation}\label{sharp}
 f_k(X)\ \le\
   \frac{D_k(n)}{\binom nk}\,f_{k-1}(X)+\delta(X).
\end{equation}
If $f_{k-1}(X)>0$, then equality in \eqref{sharp} requires that every $k$-set is a face. Moreover, if $n\ge2k+2$ and the boundary of the cyclic $(2k+1)$-polytope on $n$ vertices has WLP, then its $k$-skeleton satisfies $\delta(X)=0$ and equality in \eqref{sharp}.
\end{thm}
\begin{proof}
We fix the columns on the entire vertex set, and choose coordinates on each quotient in \eqref{equil}, one block of $k+2$ coordinates for each $k$-set. To a $(k+1)$-set $F$ we associate the vector of left sides that we obtain by giving $F$ weight one and all other faces weight zero. This vector is supported on the blocks indexed by the $k$-subsets of $F$. For any $X$, the span $U_X$ of its vectors has dimension $f_k(X)-\delta(X)$, and for the full simplex this dimension is $D_k(n)$. Indeed, the polynomial ring modulo $2k+2$ generic forms is a polynomial ring in $\max(0,n-2k-2)$ variables, whose component of degree $k+1$ has dimension $\binom{n-k-2}{k+1}$.

We now choose $D_k(n)$ scalar coordinates such that the projection to these coordinates is injective on the full span. Then it is also injective on $U_{\pi X}$ for every permutation $\pi$ of the vertices, and by genericity all these subspaces have dimension $\dim U_X$. But only those of the chosen coordinates whose blocks are faces of $\pi X$ can contribute to the projection of $U_{\pi X}$. Under a uniform permutation, the probability that a given coordinate belongs to such a block is $f_{k-1}(X)/\binom nk$. Taking expectations, we obtain \eqref{sharp}.

\emph{Equality.}
Let $U$ denote the full span, and let $P_B$ keep the blocks $B$ indexed by the $k$-element faces of $X$ and set the others to zero. We choose a basis of coordinate functionals on $U$ by first taking a maximal independent set from $B$. If equality holds in \eqref{sharp}, then the estimate for each permutation must be an equality, so that the number of chosen coordinates in $B$ is exactly $\dim U_X$. Hence $\dim P_B U=\dim U_X$, and as $U_X\subseteq P_B U$ we conclude that $P_B U=U_X\subseteq U$.

But there is a simple obstruction to cutting a vector into blocks in this way: For each $(k-1)$-set $\tau$ and each $u\in U$, we have
\[
   \sum_{i\notin\tau}\bar a_i\wedge\bar u_{\tau\cup\{i\}}=0
   \quad\text{in }\bigwedge^2\bigl(\kk^{2k+2}/\langle a_v:v\in\tau\rangle\bigr),
\]
where we lift each block arbitrarily before projecting modulo $\tau$, and the wedge makes the choice immaterial. Indeed, on the generator for $\tau\cup\{i,j\}$ the two terms cancel, and the generators that do not contain $\tau$ give zero. Keeping just one of the two terms violates the identity, as the columns are independent. Hence, $B$ contains both or neither of any two $k$-sets that differ in a single vertex, and all $k$-sets are connected by such exchanges.

\emph{Sharpness.}
Consider the $k$-skeleton of the boundary of the cyclic $(2k+1)$-polytope on $n$ vertices. By Proposition~\ref{defect} it satisfies $\delta(X)=0$, and by neighbourliness all $k$-sets are faces \cite{Gal63}. If $b$ of the $(k+1)$-sets are missing, then the $h$-polynomial of the boundary agrees through degree $k+1$ with $(1-t)^{2k+1-n}-bt^{k+1}$, and Dehn--Sommerville gives
\[
         \binom{n-k-1}{k+1}-b=h_{k+1}=h_k=\binom{n-k-2}k .
\]
It follows that $f_k=D_k(n)$, as in Theorem~\ref{thm:face-bounds}(2).
\end{proof}

In particular, the coefficient in \eqref{sharp} tends to $k+2$ as $n$ grows with $k$ fixed. For $k=1$, the estimate with $\delta=0$ gives $3n-6$ for $n\ge3$, and for $k=2$ it gives $2n^2-12n+20$ triangles for $n\ge6$ when all edges are present.

\topic{What is known.}
Cyclic polytopes have HL over $\Q$ \cite{Sta80}, and the coefficient of $f_{k-1}$ in \eqref{sharp} is therefore sharp for each $n\ge2k+2$. The examples embed in $\R^{2k}$ by deleting a point off the skeleton in the PL sphere. Under the assumption of Proposition~\ref{defect}, one may replace $\delta(X)$ by $c_k\,\rho_M(X)$. In Section~\ref{sec:cross}, we shall bound $\delta(X)$ without the face ring of the manifold.

\begin{cor}[Complete skeleta]\label{complete}
Under the assumptions of Proposition~\ref{defect}, let $X$ contain all faces of dimension at most $k$ on $n$ vertices. Then we have
\[
 \binom{n-k-2}{k+1}\le\binom{2k+1}{k}\rho_M(X)
                      \le\binom{2k+1}{k} b_k(M).
\]
\end{cor}
\begin{proof}
It suffices to substitute the two complete face numbers in \eqref{sharp}. Equivalently, the quotient defining $\delta$ is still a polynomial ring through degree $k+1$.
\end{proof}

This Heawood inequality concerns a complex drawn \emph{in} a manifold, while \eqref{heawood} concerns a triangulation \emph{of} the manifold. For instance, $K_7$ on the torus gives $6\le3b_1$, with equality. Note that orientability over the chosen field is important here: The graph $K_6$ occurs in the six-vertex projective plane, whose rational first Betti number is zero. We will return to this inequality in Corollary~\ref{kuehnel}, for maps that need not be embeddings.

\subsection{From subcomplexes to embeddings}\label{sec:draw}

Counting the faces of a subdivision does not answer a question about the original faces, and we therefore have to specify which ambient triangulation the Lefschetz property is assumed for. In characteristic two, Section~\ref{sec:cross} gives the same bounds without any ambient triangulation. The argument here, on the other hand, is not tied to a characteristic, and the error term uses the Betti number over the field at hand.

Consider a complex $X$ that is PL embedded in a closed PL $2k$-manifold $M$. The triangulation theorem of Adiprasito and Pat\'akov\'a \cite[Theorem~2]{AdPa} provides us with a triangulation of $M$ that contains $X$ itself, though in general one has to modify the embedding for this. Assume that this closed triangulation is orientable over $\kk$ and satisfies the assumption of Proposition~\ref{defect}. Then \eqref{basicgks} and \eqref{sharp} hold with the error term $c_k b_k(M)$. For $\R^{2k}$, we compactify to $S^{2k}$, and the error disappears.

The same conclusion holds when $X$ is a subcomplex of a compact orientable homology manifold $N$ with boundary, provided we make the assumption for a suitable closed double. To construct it, we attach a triangulated collar $\partial N\times[0,1]$ to place $X$ in the interior, and arrange that the new boundary is full, for instance by a product triangulation of the collar. We then double along it, reversing the orientation on the second copy. The result $M$ is a simplicial homology manifold, and as the inclusion of $X$ factors through $N$, we have
\[
               \rho_M(X)\le \rank(H_k(X)\to H_k(N))\le b_k(N).
\]
In other words, doubling does not double the error. For a PL embedding into a compact PL manifold with boundary, we push the image off the boundary using a collar, and apply the triangulation theorem to the compact manifold before doubling. In the nonorientable PL case, we use characteristic two.

\topic{What is known.}
For $\R^{2k}$, the assumption concerns PL spheres. By Theorem~\ref{hlm}, it is satisfied for all closed PL manifolds in characteristic two, and for the orientable ones in characteristic zero. For $N$ with boundary, the theorem gives more: The middle multiplication $\BR^k(N)\to \BR^{k+1}(N)$ is onto, so that the proof of Proposition~\ref{defect} applies to $N$ itself, and we do not need the double.

\subsection{What if faces cross?}\label{sec:cross}

So far, $X$ had to lie in the manifold, as we used the face ring of the latter. Consider now a $k$-complex $X$ with an arbitrary map to a $2k$-manifold. Alas, this ring does not see $X$. But $X$ also lies in spheres of dimension $2k+1$ that have nothing to do with the map, for instance in the boundary of a cyclic polytope, and in the face ring of such a sphere we can square a stress on $X$. The critical observation is that the parity of the crossings determines this square, up to a correction by the intersection form. Anisotropy then takes the place of the Lefschetz element.

The price we pay is that we have to work in characteristic two. Throughout this subsection, $\kk$ is therefore a field of characteristic two, and $k\ge1$. We write $\mathcal E=\bigwedge^{k+1}\kk^{2k+2}$, and identify $\bigwedge^{2k+2}\kk^{2k+2}$ with $\kk$ by the determinant.

\subsubsection{The square of a stress}
Consider a $k$-dimensional subcomplex $X$ of a sphere $\varSigma$ of rank $2k+2$. The $2k+2$ generic forms used to define $\delta(X)$ are then parameters for $\varSigma$. Let $a_v\in\kk^{2k+2}$ denote their columns, and let $\Vol:\AR^{2k+2}(\varSigma)\to\kk$ be the isomorphism that takes the value $\det(a_v:v\in F)^{-1}$ on the monomial $x_F$ of a facet $F$. By duality on $\varSigma$, the stresses on $X$ are exactly the weights
\[
              w_F=\Vol(ux_F),\qquad |F|=k+1,
\]
of those $u\in \AR^{k+1}(\varSigma)$ for which $w_F=0$ whenever $F\notin X$. These $u$ form a subspace $\operatorname{St}(X)$ of dimension $\delta(X)$.

We now interpret a stress as a cycle, as in Section~\ref{ssc:stress-cycle} with $k+1$ in place of $k$. Let $a_F=\bigwedge_{v\in F}a_v$. Taking the exterior product of the equation \eqref{equil} at $\sigma$ with $a_\sigma$, we see that
\[
        z(u)=\sum_{|F|=k+1}w_F\,a_F\,F\ \in\ Z_k(X;\mathcal E)
\]
is a cycle, and we wish to multiply it with itself. Let $X^{\times2}_\Delta$ denote the complex of all products $F\times G$ of disjoint nonempty faces of $X$, and let $X^{(2)}_\Delta$ denote its quotient by the exchange of the factors, with cells $\{F,G\}$. If $F$ and $G$ share a vertex, then $a_F\wedge a_G=0$, so that only disjoint pairs matter, and counting each of them once we obtain the cycle of Proposition~\ref{prp:cycle}
\[
 Z(u)=\sum_{\{F,G\}}w_Fw_G\,(a_F\wedge a_G)\,\{F,G\}\ \in\ Z_{2k}(X^{(2)}_\Delta;\kk).
\]
Let $t$ denote the characteristic class of the double cover $X^{\times2}_\Delta\to X^{(2)}_\Delta$. Then Theorem~\ref{thm:van-kampen}, with $k+1$ in place of $k$, gives
\begin{equation}\label{selfint}
               \Vol(u^2)=\langle t^{2k},Z(u)\rangle .
\end{equation}
Here, $t^{2k}$ is the mod two van Kampen class of $X$ by Lemma~\ref{lem:vk}. For any map $X\to\R^{2k}$ in general position, it is represented by the cochain that counts the crossings of $F$ and $G$ modulo two.

\subsubsection{Maps to a manifold}
Consider a closed connected $2k$-manifold $M$ over $\F_2$ and a continuous map $f:X\to M$. Note that we do not need a triangulation of $M$. Let the group $C_2$ exchange the factors of $M^2$. By duality, $H^i(M^2,M^2\setm\Delta_M;\F_2)$ vanishes for $i<2k$ and is $\F_2$ for $i=2k$, so that the generator lifts uniquely to equivariant cohomology. Let $D\in H^{2k}_{C_2}(M^2;\F_2)$ denote the image of the lift. We call
\[
 \mathfrak o(f)=(f\times f)^*D\ \in\ H^{2k}_{C_2}(X^{\times2}_\Delta;\F_2)=H^{2k}(X^{(2)}_\Delta;\F_2)
\]
the \Defn{crossing class} of $f$. It vanishes if disjoint faces have disjoint images, because $D$ vanishes off the diagonal.

We say that $f$ is in \Defn{general position} if disjoint faces of total dimension less than $2k$ have disjoint images, and disjoint $k$-faces meet in finitely many points interior to both, where they cross transversally in a Euclidean chart of $M$. In this case, $\mathfrak o(f)$ is represented by the number of crossings modulo two.

Finally, $D$ restricts to $t^{2k}$ at each point of the diagonal, so that $t^{2k}$ is the crossing class of a constant map. As $M$ is connected, all this can be checked in a Euclidean ball, where it is part of the proof of Proposition~\ref{prp:homdiag}. Note also that the value of $D$ on a product $h\times h'$ of two classes in $H_k(M;\F_2)$ is their intersection number $h\cdot h'$.

\begin{prp}[Self-intersection in a manifold]\label{inter}
Consider a map $f:X\to M$. Then, for every $u\in\operatorname{St}(X)$, we have
\begin{equation}\label{interq}
 \langle\mathfrak o(f),Z(u)\rangle=\Vol(u^2)+Q\bigl(f_*z(u)\bigr).
\end{equation}
Here, $Q$ is a quadratic form on $H_k(M;\F_2)\otimes\mathcal E$ that does not depend on $X$, $f$ or $u$, and its polar form is the tensor product of the intersection form of $M$ and the wedge product $\mathcal E\times\mathcal E\to\kk$.
\end{prp}
\begin{proof}
We first construct a bilinear form whose symmetrization is the wedge product. Choose a vector $s\in\kk^{2k+2}$ and a complementary hyperplane $E'$. Then every $x\in\mathcal E$ is uniquely of the form $s\wedge x'+x''$ with $x'$ and $x''$ in the exterior algebra of $E'$, and we define $\beta(x,y)=s\wedge x'\wedge y''\in\kk$. As $x''\wedge y''$ lies in $\bigwedge^{2k+2}E'=0$, we have
\begin{equation}\label{beta}
            \beta(x,y)+\beta(y,x)=x\wedge y .
\end{equation}
Moreover, we have $\beta(a_F,a_G)=0$ if $F$ and $G$ share at least two vertices, and in particular if $F=G$. To see this, let $g=s\wedge g'+g''$ denote the exterior product of the common columns, and write $a_F=g\wedge\xi$ and $a_G=g\wedge\eta$. Then $\beta(a_F,a_G)$ is a sum of multiples of $g'\wedge g''$ and $g''\wedge g''$. Both vanish, since in each of their terms the projection to $E'$ of some common column occurs twice.

Consider now the subcomplex $Y\subseteq X\times X$ of all products $F\times G$ with $|F\cap G|\le1$. As $z(u)$ is a cycle and $\beta$ is bilinear,
\[
 \beta\bigl(z(u),z(u)\bigr)=\sum_{F,G}w_Fw_G\,\beta(a_F,a_G)\,F\times G
\]
is a cycle, and we have just seen that it lies in $C_{2k}(Y;\kk)$. By \eqref{beta}, its image in the quotient $Y/C_2$ is $Z(u)$. Indeed, the two orders of a pair of faces with exactly one common vertex cancel there, because then $a_F\wedge a_G=0$.

We compute the equivariant homology of $Y$ by $W\otimes_{C_2}C_*(Y)$, where $W$ is the standard free resolution of $\F_2$ with one generator $e_i$ in each degree $i\ge0$. The group permutes the cells of $Y$ freely, except that it fixes the vertices $v\times v$, and hence the kernel of the projection to $C_*(Y/C_2)$ has the homology spanned by the classes of $e_i\otimes(v\times v)$ with $i>0$. On $X^{\times2}_\Delta$, on the other hand, the action is free, and $Z(u)$ lifts to an equivariant cycle $\widetilde Z(u)$ there. Both $\widetilde Z(u)$ and $e_0\otimes\beta(z(u),z(u))$ project to $Z(u)$, and therefore there are $\lambda_v\in\kk$ with
\begin{equation}\label{vertices}
 \bigl[\widetilde Z(u)\bigr]=\bigl[e_0\otimes\beta(z(u),z(u))\bigr]
       +\sum_v\lambda_v\bigl[e_{2k}\otimes(v\times v)\bigr]
       \qquad\text{in }H^{C_2}_{2k}(Y;\kk).
\end{equation}
It remains to evaluate $(f\times f)^*D$ on both sides. On the left, we obtain $\langle\mathfrak o(f),Z(u)\rangle$. On the first term on the right, only the ordinary class of the diagonal matters. If $f_*z(u)=\sum_ih_i\otimes x_i$, it gives
\[
   Q\Bigl(\sum_ih_i\otimes x_i\Bigr)=\sum_{i,j}(h_i\cdot h_j)\,\beta(x_i,x_j),
\]
and by \eqref{beta} the polar form of $Q$ is as claimed. The last sum gives $\sum_v\lambda_v$, because $D$ restricts to $t^{2k}$ at $(f(v),f(v))$. But this number does not depend on $f$, and we can compute it using a constant map. There, $Q$ does not contribute, and we conclude from \eqref{selfint} that the number equals $\Vol(u^2)$.
\end{proof}

For a general cycle, faces of all dimensions paired with themselves would appear in \eqref{vertices}, and there $D$ involves the Wu classes of $M$. The exterior coefficients, however, leave just the vertices. This is why we do not have to assume, as in \cite[Theorem~4]{PT19}, that $f$ is null-homotopic on the $(k-1)$-skeleton.

\begin{thm}\label{rank}
Consider a $k$-dimensional subcomplex $X$ of an anisotropic sphere of rank $2k+2$, and a map $f:X\to M$ with $\mathfrak o(f)=0$ to a closed connected $2k$-manifold over $\F_2$. Then we have
\[
                       \delta(X)\le c_k\,r(f),
\]
where $r(f)$ is the rank of the intersection form of $M$ on the image of $H_k(X;\F_2)$ in $H_k(M;\F_2)$.
\end{thm}
\begin{proof}
Let $I$ denote this image, and let $I_0$ denote the radical of the intersection form on $I$. The class $f_*z(u)$ lies in $I\otimes\mathcal E$. The form $Q$ vanishes on $I_0\otimes\mathcal E$, which is orthogonal to all of $I\otimes\mathcal E$, so that $Q$ descends to $(I/I_0)\otimes\mathcal E$, where its polar form is nondegenerate. Using \eqref{interq}, we obtain a linear map
\[
   \Psi:\operatorname{St}(X)\longrightarrow(I/I_0)\otimes\mathcal E,\qquad
   \Vol(u^2)=Q(\Psi(u)).
\]
If $\Psi(u)=0$, then $u^2=0$, and therefore $u=0$ by anisotropy. In other words, $\Psi$ is injective. On the other hand, we have $(u+u')^2=u^2+u'^2$, and hence the polar form vanishes on the image of $\Psi$. It follows that this image has at most half the dimension of $(I/I_0)\otimes\mathcal E$, which is $r(f)\binom{2k+2}{k+1}=2c_k\,r(f)$.
\end{proof}

\topic{What is known.}
Every $k$-complex on $n>2k+2$ vertices lies in the boundary of the cyclic $(2k+2)$-polytope with the same vertices \cite{Gal63}. For $n\le2k+2$, the columns are independent and $\delta(X)=0$. As all mod two homology spheres are anisotropic in characteristic two by Theorem~\ref{thm:anisotropy} \cite{PP20}, it follows that the theorem holds for every $k$-complex. The bound is also valid for generic parameters in characteristic zero, because the equations \eqref{equil} can be written with integral polynomials in the entries of the $a_v$, and the rank of such a system can only drop modulo two.

There are two important cases in which the crossing class vanishes. The first is that $f$ is an \Defn{almost embedding}, that is, disjoint faces have disjoint images, which includes all topological embeddings, tame or not. The second is that $f$ is in general position and any two disjoint $k$-faces cross an even number of times. In both cases, \eqref{basicgks} gives
\begin{equation}\label{gksmaps}
                 f_k(X)\le(k+2)f_{k-1}(X)+c_k\,r(f),
\end{equation}
and in \eqref{sharp} we may replace $\delta(X)$ by $c_k\,r(f)$. For a compact manifold with boundary, we pass to its double, and the number $r(f)$ can be computed before doubling.

\topic{Euclidean space.}
For maps to $\R^{2k}\subset S^{2k}$, we have $r(f)=0$. For every $k$-complex whose mod two van Kampen class vanishes, Theorem~\ref{thm:face-bounds}(3) gives $\delta(X)=0$. We thus obtain \eqref{gksmaps} without the error term and, by Theorem~\ref{ratio}, the sharp bound \eqref{sharp} with $\delta(X)=0$. In particular, they hold for arbitrary topological embeddings, a case that remained open in \cite[Remark~1.1]{Adi18}. Note however that the condition on the class is weaker than embeddability: For $k=2$, even the integral class does not detect embeddability \cite{FKT}, and for each $k\ge2$ there are complexes for which the mod two class vanishes while the integral class does not \cite[Example~3.6]{Mel09}.

\topic{Equality.}
Consider the $k$-skeleton $X$ of a closed triangulated mod two homology manifold $M$ of dimension $2k$. For the inclusion we have $r(f)=b_k(M)$, and $\delta(X)=c_k\,b_k(M)$ by Proposition~\ref{defect}. The constant in Theorem~\ref{rank} is therefore the right one for every triangulated $M$, and the map $\Psi$ identifies the stresses on $X$ with a Lagrangian subspace.

\topic{Graphs on surfaces.}
Let $k=1$, and consider a drawing $f$ of a graph on a closed surface $M$ in which disjoint edges cross an even number of times. On $n\ge3$ vertices, the graph has at most $3n-6+3r(f)$ edges. For embeddings this also follows from Euler's formula, but a graph with such a drawing need not embed in $M$ \cite{FK}. If the graph is complete, we obtain $(n-3)(n-4)\le6b_1(M)$, and by the theorem of Ringel and Youngs \cite{RY} it follows that allowing disjoint edges to cross an even number of times does not lower the orientable genus of a complete graph.

\topic{Joins.}
The join $X$ of $k+1$ sets of $m$ points has $m^{k+1}$ faces of dimension $k$ and $(k+1)m^k$ faces of dimension $k-1$. A map from $X$ to $M$ with vanishing crossing class therefore requires
\[
             c_k\,b_k(M)\ge m^{k+1}-(k+1)(k+2)m^k .
\]
This order of growth was conjectured by Skopenkov and Styrt \cite[Conjecture~1.7(a)]{SkSt}. Dzhenzher and Skopenkov \cite{DS} had obtained a quadratic lower bound.

\topic{Acyclic refinements.}
The argument also works when we can realize only an acyclic refinement of the given complex. Consider a simplicial surjection $p:X'\to X$ with nonempty $\F_2$-acyclic point inverses, and a map $f:X'\to M$ under which the preimages of disjoint faces of $X$ have disjoint images, for instance an embedding. Then $p\times p$ is an equivariant homology isomorphism over each invariant subcomplex of $X\times X$, and we can lift \eqref{vertices} to $X'\times X'$ and evaluate $(f\times f)^*D$ there. The left side vanishes, and as before we obtain $\delta(X)\le c_k\,r$, where $r$ is the rank of the intersection form on the image of $H_k(X)\simeq H_k(X')\to H_k(M)$. Compare also Nevo's higher minors \cite{Nev}.

\subsubsection{Complete skeleta}
For the complete $k$-skeleton, the quotient defining $\delta$ is a polynomial ring through degree $k+1$, as in Corollary~\ref{complete}. This immediately gives K\"uhnel's inequality for maps.

\begin{cor}\label{kuehnel}
Let $X$ be the complete $k$-skeleton on $n$ vertices. Then, under the assumptions of Theorem~\ref{rank}, we have
\[
   \binom{n-k-2}{k+1}\le\binom{2k+1}k\,r(f)\le\binom{2k+1}k\,b_k(M;\F_2).
\]
\end{cor}

\topic{What is known.}
K\"uhnel conjectured the bound in terms of $b_k(M)$ for embeddings in $(k-1)$-connected manifolds \cite[Conjecture~B]{Kuh94}, see also \cite{Kuh23}. For embeddings that extend to a triangulation of $M$, see the argument in \cite[Remark~4.9]{Adi18}, and for PL embeddings one can use \cite{AdPa}. Corollary~\ref{kuehnel} gives the sharper bound in terms of $r(f)$ for all maps with vanishing crossing class, in particular for almost embeddings, without assuming $(k-1)$-connectivity. Weaker bounds without connectivity are due to Goaoc, Mabillard, Pat\'ak, Pat\'akov\'a, Tancer and Wagner \cite{GMP}, Pat\'ak and Tancer \cite{PT19} and Dzhenzher and Skopenkov \cite{DS}. Pat\'ak and Tancer also derive bounds on Radon and Helly numbers of set systems in $M$ from theirs, and these now become of order $b_k(M)^{1/(k+1)}$ instead of linear in $b_k(M)$. Equality holds in Corollary~\ref{kuehnel} for the six-vertex projective plane, the seven-vertex torus and the nine-vertex complex projective plane, see \cite{Kuh23} for the known cases.

Can one forget the map? The following was conjectured by Pat\'ak and Tancer \cite[Conjecture~18]{PT19}, and concerns only a bilinear form over $\F_2$. By \cite[Proposition~16]{PT19}, an almost embedding of $X$ into a compact PL manifold $M$ gives a form of rank at most $b_k(M;\F_2)$ with the two properties below.

\begin{thm}\label{form}
Let $X$ be the complete $k$-skeleton on $n$ vertices, and let $\Lambda$ be a symmetric bilinear form on $Z_k(X;\F_2)$ with the following properties.
\begin{enumerate}
\item We have $\Lambda(\partial S,\partial T)=0$ for any two disjoint sets $S,T$ of $k+2$ vertices.
\item For each set $J$ of $2k+3$ vertices and each $v\in J$, the sum of $\Lambda(\partial(F\cup v),\partial(G\cup v))$ over the unordered partitions of $J\setm v$ into two sets $F,G$ of size $k+1$ is one.
\end{enumerate}
Then we have $\binom{n-k-2}{k+1}\le c_k\rank\Lambda$.
\end{thm}
\begin{proof}
We may assume that $n\ge2k+3$. Then $X$ lies in the boundary of the cyclic $(2k+2)$-polytope, which is anisotropic. With $\beta$ as in the proof of Proposition~\ref{inter}, we define a quadratic form on $Z_k(X;\F_2)\otimes\mathcal E$ by $Q_\Lambda(\sum_iz_i\otimes x_i)=\sum_{i,j}\Lambda(z_i,z_j)\beta(x_i,x_j)$. We claim that
\begin{equation}\label{formq}
     \Vol(u^2)=Q_\Lambda\bigl(z(u)\bigr)\qquad\text{for all }u\in\operatorname{St}(X).
\end{equation}
Given this, the proof of Theorem~\ref{rank} applies with $\Lambda$ in place of the intersection form on $I$.

We first extend $\Lambda$ to all chains. Fix a vertex $o$. For $k$-faces $F,G$, let $\Lambda(F,G)=\Lambda(\partial(F\cup o),\partial(G\cup o))$ if neither contains $o$, and $\Lambda(F,G)=0$ otherwise. This is indeed an extension, as a cycle is the boundary of its cone from $o$. As in the proof of Proposition~\ref{inter}, we have
\[
 Q_\Lambda\bigl(z(u)\bigr)=\sum_{\{F,G\}}\Lambda(F,G)\,w_Fw_G\,(a_F\wedge a_G),
\]
where the sum is over disjoint pairs. Let $e(u)$ denote the sum of the two sides of \eqref{formq}. Clearly, we have $e(cu)=c^2e(u)$. It therefore suffices to show that $e$ is additive and that it vanishes on a spanning set.

\emph{Additivity.}
As $\Vol(u^2)$ is additive, it suffices to show that $z(u)$ and $z(u')$ are orthogonal with respect to the polar form of $Q_\Lambda$. This amounts to evaluating $\Lambda$ on the chain $\sum w_Fw'_G(a_F\wedge a_G)F\times G$ over ordered disjoint pairs, which is a cycle in $X^{\times2}_\Delta$. If $n\ge2k+4$, then all $2k$-cycles there are combinations of products $\partial S\times\partial T$ with $S\cap T=\emptyset$, and (1) applies. To see this, let $D_{p,q}$ have as basis the pairs of disjoint sets of $p$ and $q$ vertices, $p,q\ge0$, with the two simplicial boundary maps $\partial_1$ and $\partial_2$. If we fix one of the sets, we have the augmented chain complex of a simplex, which is exact as long as a vertex remains. Therefore, $\partial_1y\mapsto\partial_2y$ induces isomorphisms
\[
 H_{p,q}\simeq H_{p+1,q-1}\quad(q\ge1),\qquad
 H_{p,q}=\frac{\ker\partial_1\cap\ker\partial_2}{\partial_1\partial_2D_{p+1,q+1}},\qquad p+q=2k+2 .
\]
Now, $H_{2k+2,0}$ is the span of the boundaries $\partial J$ with $|J|=2k+3$ modulo the span of those for which there is a vertex outside $J$. Hence $H_{k+1,k+1}=0$, as claimed. If $n=2k+3$, then these groups are one-dimensional. The only cycle is then the sum of all cells $F\times G$, on which $\Lambda$ vanishes by symmetry.

\emph{A spanning set.}
Through degree $k+1$, the ring $\FR(X)$ modulo the $2k+2$ forms is the ring of polynomials on the space of all $g\in\kk^n$ with $\sum_vg_va_v=0$. It follows that $\operatorname{St}(X)$ is spanned by the $u$ with weights $w_F=g_F$, where we write $g_W=\prod_{v\in W}g_v$. We compute $\Vol(u^2)$ from \eqref{selfint} with the vertices on the moment curve, where by Lemma~\ref{lem:moment} every set $W$ of $2k+2$ vertices splits into exactly one crossing pair. We obtain
\[
 e(u)=\sum_{|W|=2k+2}\bigl(1+\mu(W)\bigr)\,g_W\det(a_v:v\in W),\qquad
 \mu(W)=\sum_{F\sqcup G=W}\Lambda(F,G),
\]
with unordered partitions in the second sum. By the proof of \cite[Lemma~20]{PT19}, property (2) says that $\sum_{W\subset J}\mu(W)=1$ for every set $J$ of $2k+3$ vertices. As $2k+3$ is odd, it follows that $1+\mu$ is a cocycle on the full simplex. We therefore have a function $m$ on sets of size $2k+1$ with $1+\mu(W)=\sum_{v\in W}m(W\setm v)$, and we conclude that
\[
 e(u)=\sum_{|U|=2k+1}m(U)\,g_U\,\det\Bigl((a_v)_{v\in U},\ \sum_vg_va_v\Bigr)=0 .\qedhere
\]
\end{proof}

\subsubsection{The crossing inequality}
Consider a map $f:X\to M$ in general position, and let $C(f)$ denote the number of unordered pairs of disjoint $k$-faces that cross an odd number of times. For graphs, the minimum of $C(f)$ over all drawings is called the independent odd crossing number \cite{Scha}. Clearly, $C(f)$ is at most the number of pairs of disjoint $k$-faces with intersecting images, and at most the number of double points of $f$. Before we continue, it is useful to separate the sampling argument from the geometry.

\begin{lem}[Sampling]\label{sampling}
Consider a set $\mathcal C$ of unordered pairs of disjoint $k$-faces of $X$, and assume that $\delta(Y)\le B$ for every subcomplex $Y\subseteq X$ that does not contain both faces of any pair in $\mathcal C$. Let $a=f_k(X)$ and $b=f_{k-1}(X)$. Then, for $0<p\le1$, we have
\begin{equation}\label{crosssample}
          p^{2k+2}\,|\mathcal C|\ge p^{k+1}a-(k+2)p^kb-B .
\end{equation}
Moreover, for $2k+2\le m\le n=|V(X)|$ and with $q_s=\binom ms/\binom ns$, we have
\begin{equation}\label{uniform}
          q_{2k+2}\,|\mathcal C|\ge q_{k+1}a-\frac{D_k(m)}{\binom mk}\,q_kb-B .
\end{equation}
\end{lem}
\begin{proof}
We sample the vertices independently with probability $p$. In the induced subcomplex, we delete one $k$-face from each surviving pair of $\mathcal C$, keeping all lower faces, and apply \eqref{basicgks} with error at most $B$ to the remaining complex. A $k$-face survives the sampling with probability $p^{k+1}$, a $(k-1)$-face with probability $p^k$ and a pair in $\mathcal C$ with probability $p^{2k+2}$. Taking expectations, we obtain the first claim. For the second claim, we instead sample a uniform $m$-set, in which a specified $s$-set survives with probability $q_s$, delete faces as before and apply \eqref{sharp} on those $m$ vertices.
\end{proof}

\begin{thm}[Crossing inequality]\label{crossing}
Consider a $k$-dimensional subcomplex $X$ of an anisotropic sphere of rank $2k+2$, and a map $f:X\to M$ in general position to a closed connected $2k$-manifold over $\F_2$. Let $B=c_k\,r(f)$. Then \eqref{crosssample} and \eqref{uniform} hold with $C(f)$ in place of $|\mathcal C|$. In particular, for $a=f_k(X)$ and $b=f_{k-1}(X)>0$ we have the following.
\begin{enumerate}
\item If $r(f)=0$ and $a\ge\alpha b$ for some $\alpha\ge k+2$, then
\[
     C(f)\ \ge\ \frac{\alpha-k-2}{\alpha^{k+2}}\cdot\frac{a^{k+2}}{b^{k+1}} .
\]
\item If $r(f)>0$, $a\ge3(k+2)b$ and $a\ge3B$, then
\[
     C(f)\ \ge\ \min\left\{\frac{a^{k+2}}{3(3k+6)^{k+1}\,b^{k+1}},\ \frac{a^2}{9B}\right\}.
\]
\end{enumerate}
\end{thm}
\begin{proof}
Assume that $Y\subseteq X$ does not contain both faces of any pair counted by $C(f)$. Then the crossing cochain of $f|_Y$ is zero. As the image of $H_k(Y)$ in $H_k(M)$ lies in that of $H_k(X)$, we also have $r(f|_Y)\le r(f)$. Hence $\delta(Y)\le B$ by Theorem~\ref{rank}, and Lemma~\ref{sampling} applies. For (1), take $p=\alpha b/a$. For (2), let $p$ be the larger of $3(k+2)b/a$ and $(3B/a)^{1/(k+1)}$. Then each of the last two terms of \eqref{crosssample} is at most a third of $p^{k+1}a$, and we obtain $C(f)\ge a/(3p^{k+1})$.
\end{proof}

\topic{What is known.}
As before, the assumption on the sphere is no restriction, and the theorem holds for all maps in general position. In particular, (1) covers all maps to $\R^{2k}$, in every dimension. The constant in (1) is largest for $\alpha=(k+2)^2/(k+1)$, where it equals $(k+1)^{k+1}/(k+2)^{2k+3}$.

For graphs, (1) is due to Ajtai, Chv\'atal, Newborn and Szemer\'edi \cite{ACNS} and Leighton \cite{Lei}, and for disjoint edges with an odd number of crossings it follows in the same way from the theorem of Hanani and Tutte, see \cite{Scha}. For ordinary crossings in $\R^{2k}$, the inequality with $\alpha=k+3$ was stated for all $k$ in \cite{Adi18}, but one has to take care of faces with a common vertex. If we delete faces until no two disjoint ones cross, those that share a vertex may still do so, and what is left is only an almost embedding. But we can keep both faces of a disjoint pair that crosses an even number of times, since Theorem~\ref{rank} requires only that the crossing class vanish. The approach through the van Kampen class goes back to Sarkaria \cite{Sar}, Nevo \cite{Nev} and Wagner \cite{Wag}.

For graphs on surfaces, inequalities as in (2) are due to Shahrokhi, Sz\'ekely, S\'ykora and Vrt'o \cite{SSSV}. For the crossing number of dense graphs, the second term can be improved by a factor of order $\log^2g$, where $g$ is the genus of the surface \cite{HMP}.

\topic{Sharpness.}
For $k+2<\alpha\le k+2+\frac2{k+1}$, the construction of Hubard, Ndiaye and Sol\'e-Pi \cite[Proposition~29]{HNS} shows that (1) is best possible to leading order. In fact, their examples give equality in \eqref{uniform} for $m=n$ and $B=0$, even for $k=2$.

Let $n>2k+3$ be relatively prime to $k+1$. Hubard, Ndiaye and Sol\'e-Pi glue two copies of the cyclic $2k$-polytope on $n$ vertices along their boundary. Their initial complex has a complete $(k-1)$-skeleton and precisely
\[
   \binom n{k+1}-\frac{n}{k+1}\binom{n-k-2}k+2\binom{n-k-2}k
   =D_k(n)
\]
$k$-faces. For any integer $0\le t\le\frac{2}{k+1}\binom{n-k-2}k$, they can add $t$ further $k$-faces. Each new face crosses its translate by $-1$ in the cyclic labelling of the vertices. The two faces are vertex-disjoint and cross exactly once. There are no other crossings. Conversely, for every map $f$ of the resulting complex $X$ into $\R^{2k}$ in general position, \eqref{uniform} with $m=n$ gives
\[
   C(f)\ge f_k(X)-\frac{D_k(n)}{\binom nk}\,f_{k-1}(X)=t.
\]
Thus the minimum of $C(f)$ is exactly $t$.

\topic{Complete complexes.}
For the complete $k$-skeleton on $n$ vertices, \eqref{uniform} reads
\[
   q_{2k+2}\,C(f)\ge\binom{m-k-2}{k+1}-B .
\]
In particular, if $B=0$ and $n=m=2k+3$, then there is at least one odd pair, and the numerical obstruction is exactly the one missing dimension in the rank calculation.

\topic{Other fields.}
Assume that $f$ is PL and injective on each closed vertex star, and let $\mathcal C$ consist of the pairs of disjoint $k$-faces with intersecting images. If a subcomplex does not contain both faces of any such pair, then $f$ embeds it, so that Lemma~\ref{sampling} can also be combined with the bounds of Section~\ref{sec:draw}, over any field for which the Lefschetz property assumed there is known. The condition on the stars ensures the exponent $2k+2$ in \eqref{crosssample}: If a pair sharing $s$ vertices must also be deleted, it survives the sampling with probability $p^{2k+2-s}$.

\subsection{Rigidity and the converse question}\label{sec:graph}

As we have seen, a Lefschetz element provides us with inequalities. But what about the converse?

Consider a $2k$-sphere $\varSigma$, and fix a reduction $\AR=\AR(\varSigma)$. For any homogeneous ideal $\IR\subseteq \AR$, injectivity of the middle multiplication implies
\begin{equation}\label{mono}
                     \dim \IR^k\le\dim \IR^{k+1}.
\end{equation}
For $\IR=\ker(\AR\to \AR(X))$, this is by symmetry equivalent to
$\dim \AR^k(X)\ge\dim \AR^{k+1}(X)$. Note that \eqref{mono} also follows from a pairing $\IR^k\times \IR^{k+1}\to\kk$ that is nondegenerate in the first factor, which is the numerical consequence of biased pairings used in \cite{Adi18}.

\subsubsection{The Geiringer--Laman count}
For a simple graph $G$, we use two parameters, regardless of the topology of the graph. If $H$ is a connected subgraph with $q\ge2$ vertices and $e$ edges, then the ring is Cohen--Macaulay, and we have
\[
             \dim \AR^1(H)=q-2,\qquad \dim \AR^2(H)=e-q+1.
\]
In other words, $\dim \AR^1(H)\ge\dim \AR^2(H)$ says that $e\le2q-3$. It suffices to test connected subgraphs with edges, as we obtain the sparsity inequalities on every vertex set of size at least two by summing over components.

\begin{prp}[Geiringer--Laman in the face ring]\label{laman}
Consider a graph $G$ with $n\ge2$ vertices and $2n-3$ edges. Over $\R$, the following are equivalent:
\begin{enumerate}
\item Every subgraph on $q\ge2$ vertices has at most $2q-3$ edges.
\item With generic parameters and $\ell$, the multiplication $\AR^1(G)\to \AR^2(G)$ is an isomorphism.
\item A generic straight realization in the plane is infinitesimally rigid.
\end{enumerate}
\end{prp}
\begin{proof}
Surjectivity descends to subgraphs, and gives the inequalities above. Conversely, the counts and the total number of edges force connectedness, and hence the two dimensions agree.

We now apply Lemma~\ref{equilibrium} with $j=2$ and $m=3$, and rescale the generic columns to $a_v=(1,p_v)$ by a diagonal change of variables. The dual of the cokernel is then the space of edge weights with
\[
                \sum_{u:\,uv\in G} w_{uv}(p_u-p_v)=0
                         \qquad(v\in V(G)).
\]
These are precisely the dependencies of the rows of the planar rigidity matrix. For $2n-3$ rows, independence means that the only infinitesimal motions are the two translations and the rotation. The remaining implication, from (1) to (3), is the theorem of Geiringer and Laman \cite{Gei,Lam}.
\end{proof}

The same calculation with $m=4$ and $p_v\in\R^3$ proves the assertion about planar graphs at the beginning of Section~\ref{sec:one-more}. For a planar graph, the fourth form is the Lefschetz element of an ambient two-sphere, while for a Laman graph the third form already suffices.

\subsubsection{Does the count force a Lefschetz element?}
Unfortunately, even testing all homogeneous ideals does not suffice for a fixed reduction in positive characteristic. To see this, let $p$ denote the characteristic, let $k=p-1$, and consider the boundary of the $(2k+1)$-crosspolytope. Pairing opposite variables $x_i,y_i$ and dividing by $x_i+y_i$, we obtain
\[
             \AR=\kk[x_1,\ldots,x_{2k+1}]/(x_1^2,\ldots,x_{2k+1}^2).
\]
For a homogeneous ideal, we pass to an initial ideal, which preserves the dimensions. The $k$-sets corresponding to its degree-$k$ monomials each have $k+1$ supersets of size $k+1$. Every such superset lies in the ideal and occurs at most $k+1$ times, and therefore \eqref{mono} holds for every ideal.

On the other hand, Frobenius gives $\ell^p=0$ for every linear form $\ell=\sum_i a_i x_i$, while for a generic form we have
\[
 [x_1\cdots x_{p-1}]\,\ell^{p-1}=(p-1)!\,a_1\cdots a_{p-1}\ne0.
\]
Hence, $\ell^{p-1}$ is a nonzero element in the kernel of the middle map. As the generic rank is the largest one, it follows that no form works for this reduction. Note however that this argument depends on the characteristic and on the chosen parameters.

\section*{Acknowledgements}
We thank Alfredo Hubard for pointing us to almost embeddings. K.A. supported by Horizon Europe ERC Grant 101045750, HodgeGeoComb. J.H. is supported by
	the Oskar Huttunen Foundation and partially by Horizon Europe ERC Grant 101045750, HodgeGeoComb

\medskip

\textbf{Use of generative AI.}
A personal model helped convert handwritten notes into latex; the arguments and proofs are our own work, but it aided in typesetting. We obtained a very similar argument to Choi (with slight differences as explained) and it helped us contextualize his arguments and relate to ours (that is, specifically, we used it to make the notation parallel and it helped write Remark~\ref{rem:choi}).
In particular, while we understood our arguments to be slightly more general, it helped us find the example in Remark~\ref{rem:choi}. We also asked it to perform sign calculation in Appendix~\ref{app:signs} independently from us to prevent a subtle error as signs are prone to introduce. 

It also helped us prepare the figures (from sketches to tikz), and reorganize and shorten the manuscript. We used it to compile Appendix~\ref{app:applications} from earlier works of the authors and hand-written notes. The authors take responsibility for the mathematics and the text. Other than the personal model, we used ESRGAN to enhance the picture of Gauss's drawing of the orbits of Juno, Ceres and Pallas.

\end{document}